\documentclass[11pt,center]{amsart}
\usepackage{amsmath,amssymb,hyperref}
\usepackage{microtype}
\usepackage{stmaryrd}

\usepackage{xcolor}

\usepackage{tikz}
\usetikzlibrary{cd,arrows.meta,calc,decorations.markings,patterns}

\usetikzlibrary{decorations.pathreplacing}

\usepackage[bb=ams,scr=euler]{mathalpha}
\usepackage{enumitem}
\setenumerate{label=(\arabic*)}

\usepackage{keytheorems}
\newkeytheorem{theorem}[name=Theorem]

\newkeytheorem{corollary}[name=Corollary,sibling=theorem]
\newkeytheorem{question}[name=Question,sibling=theorem]
\newkeytheorem{conjecture}[name=Conjecture,sibling=theorem]
\newkeytheorem{bigremark}[name=Remark,sibling=theorem]

\newkeytheorem{lemma}[name=Lemma,parent=subsection]
\newkeytheorem{claim}[name=Claim,sibling=lemma]
\newkeytheorem{proposition}[name=Proposition,sibling=lemma]
\newkeytheorem{remark}[name=Remark,sibling=lemma]
\newkeytheorem{definition}[name=Definition,sibling=lemma]
\newkeytheorem{example}[name=Example,sibling=lemma]

\makeatletter
\newcommand{\abs}[1]{|#1|}
\newcommand{\norm}[1]{\lVert#1\rVert}
\newcommand{\bd}{\partial}

\newcommand{\conto}{\mathit{Cont}}
\newcommand\tphi{\widetilde{\varphi}}

\newcommand\spec{\mathit{Spec}}

\newcommand\cleq{\preceq}
\newcommand{\ud}{\mathrm{d}}

\def\@secnumfont{\bfseries}

\renewcommand{\d}{\mathit{d}}
\newcommand{\id}{\mathit{id}}

\newcommand{\intprod}{\mathbin{{\tikz{\draw(-0.1,0)--(0.1,0)--(0.1,0.2)}\hspace{0.5mm}}}}

\newcommand{\R}{\mathbb{R}}
\newcommand{\N}{\mathbb{N}}
\newcommand{\set}[1]{\left\{#1\right\}}
\newcommand{\Z}{\mathbb{Z}}

\newcommand{\C}{\mathbb{C}}

\renewcommand\section{\@startsection{section}{1}{0pt}{-3.5ex \@plus -1ex \@minus -.2ex}{2.3ex \@plus.2ex}{\centering\bfseries}}
\renewcommand\subsection{\@startsection{subsection}{2}{0pt}{-3.5ex \@plus -1ex \@minus -.2ex}{2.3ex \@plus.2ex}{\centering\bfseries}}

\renewcommand{\paragraph}{\@startsection{paragraph}{4}\z@{.5\linespacing\@plus.7\linespacing}{-.5em}{\normalfont\itshape}}

\makeatother

\date{\today}
\title{On the unboundedness of some contactomorphism groups}
\author{Pierre-Alexandre Arlove}
\email{paarlove@unistra.fr}
\address{Université de Strasbourg, Institut de recherche mathématique avancée, IRMA, Strasbourg, France}

\author{Dylan Cant}
\email{dylan@dylancant.ca}
\address{Département de mathématiques et de statistique, Université de Montréal, Pavillon André-Aisenstadt, 2920 Chemin de la Tour, Montréal, Québec, Canada}

\begin{document}

\begin{abstract}
Using Hamiltonian Floer theory, we construct spectral selectors on the space of contact isotopies of hypertight contact manifolds whose values lie in the contractible spectrum and which satisfy subadditivity, monotonicity, and normalization. As an application, we derive a conjugation-invariant norm on the identity component of the contactomorphism group of closed hypertight prequantizations. For a subfamily of such prequantizations, we further establish a quasi-isometric monomorphism of an infinite-dimensional normed vector space into the contactomorphism group equipped with the above norm. In particular, we settle an open question of Fraser--Polterovich--Rosen by establishing the existence of closed contact manifolds admitting an unbounded conjugation invariant norm. Further applications include refinements of the contact non-squeezing results of \cite{arlove2024contactnonsqueezingvariousclosed} and a proof of the so-called ``non-autonomous Weinstein conjecture'' for certain hypertight contact manifolds.
\end{abstract}
\maketitle
\section{Introduction}
\label{sec:introduction}

Since Klein's Erlangen Program \cite{klein-math-ann-1893}, the study of transformation groups has become central to understanding the geometry of the spaces on which they act. This principle is particularly striking in flexible geometries where the transformation groups are infinite-dimensional: the abstract group structure alone can determine the underlying space together with its geometric structure. More precisely, in the topological \cite{whittaker1963isomorphic}, smooth \cite{filipkiewicz1982isomorphisms}, symplectic \cite{banyaga} and contact \cite{banyagaisomorphisme} categories every group isomorphism between two such transformation groups is induced by an isomorphism of the corresponding geometric spaces. As illustrated by symplectic geometry, a fruitful avenue for understanding a geometric structure through this lens is to study \emph{conjugation invariant norms}\footnote{A \emph{pseudonorm} $\nu:G\to [0,\infty)$ on a group $G$ is a symmetric ($\nu(g^{-1})=\nu(g)$), sub-additive ($\nu(gh)\le \nu(g)+\nu(h)$), and normalized ($\nu(\id)=0$) function; if $\nu$ is \emph{non-degenerate} $\nu(g)=0\iff g=\id$, then we say $\nu$ is \emph{norm}. If $\nu(hgh^{-1})=\nu(g)$ for all $g,h\in G$, then $\nu$ is said to be \emph{conjugation invariant}.} on the corresponding transformation group.  

Indeed, in the early 1990s two developments in symplectic topology produced interesting conjugation invariant norms on the group of Hamiltonian diffeomorphisms $\mathit{Ham}(M)$:
\begin{itemize}
\item Hofer's introduction in \cite{hofer} of a conjugation-invariant Finsler norm $\norm{-}_{\mathit{Hof}}$, defined by minimizing the average oscillation of Hamiltonian generators;
\item Viterbo's introduction in \cite{viterbo92-GF} of a conjugation invariant \emph{spectral norm} $\gamma$, defined as an certain difference spectral values of the Hamiltonian action functional associated to a Hamiltonian generator.
\end{itemize}

Properties of these norms (e.g., non-degeneracy, unboundedness, geodesics) are intimately related to \textit{rigidity phenomena} specific to symplectic geometry and Hamiltonian dynamics \cite{lalondemcduff,geometricvariants,hoferzehnder,polterovich}. The two norms have become since some of the most important and well-studied tools of symplectic geometry and gave rise to interesting symplectic capacities and other global invariants.

The existence of these norms on $\mathit{Ham}(M)$ leads naturally to the following question:
\begin{quote}{\itshape
    do other infinite dimensional transformation groups admit non-trivial\footnote{A norm $\nu :G\to\R_{\geq 0}$ is said to be trivial if it is equivalent to the discrete norm, i.e., there exists $C>0$ such that $\frac{1}{C}<\nu(g)<C$ holds uniformly among $g\ne \id$.} conjugation-invariant norms?}
\end{quote}

As a first observation in the study of transformation groups of odd-dimensional manifold, exploiting the abundance of flexibility in the smooth category Burago--Ivanov--Polterovich \cite{BIP} and Tsuboi \cite{Tsuboi} have shown:
\begin{quote}{\itshape
    every conjugation-invariant norm on $\mathit{Diff}_0(M)$, for $M^{2n-1}$ a closed manifold, is trivial.}
\end{quote}
This result highlights the need for geometric rigidity beyond the smooth category in order to construct non-trivial conjugation-invariant norms.

In this paper we focus on the contact category which exhibits a particularly subtle interplay between flexibility and rigidity. To be exact, we study the group $\conto_0(M,\xi)$ of contactomorphisms of a contact manifold $(M,\xi)$ that are isotopic to the identity through a compactly supported contact isotopy. In this case the question goes back to Eliashberg--Polterovich, who wrote in \cite[\S1.7]{eliashberg-polterovich-gafa-2000}, after recalling Hofer's metric
\begin{quote}{\itshape
    ``There are no natural biinvariant metrics on the group of contactomorphisms. So it seems reasonable to ask whether this group admits a geometric structure at all.''}
\end{quote}
The second sentence led them to introduce a bi-invariant relation on the contactomorphism group, which in turn laid the groundwork for the discovery of contact non-squeezing \cite{eliashberg-kim-polterovich-GT-2006}. The first observation, on the other hand, reflects the flexibility of contact geometry. A precise formulation of this flexibility was given by Fraser--Polterovich--Rosen \cite{FPR}, who exploited contact squeezing, a phenomenon with no symplectic analogue, to prove that:
\begin{quote}{\itshape
    every conjugation invariant norm on $\mathit{Cont}_{0}(M,\xi)$ is bounded away from zero (except at $\id$), and therefore induces the discrete topology.}
\end{quote}

A consequence of the above result of Fraser--Polterovich--Rosen is that a conjugation-invariant norm on $\conto_{0}(M,\xi)$ is non-trivial only if it is unbounded. A first major breakthrough in this direction was made by Sandon in \cite{sandonmetrique}. Using generating functions techniques to detect the rigidity of translated points, she constructed an unbounded conjugation invariant norm on the group of $\conto_{0}(\R^{2n}\times\mathbb{S}^1,\xi_{st})$ that generalized Viterbo’s spectral metric. Since then, unbounded conjugation-invariant norms have been constructed on several specific \textit{open} contact manifolds \cite{discriminante,FPR,Zapolsky}.

However, the situation for closed contact manifolds remains less well understood. On the one hand, for certain closed contact manifolds, unbounded conjugation-invariant norms have been constructed on \emph{the universal cover} of the contactomorphism group $\conto_{0}(M,\xi)$ \cite{allais2024spectral,arlove2025spectralselectorsstronglyorderable,discriminante,FPR,granja2014givental}. On the other hand, boundedness\footnote{Relatedly, see the work of \cite{hedicke2024nonorderabilitycontacthofernorm} which bounds Shelukhin's contact Hofer norm \cite{shelukhin-JSG-2017} from above. This norm is not conjugation invariant.} has been established for the contactomorphism groups of various closed contact manifolds \cite{courtemassot}.

In fact, prior to the present work, it remained open whether an unbounded conjugation-invariant norm could ever exist on the group $\conto_{0}(M,\xi)$ itself when $M$ is closed. In view of the boundedness results of \cite{courtemassot} and the boundedness of $\mathrm{Diff}_0(M)$, for $M$ a closed $3$-manifold \cite{BIP} (that was later generalized to all odd dimensional closed manifold \cite{Tsuboi}), Fraser-Polterovich-Rosen asked in \cite[Example 2.30]{FPR}:

\begin{quote}
  {\itshape ``In the case $2n+1=3$, is it possible that every conjugation-invariant norm on $\conto_0(M^{3})$, $M^{3}$ a contact three-manifold, is bounded?''}
\end{quote}

\subsection{The main result}
\label{sec:main-result}

This article gives a negative answer to the above question of \cite{FPR}, and produces a conjugation invariant norm on $\mathit{Cont}_{0}(M,\xi)$ for a certain family of closed contact manifolds $M$.

\begin{theorem}\label{thm : main thm}\label{theorem:main}
  Let $W$ be a closed symplectic manifold with $\omega(\pi_{2}(W))=0$ that admits a non-constant Hamiltonian function $H:W\to \R$ such that all non-constant periodic orbits of $X_{H}$ are non-contractible, where $\omega(X_H,\cdot)=-\ud H$.

  If $(M,\xi,R)$ is a prequantization space over $(W,\omega)$ (see Definition \ref{definition:prequantization-space}), then there exists an unbounded conjugation invariant norm $\nu_{R}$ on $\conto_{0}(M,\xi)$ (which a priori depends on the Zoll Reeb flow $R$).

  In fact, there exists a monomorphism: $$\iota:(\R^{\infty},\norm{\cdot}_{\mathit{osc}})\to (\mathit{Cont}_{0}(M,\xi),\nu_R)$$ such that $0\le \nu_{R}(\iota(v))-\norm{v}_{\mathit{osc}}\le 2$ for all $v\in \R^{\infty}$. Here $\R^{\infty}$ is the set of compactly supported sequences, equipped with the norm:
  \begin{equation*}
    \norm{v}_{\mathit{osc}}:=\max_{n\in \N} v_{n}-\min_{n\in \N}v_{n}.
  \end{equation*}
\end{theorem}

\begin{remark}
  The norm $\nu_{R}$ constructed in this article is defined more generally on $\conto_0(M,\xi)$ for prequantization bundles $(M,\xi,R)$ over closed symplectically aspherical manifolds $(W,\omega)$; the only use of the Hamiltonian function $H$ is to prove that the norm is unbounded.
\end{remark}

\begin{remark}
 The hypothesis about the Hamiltonian function $H:W\to \R$ in Theorem \ref{thm : main thm} (and the conclusion about the quasi-isometric embedding of $\R^{\infty}$) are inspired by \cite{Usher}. For example on $(W,\omega)=(\R^2/\Z^2\times W',\d x\wedge \d y\oplus \omega')$, where $(W',\omega')$ is symplectically aspherical (with $W'$ possibly reduced to a point), the Hamiltonian function $H(x,y,z)=\sin(2\pi x)$ satisfies the hypothesis of Theorem \ref{theorem:main}. More examples can be found in \cite{Usher} and \cite[\S 5.1]{schwarz}.
\end{remark}

\begin{definition}\label{definition:prequantization-space}
  Say that $(M,\xi,R)$ is a \emph{prequantization space} over $(W,\omega)$ provided $R$ is a Zoll Reeb flow on $(M,\xi)$, i.e. it induces a free $S^1=\R/\Z$ action, and there is a symplectomorphism:
  \begin{equation*}
    (M/S^{1},\d\alpha)\to (W,\omega),
  \end{equation*}
 where $\alpha$ is the contact form dual to $R$ and $\d\alpha$ descends to $M/S^{1}$ because $\d\alpha(R,-)=0$. 
\end{definition}
\begin{remark}
  Definition \ref{definition:prequantization-space} equips $\omega$ with a lift to an integral cohomology class: the negative Euler class of the circle bundle $M\to M/S^{1}$.
\end{remark}

\begin{lemma}\label{lemma:hypertight-is-aspherical}
  A prequantization space $(M,\xi,R)$ over $(W,\omega)$ is \emph{hypertight}, that is to say, $R$ has no non-constant contractible periodic orbits, if and only if $W$ is $\omega$-aspherical, i.e., $\omega(\pi_{2}(W))=0$.
\end{lemma}
\begin{proof}
This is well known and straighforward. Consider the homotopy exact sequence $ \pi_2(W)\xrightarrow{\partial}\pi_1(S^1)\simeq \Z
    \xrightarrow{i}\pi_1(M)$.  By applying Stokes' Theorem we get $\omega(\pi_2(W))=\operatorname{im}(\partial)$. Therefore  $\omega(\pi_2(W))=0$ if and only if $i$ is injective, which is equivalent to the fiber class having infinite order in $\pi_1(M)$, or equivalently, to hypertightness of $R$.
\end{proof}
The combination of Definition \ref{definition:prequantization-space} and Lemma \ref{lemma:hypertight-is-aspherical} implies that the hypothesis of Theorem \ref{theorem:main} is equivalent to the hypothesis that $(M,\xi,R)$ has a hypertight and Zoll Reeb flow $R$. This is the perspective adopted in the bulk of the paper. Both hypotheses, hypertight and Zoll, are crucial to our construction of $\nu_{R}$.

\subsection{Ideas and the engine of the proof}
\label{sec:ideas-proof-overview}

The norm we construct is inspired by the aforementioned spectral norm on $\mathrm{Ham}(W,\omega)$, in particular, its Floer theoretic version developed by \cite{schwarz,oh-2005-duke}. Our construction fixes a Zoll\footnote{Throughout ``Zoll'' means that the flow is a free $\R/\Z$ action.} hypertight Reeb vector field $R$ on a contact manifold $(M,\xi)$, and associates to each contact isotopy:\footnote{Henceforth written simply $\varphi_{t}$, with $t\in[0,1]$ acting as a placeholder for the isotopy parameter; thus $R_{st}$ denotes the isotopy $t\mapsto R_{st}$, whereas $R_{s}$ denotes the single contactomorphism at time $s$.} $$t\in[0,1] \mapsto \varphi_{t}\in \mathit{Cont}_0(M,\xi)\text{ with }\varphi_{0}=\id,$$ a norm:
\begin{equation}
  \label{eq:1}
  \nu_{R}(\varphi_{t}):=\lceil c_{R}(\varphi_{t})\rceil+\lceil c_{R}(\varphi_{t}^{-1})\rceil,  
\end{equation}
where $c_{R}$ is a spectral selector defined using Floer-theoretic methods. The proof of the main result involves four steps:
\begin{enumerate}[label=(\Alph*)]
\item\label{stepA} define the spectral selectors $c_{R}(\varphi_{t})$ for contact isotopies;
\item\label{stepB} prove that $\nu_{R}$ descends to the contactomorphism group;
\item\label{stepC} prove that $\nu_{R}$ is a conjugation invariant norm on $\mathit{Cont}_{0}(M)$;
\item\label{stepD} prove that $\nu_{R}$ admits a quasi-isometric embedding of $\R^{\infty}$.
\end{enumerate}

Below we explain the terms \emph{spectral selectors} and \emph{descends to the contactomorphism group} used in this strategy, and introduce a few more background notions; in \S\ref{sec:engine} we state the main technical result used to establish \ref{stepA} through \ref{stepD}.

\subsubsection{Spectrality}
\label{sec:spectrality}

The word \emph{spectral} is to be understood in the sense introduced by Sandon \cite{sandonmetrique}: $c_{R}(\varphi_{t})$ is the length of a translated point of $\varphi_{t}$ relative $R$. First we recall the preliminary notion of the \emph{discriminant}:
\begin{definition}\label{definition:discriminant}
  If $\kappa\subset \pi_{0}(\Lambda M)$ is a collection of free homotopy classes (e.g., $\kappa$ could be all free homotopy classes, or $\kappa$ could be the contractible free homotopy class), then we define the \emph{$\kappa$-discriminant} to be those contact isotopies $\varphi_{t}$ such that
  \begin{itemize}
  \item $\varphi_{1}$ has a fixed point $x$
  \item $\d\varphi_{1,x}$ acts as the identity on $(TM/\xi)_x$
  \item the loop $t\mapsto \varphi_{t}(x)$ lies in $\kappa$.
  \end{itemize}
  In the special case when $\kappa$ is the contractible class, we refer to the $\kappa$-discriminant as the \emph{universal discriminant}.
\end{definition}
One should imagine that the discriminant is a singular hypersurface of codimension $1$ in the space of all contact isotopies.

The \emph{spectrum} used in this paper is:
\begin{definition}\label{definition:spectrum}
  Let $\kappa$ be a collection of free homotopy classes, as above. The $\kappa$-\emph{spectrum of lengths of translated points of $\varphi_{t}$ relative $R$} is the set:
  \begin{equation*}
    \mathit{Spec}_{R}(\varphi_{t},\kappa):=\set{s:\varphi_{t}^{-1}R_{st}\text{ lies on the $\kappa$-discriminant}}.
  \end{equation*}
  A function $\varphi_{t}\mapsto c_{R}(\varphi_{t})$ is a $\kappa$-\emph{spectral selector} if $c_{R}(\varphi_{t})\in \mathit{Spec}_{R}(\varphi_{t},\kappa)$.

  In the special case when $\kappa=\pi_{0}(\Lambda M)$, then we just say ``spectrum'' and ``spectral selector,'' and write $\mathit{Spec}_{R}(\varphi_{t})$.

  In the special case when $\kappa$ is the contractible class, then we say ``universal spectrum'' and ``universal spectral selector.'' This spectrum can be thought of as the spectrum of the lift of $\varphi_{t}$ to the universal cover of $M$.
\end{definition}

\subsubsection{Descending to the contactomorphism group}
\label{sec:desc-cont-group}

It is a well-known fact that $\mathit{Spec}_{R}(\varphi_{t},\kappa)$ is a closed and nowhere dense set (\cite[Lemma 2.11]{albers}). Thus, any continuous $\kappa$-spectral selector descends from the group of all contact isotopies to the universal cover of $\mathit{Cont}_{0}(M)$.

However, in our context, no continuous spectral selector (relative a 1-periodic Reeb flow $R$) descends to $\mathit{Cont}_{0}(M)$. Indeed, any continuous spectral selector must satisfy $c_{R}(R_{st})-c_{R}(\id)=s$, and taking $s=1$ yields a contradiction if $c_{R}$ descends to $\mathit{Cont}_{0}(M)$ and $R$ is $1$-periodic.\footnote{This is in contrast with the symplectic spectral invariant constructed by \cite{schwarz}, which uses mean-zero Hamiltonian generators to obtain spectral invariants defined directly on $\mathit{Ham}(M)$.}

\subsubsection{Conjugation invariance}
\label{sec:conj-invar}

Another problem which plagues the contact world is that \emph{no continuous spectral invariant is conjugation invariant}. The method employed by \cite{sandonmetrique} to deal with this problem is to use a $1$-periodic Reeb flow and apply \emph{floor and ceiling functions} to the spectral invariants (snapping them to integers). This is the same strategy we employ in \eqref{eq:1} to achieve conjugation invariance.

\subsubsection{Symmetrization}
\label{sec:symmetrization}

One method to fix the ambiguity explained in \S\ref{sec:desc-cont-group} is to directly emulate the symplectic spectral norm of \cite{oh-2005-duke} and define:
\begin{equation*}
  \gamma_{R}(\varphi_{t}):=c_{R}(\varphi_{t})+c_{R}(\varphi_{t}^{-1}),
\end{equation*}
as then it holds that $\gamma_{R}(R_{st})=\gamma_{R}(\id)$ for all $s\in \Z$. Unfortunately, $\gamma_{R}$ is not conjugation invariant, and it is also degenerate. Our formula \eqref{eq:1} fixes both problems.

\subsubsection{The engine of the proof}
\label{sec:engine}

Step \ref{stepA} concerns the construction of spectral selectors; in fact, the key output of \ref{stepA} is spectral selectors satisfying:
\begin{theorem}\label{theorem:main-engine}\label{thm : univ spec sel}
  Let $R_0$ be a hypertight Reeb flow on a compact contact manifold $(M,\xi)$. For any other Reeb flow $R$ on $M$, there exists a spectral selector $c_{R}$ satisfying:
  \begin{enumerate}
  \item\label{item:universal-spectrality} (universal spectrality) $c_{R}$ is a universal spectral selector,
  \item\label{item:sub-additivity} (subadditivity) $c_{R}(\varphi_{t}\psi_{t})\le c_{R}(\varphi_{t})+c_{R}(\psi_{t})$,
  \item\label{item:monotonicity} (monotonicity) $\phi_{t}\preceq\psi_{t}$ implies $c_{R}(\phi_{t})\leq c_{R}(\psi_{t})$; see \S\ref{sec:orderability} below,
  \item\label{item:normalization} (normalization) $c_{R}(R_{st})=s$ for all $s\in \R$.
  \end{enumerate}
\end{theorem}

Let us briefly explain the underlying idea of the construction, which is based on the ``contact Floer cohomology approach'' of \cite{MerryUljarevic2019,UljarevicZhang2022,uljarevicNS,djordjević2025quantitativecontacthamiltoniandynamics,cant-JTA-2025,cant-hedicke-kilgore-arXiv-2023,cant-JFPTA-2026,cant-kilgore-zhang-arXiv-2026}. We build a category whose objects are Floer homology vector spaces $\mathit{HF}(\varphi_{t},J)$ associated to Hamiltonian extensions of contact isotopies $\phi_{t}$, and whose morphisms are continuation maps. To each contact isotopy $\phi_{t}$ in the complement of the universal discriminant (Definition \ref{definition:discriminant}), we associate a Hamiltonian isotopy $\varphi_{t}$ of the symplectization which agrees with a negatively reparametrized Reeb flow near the negative end and with the lift of $\phi_{t}$ to $SM$ near the positive end (see \S\ref{sec:hamiltonian-systems-on-SM}). Under the hypertightness assumption, we define the Floer homology $\mathit{HF}(\varphi_{t},J)$ for such Hamiltonian extensions and suitable almost complex structures $J$; although these choices are not unique, different choices for the same $\phi_{t}$ yield isomorphic Floer homologies via ``flat'' continuation maps, so we informally write $\mathit{HF}(\phi_{t})$. Moreover, we show that $\mathit{HF}(R_{-\epsilon t})=0$ for $\epsilon>0$, whereas for any non-negative contact isotopy $\psi_{t}$ we exhibit a distinguished non-zero unit element $1_{\psi_{t}}\in \mathit{HF}(\psi_{t})\setminus\set{0}$. We then define, for any contact isotopy $\phi_{t}$,
\begin{equation*}
  c_{R}(\phi_{t})=\inf\left\{s\in\R\ \left|\ \parbox{8.0cm}{there exist a non-negative contact isotopy $\psi_{t}$ and a continuation map $\mathit{HF}(\phi_{t}^{-1}R_{st})\to \mathit{HF}(\psi_{t})$ hitting $1_{\psi_{t}}$}\right.\right\}.
\end{equation*}

The following result comprises the steps \ref{stepB}, \ref{stepC}, \ref{stepD} of the outline.
\begin{theorem}\label{thm : dist}\label{theorem:BCD}
  Assume Theorem \ref{theorem:main-engine} and the hypotheses of Theorem \ref{theorem:main}; then, for a hypertight Zoll Reeb flow $R$, it holds that $\nu_{R}$ as in \eqref{eq:1} is a conjugation invariant norm on $\mathit{Cont}_{0}(M)$ and there is a quasi-isometric embedding $(\R^{\infty},\|\cdot\|_{osc})\to \mathit{Cont}_{0}(M)$.
\end{theorem}
Theorem \ref{theorem:BCD} is proved in \S\ref{sec:proofs-of-BCD-theorems}, and Theorem \ref{theorem:main-engine} in \S\ref{sec:symplectic-cohomology}. 
Following the same arguments used in the proof of \ref{stepB}, we obtain a result of potentially independent interest about the quantity considered in \S\ref{sec:symmetrization}:
\begin{theorem}\label{theorem:spectral-oscillation-energy}
  If $c_{R}$ is a spectral selector satisfying the conclusions of Theorem \ref{theorem:main-engine}, and $R$ is a hypertight Zoll Reeb flow on $M$, then:
  \begin{equation*}
    \gamma_{R}(\varphi_{t})=c_{R}(\varphi_{t})+c_{R}(\varphi_{t}^{-1})
  \end{equation*}
  is a (non conjugation-invariant) pseudo-norm that descends to $\mathit{Cont}_{0}(M)$. Moreover, for $\varphi\in\mathit{Cont}_{0}(M)$, we have $\gamma_R(\varphi)=0$ if and only if there exists $s\in\R$ such that $\varphi=R_{s}$.
\end{theorem} 

\subsubsection{Orderability}
\label{sec:orderability}

There is a natural bi-invariant relation $\cleq$ on the group of contact isotopies; we write $\varphi_{t}\preceq\psi_{t}$ if there is a smooth family: $$(s,t)\in [0,1]^{2}\mapsto \varphi_{s,t}\in \mathit{Cont}(M,\xi)$$
such that $\varphi_{s,0}=\id$, $\varphi_{0,t}=\varphi_{t}$, $\varphi_{1,t}=\psi_{t}$, and $s\mapsto \varphi_{s,1}$ is a non-negative path in the contactomorphism group (that is to say, each path $s\mapsto \varphi_{s,1}(x)$ is never negatively transverse to $\xi$). This relation descends to a relation on the universal cover of $\conto(M,\xi)$ and is the relation introduced in \cite{eliashberg-polterovich-gafa-2000}; see \cite{allais2023spectral,arlove2025spectralselectorsstronglyorderable,cant-hedicke-kilgore-arXiv-2023,hedicke2024nonorderabilitycontacthofernorm,cant-kilgore-zhang-arXiv-2026}. In our context (hypertight Reeb flow), it is known the descended relation on the universal cover is a partial order; see \cite{AFM15,CCDR} (this also follows from Theorem \ref{theorem:main-engine}).

\subsubsection{The state of the art}
\label{sec:state-of-art}

Although selectors satisfying \ref{item:universal-spectrality}, \ref{item:sub-additivity}, \ref{item:monotonicity}, or \ref{item:normalization} have been constructed in the presence of a Zoll hypertight Reeb flow, no previous construction provides all four. In particular the Rabinowitz--Floer theory constructions of \cite{AFM15} yield \ref{item:universal-spectrality}, \ref{item:monotonicity},\footnote{While \cite{AFM15} do not discuss monotonicity with respect to the order relation $\preceq$, it is possible to deduce \ref{item:monotonicity} from their set-up using \cite[Lemma 2.5(1)]{FPR}.} and \ref{item:normalization}, but sub-additivity \ref{item:sub-additivity} is not established, principally because the product structure on Rabinowitz Floer homology  was not developed in \cite{AFM15}. On the other hand, the order-theoretic selectors of \cite{allais2023spectral,arlove2025spectralselectorsstronglyorderable} satisfy \ref{item:sub-additivity}, \ref{item:monotonicity}, and \ref{item:normalization}, but there spectrality \ref{item:universal-spectrality} is not clear.

The spectral selectors constructed in \cite{allais2024spectral} for standard contact lens spaces, are associated to a Zoll but not hypertight Reeb flow.\footnote{This lack of hypertightness appears to obstruct the existence of unbounded conjugation-invariant norms on the contactomorphism group; see \cite[Proposition 5.3]{allais2024spectral} for some evidence supporting this assertion.}

For prequantization bundles over closed \emph{positively monotone} symplectic manifolds (with minimal first Chern number at least two), spectral invariants with similar properties were announced in \cite{ASZ16}. If $M\to W$ denotes such a prequantization bundle, their construction uses Lagrangian Floer theory for the Lagrangian correspondence in $SM\times W$ (with the reversed symplectic form on $W$). Their result does not require an exact symplectic filling of $M$. It is likely that the Lagrangian Floer theory of \cite{ASZ16} admits a variation for arbitrary hypertight prequantizations (i.e., without requiring the first Chern class of the base to vanish on spherical classes); see \cite[\S2.3]{shelukhin-chord-arXiv-2026} and similar applications of SFT compactness to those in \cite[\S5]{biran-khanevsky-CMH-2013}, \cite[\S3.4]{sun-uljarevic-varolgunes-GAFA-2026}, and \cite[\S3]{bae-kang-kim-arXiv-2026}.

\subsubsection{Approach of the paper}
\label{sec:approach-paper}

As mentioned above, our construction is based on the so-called ``contact Floer cohomology'' \cite{MerryUljarevic2019,UljarevicZhang2022,uljarevicNS,djordjević2025quantitativecontacthamiltoniandynamics,brocic-cant-JFPTA-2024,cant-JTA-2025,cant-hedicke-kilgore-arXiv-2023,cant-JFPTA-2026,cant-kilgore-zhang-arXiv-2026}; there one assumes the contact manifold $(M,\xi)$ admits a strong symplectic filling $(W,\omega)$ whose symplectic cohomology groups (defined à la \cite{seidel-CDM-2008,Ritter2013}) satisfy a particular non-triviality condition (the unit is not eternal).

These symplectic cohomology based results results do not \textit{a priori} apply to prequantization bundles $(M,\xi)$; for instance, in the obvious strong filling of $(M,\xi)$ as a negative line bundle, the unit is known to \emph{be} eternal (in fact, over an aspherical base, it is known to vanish); see \cite{oancea-JSG-2008}, \cite{cant-hedicke-kilgore-arXiv-2023} and \cite[\S1.8]{cant-JFPTA-2026}. One could hope to find other fillings of $(M,\xi)$ with better symplectic cohomology, but this seems unlikely to work in all cases. Additionally, the symplectic cohomology based approaches generally cannot distinguish two free homotopy classes in $(M,\xi)$ which become equal in the filling $W$, and for this reason it is unclear how to satisfy \ref{item:universal-spectrality}.

To overcome these problems, we work directly with the symplectization of $(M,\xi)$ rather than with a filling. As in \cite{BEHWZ-GT-2003,AFM15}, the compactness issues stemming from the negative end of the symplectization is compensated by the hypertightness of the Reeb flow: using SFT compactness arguments, we show the symplectic homology of the symplectization is well defined, has a well-behaved product structure and has the necessary non-triviality condition needed to define spectral selectors following the scheme of \cite{cant-JFPTA-2026}.

\subsubsection{On an equivariant contact Floer cohomology approach}
\label{sec:an-equiv-appr}

The paper \cite{cant-kilgore-zhang-arXiv-2026} also purports to construct spectral selectors for prequantization spaces $(M,\xi,R)$ over symplectically aspherical bases $(W,\omega)$, provided that the prequantization space is non-primitive:

\begin{definition}\label{definition:non-primitive}
  A prequantization space $(M,\xi,R)$ is \emph{non-primitive} if there is another prequantization space $(M',\xi',R')$ such that $(M'/(\Z/m\Z),\overline{\alpha'})$ and $(M,\alpha)$ are stricly contactomorphic for some $m>1$. Here $\alpha$ is the contact form associated to $R$ and $\overline{\alpha'}$ to $\frac{1}{m}\overline{R'}$ where $\overline{R'}$ denotes
the Reeb vector field induced by $R'$ on the quotient.\footnote{The quotient by $\Z/m\Z$ uses the obvious action on $M'$ inherited from the Zoll Reeb flow $R'$.}
\end{definition}

The downside of \cite{cant-kilgore-zhang-arXiv-2026} is that the resulting spectral selectors $c_{\mathit{CKZ}}(\varphi_{t})$ have not been shown to be universally spectral. They are only known to be valued in the spectrum $\mathit{Spec}(\varphi_{t};\kappa)$ consisting of those orbits in $M$ which project to contractible orbits in $W$; therefore $\kappa$ consists of all free homotopy classes of multiples of the fiber class of $M\to W$ (not just the contractible class, as we require in Theorem \ref{theorem:main-engine}).

However, in certain cases, there is a covering space trick one can employ to extract a universally spectral selector from this set-up. More precisely,  if one can find a sequence of finite covering spaces $\pi_n : E_{n}\to M$, where $E_n$ is a non-primitive prequantization such that $\pi_n^*\alpha_M=m_n\alpha_{E_n}$ with $\underset{n\to+\infty}\lim m_n=+\infty$, then the limit supremum of the $c_{CKZ}$ spectral selectors applied to lifts of contact isotopies of $M$ to $E_n$ satisfies Theorem \ref{theorem:main-engine}.\footnote{The spectral selector $c_{\mathit{CKZ}}$ depends on a choice of Reeb flow; in this case, we use the Reeb flow lifted from $M$, so as to ensure a common universal spectrum for an isotopy of $M$ and its lift to $E_{n}$.}

This trick is less general than what we require for our statement Theorem~\ref{theorem:main}, since not every hypertight prequantization space $M$ admits such a sequence of coverings.

We also emphasize that this trick only replaces the output of Theorem~\ref{theorem:main-engine}; the actual proof of Theorem~\ref{theorem:main} using this output remains a significant part of our argument. Finally, the general construction Theorem~\ref{theorem:main-engine} (for all hypertight manifolds) is of independent interest, and it is used in our further applications Theorem~\ref{theorem:non-squeezing} and Theorem~\ref{theorem:na-acc-application} below. 

\subsubsection{Other approaches}
\label{sec:on-other-approaches}

Similar covering space tricks to those employed in \S\ref{sec:an-equiv-appr} could be hoped to apply in other cases where one has ``non-universally spectral'' spectral selectors; we have only chosen \cite{cant-kilgore-zhang-arXiv-2026} for demonstration. For instance, one could hope to apply the strongly orderable selector approach of \cite{allais2023spectral,arlove2025spectralselectorsstronglyorderable} (using \cite{CCDR}), or the in-progress Lagrangian Floer homology approach of \cite{ASZ16}\footnote{Although it is plausible that the Floer theoretic method \cite{ASZ16} can localize to free homotopy classes} in the presence of suitable sequence of covering spaces.

\subsection{Applications and further discussion}
\label{sec:appl-furth-disc}

Theorem \ref{theorem:non-squeezing} and Theorem \ref{theorem:na-acc-application} below illustrate two further applications of our construction: refining contact non-squeezing results through a contact spectral capacity, and proving the non-autonomous Weinstein conjecture for certain hypertight contact manifolds.

The norm considered in Theorem \ref{thm : dist} can be used to study other conjugation invariant norms, in particular, (some variant of) the Fraser--Polterovich--Rosen (FPR) norm \cite{FPR} and the Colin--Sandon oscillation norm \cite{discriminante}.

\subsubsection{Comparison with the FPR norm}

Suppose $(M,\xi)$ is a compact \emph{orderable} (\S\ref{sec:orderability}) contact manifold admitting a $1$-periodic Reeb flow $R$. Given a contact isotopy $\varphi_{t}$ one can define the integer-valued order measurement:
\begin{equation*}
  \ell_{R}(\varphi_{t}):=\inf\set{n\in \Z:\varphi_{t}\preceq R_{nt}}\in \Z;
\end{equation*}
see \cite{FPR}. We prove:
\begin{theorem}\label{theorem:FPR}
  If $R$ is a Zoll hypertight Reeb flow, and $\nu_{R}$ is the measurement \eqref{eq:1} from a spectral selector $c_{R}$ satisfying the conclusions of Theorem \ref{theorem:main-engine}, then:
  \begin{equation*}
    \nu_{R}(\varphi_{t})\le \ell_{R}(\varphi_{t})+\ell_{R}(\varphi_{t}^{-1}).
  \end{equation*}
\end{theorem}
\begin{remark}
  It is unclear whether $\varphi_{t}\mapsto \ell_{R}(\varphi_{t})+\ell_{R}(\varphi_{t}^{-1})$ descends to the contactomorphism group, however, one can always ``push it down'' via infimization:
  \begin{equation*}
    N_{\mathit{FPR}}'(\varphi_{1}):=\inf\set{\ell_{R}(\varphi_{t})+\ell_{R}(\varphi_{t}^{-1}):\varphi_{t}\text{ generates }\varphi_{1}}.
  \end{equation*}
  Theorem \ref{theorem:BCD} and \ref{theorem:FPR} then prove that $N_{\mathit{FPR}}'$ is an unbounded conjugation invariant norm on $\mathit{Cont}_{0}(M,\xi)$, when $R$ is a Zoll hypertight Reeb flow and the symplectic quotient $W=M/S^{1}$ satisfies the hypothesis of Theorem \ref{theorem:main}.
\end{remark}
\begin{remark}\label{rem:equivalence of norms}
  The norm introduced in \cite{FPR} is given by the formula:
  \begin{equation*}
    N_{\mathit{FPR}}(\varphi_{1}):=\inf\set{\max\set{\ell_{R}(\varphi_{t}),\ell_{R}(\varphi_{t}^{-1})}:\varphi_{t}\text{ generates }\varphi_{1}}.
  \end{equation*}
  It is known that, in the present context (Zoll Reeb flow), that $$N_{\mathit{FPR}}(\varphi_{1})\le N_{\mathit{FPR}}'(\varphi_{1});$$ see the proof of \cite[Proposition 5.3]{allais2024spectral}.

  We conjecture that, for a Zoll and hypertight Reeb flow $R$, $N_{\mathit{FPR}}$ and $N_{\mathit{FPR}}'$ are equivalent norms on $\mathit{Cont}_{0}(M,\xi)$.
\end{remark}

\subsubsection{Comparison with the oscillation norm}

Let us now compare the norm $\nu$ of Theorem \ref{thm : dist} with the Colin-Sandon oscillation norm \cite{discriminante}. Their norm is defined in terms of certain ``basic'' contact isotopies $\varphi_{t}$ satisfying an additional two properties:
\begin{itemize}
\item (\emph{monotone}) the paths $t\mapsto \varphi_{t}(p)$ are transverse to the contact hyperplanes for each $p\in M$, (so either everywhere positive or everywhere negative, since we assume $M$ is cooriented and connected),
\item (\emph{embedded}) for each pair $s_{1}\ne s_{2}$ in $[0,1]$, $\varphi_{s_{1}t}\varphi_{s_{2}t}^{-1}$ does not lie on the discriminant; see Definition \ref{definition:discriminant}.
\end{itemize}

First one defines a measurement $\widetilde{\nu_{\mathrm{osc}}^+} : \widetilde{\conto}(M,\xi)\to \N$ by:
\begin{equation*}
  \widetilde{\nu_{\mathrm{osc}}^+}(\tphi)=\min\left\{ k\in\N\ \left|\
      \parbox{8cm}{there exist $N\in \N$ embedded monotone isotopies $(\varphi_t^1),\ldots,(\varphi_t^N)$ starting at the identity,
        $k$ of which are positive,
        and $[\varphi_t^1\circ\cdots\circ\varphi_t^N]=\tphi$}\right.\right\},
\end{equation*}
where $[\varphi_{t}]$ signifies the homotopy class of $\varphi_{t}$ with $\varphi_{0},\varphi_{1}$ fixed. The \emph{oscillation norm} on $\conto(M,\xi)$ is defined as follows:
\[\nu_{\mathrm{osc}} :\conto(M,\xi)\to\N  \quad \varphi\mapsto \inf\{\widetilde{\nu_{\mathrm{osc}}^+}(\tphi)+\widetilde{\nu^+_{\mathrm{osc}}}(\tphi^{-1})\ |\ \Pi(\tphi)=\varphi\},\]
where $\Pi$ denotes the projection from the universal cover. We prove the following theorem in \S\ref{sec:proofs-of-BCD-theorems}.
\begin{theorem}\label{prop: comparison with colin-sandon oscillation}
  If $R$ is a Zoll hypertight Reeb flow, and $\nu_R$ is the measurement \eqref{eq:1} constructed from a spectral selector $c_R$ satisfying the conclusions of Theorem \ref{thm : univ spec sel}, then
  $\nu_{R}\leq \nu_{\mathrm{osc}}$. 
\end{theorem}

\subsubsection{Applications to contact non-squeezing and contact displacement energy}\label{sec:non-squeezing}

As in \cite{San2011,arlove2024contactnonsqueezingvariousclosed,cant-JFPTA-2026}, the spectral selector of Theorem \ref{thm : univ spec sel} can be used to define a contact capacity.
\begin{definition}
  Let $c_{R}$ be a spectral selector. The contact spectral capacity associated to $c_{R}$ is defined on open sets by the formula:
  \begin{equation*}
    C_{R}(U):=\sup\set{c_{R}(\varphi_{t}):\varphi_{t}\text{ is supported in }U}.
  \end{equation*}
\end{definition}

The contact spectral capacity satisfies a version of the well-known energy-capacity inequality from symplectic geometry:
\begin{proposition}\label{proposition:contact-energy-capacity}
  Let $c_{R}$ be a spectral selector satisfying the conclusions of Theorem \ref{theorem:main-engine}. If $c_{R}(\psi_{t})\le 0$ and $\psi_{1}$ displaces $U$, then $C_{R}(U)\le c_{R}(\psi_{t}^{-1})$.
\end{proposition}
\begin{proof}
  The argument follows the lines of the usual symplectic proof as in \cite[\S2.1.3]{ginzburg-progr-math-2005}; see, e.g., {\cite[Theorem 8]{cant-JFPTA-2026}}.
\end{proof}
\begin{proposition}\label{proposition:contact-energy-capacity-2}
  Let $c_{R}$ be a spectral selector satisfying the conclusions of Theorem \ref{theorem:main-engine}. If $\psi_{t}$ is any contact isotopy and $\psi_{1}$ displaces $U$ from the Reeb trace of $U$, then $C_{R}(U)\le\gamma_{R}(\psi_{t})$, where $\gamma_{R}$ is as in \S\ref{sec:symmetrization}.
\end{proposition}
\begin{proof}
  Note that $R_{-s}\psi_{1}$ displaces $U$ from itself for all $s$; thus we may pick $s=c_{R}(\psi_{t})$ (so that $c_{R}(R_{-st}\psi_{t})\le 0$ by \ref{item:sub-additivity} and \ref{item:normalization}), and Proposition \ref{proposition:contact-energy-capacity} gives $C_{R}(U)\le c_{R}(\psi_{t}^{-1}R_{st})$. Then sub-additivity \ref{item:sub-additivity} and normalization \ref{item:normalization} yield the desired answer.
\end{proof}

In the case of a 1-periodic Reeb flow, the contact spectral capacity satisfies an important invariance condition:
\begin{proposition}\label{proposition:capacity-invariance}
  Suppose that $R$ is 1-periodic and $c_{R}$ is a spectral selector satisfying the conclusions of Theorem \ref{theorem:main-engine}. Then for each $g\in \mathit{Cont}_{0}(M,\xi)$, it holds that: $$\lceil C_{R}(U)\rceil=\lceil C_{R}(g(U))\rceil.$$
\end{proposition}
\begin{proof}
  This follows directly from Lemma \ref{lem: conjugation invariance}.
\end{proof}

The spectral selector and the contact spectral capacity constructed in \cite{arlove2024contactnonsqueezingvariousclosed,cant-JFPTA-2026} already enjoy these properties. However, the universal spectrality \ref{item:universal-spectrality} of the selector constructed here allows us to bound from below the capacity of a larger class of domains; this can be used to strengthen the non-squeezing result of \cite{arlove2024contactnonsqueezingvariousclosed} in certain cases.
\begin{theorem}\label{theorem:non-squeezing}
  Let $(M,\xi)$ be a closed contact manifold with a hypertight Zoll Reeb flow $R$ and let $W^{2n}=M/(\R/\Z)$ be the quotient by the free circle action equipped with the induced (integral) symplectic form (induced by $\d\alpha$ where $R$ is the Reeb field of $\alpha$). Let $\pi:M\to W$ denote the projection map.

  Let $V^{2n-2}$ be an open symplectic manifold and consider:
  \begin{itemize}
  \item a symplectic embedding $e_{1}:D(2a_{1})\times V\to W$, 
  \item a symplectic embedding $e_{2}:B(a_{2})\to W$,
  \item open sets $U_{1}=\pi^{-1}(e_{1}(D(a_{1})\times V))$ and $U_{2}=\pi^{-1}(e_{2}(B(a_{2})))$,
  \end{itemize}
  where $D(a)$ and $B(a)$ are the open disk and ball of capacity $a$. Then:
  \begin{equation*}
    C_{R}(U_{1})\le a_{1}\text{ and }C_{R}(U_{2})\ge a_{2}.
  \end{equation*}
  In particular, if $a_{1}\le k<a_{2}$ holds for some positive integer $k$, then there is no contact isotopy taking $U_{2}$ into $U_{1}$.
\end{theorem}

\begin{remark}
  In \cite{arlove2024contactnonsqueezingvariousclosed}, a similar result was proved under the additional assumption that $a_{2}<d$, if the prequantization space is a $d$-fold iterated tensor product of a primitive prequantization space. The results of \cite{arlove2024contactnonsqueezingvariousclosed} therefore only yield non-squeezing phenomena for non-primitive prequantization spaces. For an example where \cite{arlove2024contactnonsqueezingvariousclosed} does not apply, one may consider a prequantization space $(M,\alpha)$ over:
  \[(\mathbb R^4/\mathbb Z^4, \omega=pdx_1\wedge dy_1+qdx_2\wedge dy_2),\] where $p,q\in\mathbb N_{\geq 2}$. If $p$ and $q$ are coprime, then $\omega$ is primitive, and \cite{arlove2024contactnonsqueezingvariousclosed} does not establish non-squeezing phenomena. In contrast, Theorem \ref{theorem:non-squeezing} applies in this setting.
\end{remark}

\subsubsection{Question on unboundedness}
\label{sec:quest-unbo}

To date, unboundedness (i.e., admitting an unbounded conjugation invariant norm) of the contactomorphism group $G=\mathit{Cont}_{0}(M,\xi)$, or the universal cover of $G$, has only ever been established for contact manifolds $(M,\xi)$ admitting a positive loop of contactomorphisms. To the authors' knowledge, the following question is open.\footnote{A related question, in the presence of a positive loop, was raised by Hedicke and Shelukhin \cite{hedicke2024nonorderabilitycontacthofernorm} for the contact Hofer norm of \cite{shelukhin-JSG-2017} (which is not conjugation invariant): are there contact manifolds admitting a positive loop of contactomorphisms whose contact Hofer norm is unbounded on $\mathit{Cont}_{0}(M,\xi)$? They expect a positive answer, and announce that the question will be investigated in \cite{ASZ16}.}

\begin{question}
  Does there exist a contact manifold $(M,\xi)$ that does not admit a positive loop of contactomorphisms and such that $\mathit{Cont}(M,\xi)$ or its universal cover is unbounded?
\end{question}

The ``relative'' analogue of this question (where the group of contactomorphisms is replaced by a Legendrian isotopy class) has some partial answers in \cite{arlove2025invariantdistancesspaceslegendrians}.

\subsubsection{Applications to the non-autonomous Weinstein conjecture}
\label{item:non-autonomous-weinstein}

Let us say that a path $s\in [0,\infty)\mapsto \varphi_{s}$ in the contactomorphism group $\mathit{Cont}(M)$ is \emph{uniformly positive} provided that: $$\alpha_{\varphi_{s}(p)}(\textstyle\frac{\d}{\d s}\varphi_{s}(p))\ge \delta>0$$ for some constant $\delta$, for some choice of contact form $\alpha$. Recall the notion of a \emph{discriminant point} \S\ref{sec:cont-isot-discr} (briefly, a translated point \S\ref{sec:spectrality} of length zero).

\begin{question}\label{question:na-acc}
  Fix a closed contact manifold $M$. Is it the case that, for all uniformly positive isotopies $\varphi_{s}$ satisfying $\varphi_{0}=\id$, it holds that:
  \begin{enumerate}
  \item\label{item:na-acc-1} $\varphi_{s}$ has a discriminant point for some $s>0$?
  \item\label{item:na-acc-2} $\varphi_{s}$ has a discriminant point for some $s\ge L$, for any $L>0$?
  \end{enumerate}
  If the answer to \ref{item:na-acc-1} is ``yes'' then we say $M$ verifies the \emph{non-autonomous Weinstein conjecture}; if the answer to \ref{item:na-acc-2} is ``yes'' then we say $M$ satisfies the \emph{non-autonomous recurrence property}.
\end{question}
\begin{remark}
  The non-autonomous Weinstein conjecture is open in general for closed contact manifolds $(M,\xi)$, as far as the authors know. However, the non-autonomous recurrence property is not true in general, and it fails on $(S^{2n-1},\xi_{\mathrm{std}})$ for $n\ge 2$ by the counterexamples of \cite{Cant,cant-hedicke-GD-2025} and on the ideal boundaries of $W\times \C$ for any finite-type Weinstein manifold $W$ of positive dimension by the work of \cite{hedicke2024nonorderabilitycontacthofernorm}.
\end{remark}

A direct corollary of Theorem \ref{theorem:main-engine} is a resolution of Question \ref{question:na-acc} in the presence of a suitably non-trivial loop of contactomorphisms; the ideas used in the sequel are a variation of those employed in \cite[Theorem 1.1 and Remark 1.3]{AFM15}, \cite[\S1.7.1, Theorem 16]{cant-JFPTA-2026}, and \cite{arlove2025spectralselectorsstronglyorderable}.
\begin{theorem}\label{theorem:na-acc-application}
  Suppose that $M$ is a compact contact manifold admitting a spectral selector $c_{R}$ satisfying the conclusions of Theorem \ref{theorem:main-engine}. If $\phi_{t}\in \mathit{Cont}(M)$, $t\in \R/\Z$, is a loop of contactomorphisms, $\phi_{0}=\id$, such that $c_{R}(\phi_{t})\ne 0$, then $M$ verifies the non-autonomous Weinstein conjecture. If, moreover, $c_{R}(\phi_{t})<0$, then $M$ satisfies the non-autonomous recurrence property.
\end{theorem}
\begin{example}
  If $M$ is as in Theorem \ref{theorem:na-acc-application} and admits a loop $\phi_{t}$ such that $t\mapsto \phi_{t}(p)$ is non-contractible,\footnote{$M$ could be one of the Massot--Niederkr\"uger--Wendl contact manifolds; these contact manifolds are hypertight, of the form $(\mathbb{R}^2/\Z^2\times N,\xi)$, and $\varphi_t : (x,y,p)\mapsto(x+[t],y,p)$ is a contactomorphism for any $t\in\R$.} then $c_{R}(\phi_{t})\ne 0$ by \ref{item:universal-spectrality} (otherwise $c_{R}(\phi_{t})=0$ would yield a point $x$ for which $t\mapsto \phi_{t}(x)$ is contractible). On the other hand, if $\phi_{t}$ is a negative loop, then $c_{R}(\phi_{t})<0$ by \ref{item:monotonicity} and \ref{item:normalization}.
\end{example}

\begin{proof}[Proof of Theorem \ref{theorem:na-acc-application}]
  Consider the loop $\phi_t\in \mathit{Cont}(M)$, $t\in \R/\Z$, as described in the statement. First assume that $c_{R}(\phi_{t})>0$. Then Theorem \ref{thm : univ spec sel} and the continuity of $c_{R}$ (Theorem \ref{theorem:automatic-continuity}, proved in \S\ref{sec:automatic-continuity}) imply that for some $s>0$ we must have $0=c_{R}(\varphi_{st}^{-1}\phi_{t})$; indeed, $s\mapsto c_{R}(\varphi_{st}^{-1}\phi_{t})$ is continuous, begins at $c_{R}(\phi_{t})>0$, and diverges to $-\infty$.\footnote{Uniform positivity of $\varphi_{s}$ yields $R_{\delta st}\preceq \varphi_{st}$, hence $\varphi_{st}^{-1}\preceq R_{-\delta st}$, while compactness gives $\phi_{t}\preceq R_{Ct}$ for some $C>0$, so $\varphi_{st}^{-1}\phi_{t}\preceq R_{(C-\delta s)t}$ and $c_{R}(\varphi_{st}^{-1}\phi_{t})\le C-\delta s\to -\infty$ by \ref{item:monotonicity} and \ref{item:normalization}.} But $c_{R}(\varphi_{st}^{-1}\phi_{t})=0$ implies that $\varphi_{s}^{-1}\phi_{1}=\varphi_{s}^{-1}$ has a discriminant point, which implies $\varphi_{s}$ has a discriminant point; this establishes that $M$ verifies the non-autonomous Weinstein conjecture.

  In the second case we assume $c_{R}(\phi_{t})<0$. Fix $L>0$ and $\sigma=c_{R}(\varphi_{Lt})$. By the sub-additivity property \ref{item:sub-additivity} we may assume that:
  \begin{equation*}
    c_{R}(\phi_{t}^{N})\le Nc_{R}(\phi_{t})<-\sigma.
  \end{equation*}
  Then for $s\in [0,L]$ we have:
  \begin{equation*}
    c_{R}(\phi_{t}^{N}\varphi_{st})< -\sigma+c_{R}(\varphi_{st})\le -\sigma+\sigma=0,
  \end{equation*}
  where we again use \ref{item:sub-additivity} and \ref{item:monotonicity}. However, by the same argument used in the first part of the proof, we must have that:
  \begin{equation}\label{eq:tmpcRphiNvarphis}
    c_{R}(\phi_{t}^{N}\varphi_{st})=0
  \end{equation}
  for some $s>0$. Thus \eqref{eq:tmpcRphiNvarphis} must hold for some $s>L$, and this implies $\varphi_{s}$ has a discriminant point for some $s>L$, as desired.
\end{proof}

\begin{remark}
  The above result is very similar to the results in \cite{AFM15}; however, the conclusion about the non-autonomous recurrence property appears to be a slightly stronger result in one way: the hypothesis only involves the presence of a loop $\phi_{t}$, $t\in \R/\Z$, with $c_{R}(\phi_{t})<0$, while the analogous argument using the Rabinowitz--Floer spectral selector of \cite{AFM15} would require $\phi_{t}$ to be a strictly negative loop. This is supported by the fact that our proof requires sub-additivity \ref{item:sub-additivity}.

  This does beg the following question.
\end{remark}

\begin{question}
  Let $c_{R}$ be a spectral selector on a closed connected contact manifold $(M,\xi)$ satisfying the conclusions of Theorem \ref{theorem:main-engine}. Suppose there exists a loop:
  \begin{equation*}
    t\in \R/\Z\mapsto \phi_{t}\in\mathit{Cont}(M)\text{ with }\phi_{0}=\id
  \end{equation*}
  satisfying $c_{R}(\phi_{t})<0$. Does it follow that the homotopy class $[\phi_{t}^{N}]$ contains a strictly negative loop for some power $N\in \N$?
\end{question}

\subsection*{Organization of the paper}

In \S\ref{sec:proofs-of-BCD-theorems} we complete steps \ref{stepB}, \ref{stepC} and \ref{stepD} of the strategy outlined in \S\ref{sec:ideas-proof-overview}; these steps are completed in \S\ref{sec:desc-cont-group-2}, \S\ref{sec:unbo-conj-invar} and \S\ref{sec:quasi-isom-embedd}, respectively.

In \S\ref{sec:symplectic-cohomology} we introduce the Floer theory machinery and complete step \ref{stepA}.

\section{Proofs of Theorems \ref{theorem:BCD}, \ref{theorem:spectral-oscillation-energy}, \ref{theorem:FPR}, \ref{prop: comparison with colin-sandon oscillation}, and \ref{theorem:non-squeezing}}
\label{sec:proofs-of-BCD-theorems}

\subsubsection*{Notational conventions}
\label{sec:conventions}

Here $(M,\xi)$ denotes a closed, connected contact manifold, $R,R_{0}$ denote Reeb flows on $M$, with $R_{0}$ generally understood to be a hypertight Zoll Reeb flow. We let $\alpha,\alpha_0$ denote the contact forms associated to $R,R_{0}$.

\subsubsection*{Contact isotopies}

We write $\overline{\mathit{CI}}(M)$ for the group of smooth paths: $$t\in [0,1]\mapsto \varphi_{t}\in \mathit{Cont}(M,\xi)$$ starting at the identity, $\varphi_{0}=\id$. We denote such an element by $\varphi_t$, where the $t$ variable acts as a placeholder.\footnote{One can think of the symbol $t$ appearing in $\varphi_{t}$ as the identity function $[0,1]\to [0,1]$. This is the same manner that $f(x)$ can be considered as a function $\R\to \R$ provided one considers $x:\R\to \R$ as the identity function.} By ``smooth,'' we mean that the map:
\begin{equation*}
  (t,x)\in [0,1]\times M\mapsto \varphi_{t}(x)\in M
\end{equation*}
is smooth. Seeing $\overline{\mathit{CI}}(M)$ as a subset of $C^\infty([0,1]\times M,M)$, the $C^k$-topology is understood as the topology induced by the Whitney $C^k$-topology as it is described in \cite[Chapter~2]{Hirsch1994}.

\subsection{Automatic continuity}
\label{sec:automatic-continuity}

Before proceeding further, it is useful to observe a general result:
\begin{theorem}\label{theorem:automatic-continuity}
  Any spectral selector $c_{R}$ satisfying conclusions \ref{item:sub-additivity}, \ref{item:monotonicity}, and \ref{item:normalization} from Theorem \ref{theorem:main-engine} is automatically continuous for the $C^{1}$-topology (we do not assume $R$ is hypertight or Zoll in this statement).
\end{theorem}

\begin{proof}[Proof of Theorem \ref{theorem:automatic-continuity}]
  For any $\varphi_t\in\overline{\mathit{CI}}(M)$ and any $\varepsilon>0$ we want to show that there exists a $C^1$-neighborhood $U$ of $\varphi_t$ in $\overline{\mathit{CI}}(M)$ such that 
  $|c_R(\varphi_t)-c_R(\psi_t)|\leq\varepsilon$ for any $\psi_t\in U$. 

  First note that for any $\psi_t\in\overline{\mathit{CI}}(M)$ the triangle inequality implies that 
  \begin{equation}\label{eq: triangle inequality}
    -c_R(\psi_t\varphi_t^{-1})\leq c_R(\varphi_t)-c_R(\psi_t)\leq c_R(\varphi_t\psi_t^{-1}).
  \end{equation}
  Therefore, take $U$ a sufficiently small $C^1$-neighborhood of $\varphi_t$ such that 
  \[R_{-\varepsilon t}\cleq \psi_t\varphi_t^{-1}\cleq R_{\varepsilon t}\quad \text{ and }\quad R_{-\varepsilon t}\cleq \varphi_t\psi_t^{-1}\cleq R_{\varepsilon t}\]
  for any $\psi_t\in U$. 
  Thus, by normalization and monotonicity we deduce that 
  \[|c_R(\psi_t\varphi_t^{-1})|\leq \varepsilon\quad \text{ and }\quad |c_R(\varphi_t\psi_t^{-1})|\leq \varepsilon.\]
  Combining these last inequalities with the ones of \eqref{eq: triangle inequality} we get the desired conclusion.
\end{proof}

\subsection{Descending to the contactomorphism group}
\label{sec:desc-cont-group-2}

In this section we are concerned with step \ref{stepB} of the outline from \S\ref{sec:ideas-proof-overview}. We also prove Theorem \ref{theorem:spectral-oscillation-energy}.

\begin{lemma}\label{lemma : contractile}
  Let $(M,\xi)$ be a closed contact manifold, and let $R$ be a hypertight, Zoll Reeb flow. Assume that $c_{R}$ is a spectral selector satisfying universal spectrality \ref{item:universal-spectrality} from Theorem \ref{theorem:main-engine}. For any loop $\varphi_{t}\in \overline{\mathit{CI}}(M)$ with $\varphi_{0}=\varphi_{1}=\id$, there exists a unique $N\in\Z$ such that, for every $p\in M$, $t\mapsto \varphi_{t}(p)$ and $t\mapsto R_{Nt}(p)$ represent the same element of $\pi_{1}(M,p)$. In this case it holds that:
  \begin{equation*}
    \mathit{Spec}_{R}(\varphi_{t},\kappa)=\set{N}
  \end{equation*}
  if $\kappa$ is the free homotopy class of contractible loops.
\end{lemma}

\begin{proof}
  Consider $\mathrm{p} : (\widetilde{M},\widetilde{\xi})\to (M,\xi)$ the universal covering, and lift $\varphi_t$ to the contact isotopy $\Phi_t\in\overline{CI}(\widetilde{M})$ starting at the identity. By universal spectrality of $c_R$ we deduce that there exist $s\in\spec_R(\varphi_t,\kappa)$ and $x_0\in \widetilde{M}$ such that $\Phi_1(x_0)=\widetilde{R}_{s}(x_0)$,
  where $\widetilde{R}_{st}\in\overline{CI}(\widetilde{M})$ denotes the contact isotopy starting at the identity and lifting $R_{st}$. Thus, $\mathrm{p}(\widetilde{R}_s(x_0))=R_s(\mathrm{p}(x_0))=\mathrm{p}(x_0)$,  implying that $s=:N\in\Z$. Hence $\Phi_1=\widetilde{R}_N$, since $\widetilde{R}_{N}^{-1}\circ\Phi_1$ is a deck transformation -- by its Zoll property -- fixing a point. Moreover, by hypertightness, for any $k,k'\in\Z$, the equality $\widetilde{R}_k=\widetilde{R}_{k'}$ holds if and only if $k=k'$. This implies the uniqueness of $N$, and the same argument shows that any $s'\in\mathit{Spec}_{R}(\phi_{t},\kappa)$ must satisfy $s'=N$, whence $\mathit{Spec}_{R}(\phi_{t},\kappa)=\set{N}$. 
\end{proof}

\begin{proof}[Proof of the first part of Theorem \ref{theorem:spectral-oscillation-energy} and step \ref{stepB}]
  Let $\phi_{t}\in \mathit{Cont}(M,\xi)$, $t\in \R/\Z$, be any loop based at $\phi_{0}=\id$. By Lemma \ref{lemma : contractile} and universal spectrality \ref{item:universal-spectrality}, there exists a unique $N\in \Z$ such that $c_{R}(\phi_{t})=N$ and $c_{R}(\phi_{t}^{-1})=-N$. Consequently,
  \begin{equation*}
    \gamma_{R}(\phi_{t})=N+(-N)=0\quad\text{and}\quad \nu_{R}(\phi_{t})=\lceil N\rceil+\lceil -N\rceil=0.
  \end{equation*}
  Now suppose $\psi_{t}$ and $\psi'_{t}$ are two contact isotopies with the same time-$1$ map $\psi_{1}=\psi'_{1}$, so that $\psi'_{t}=\psi_{t}\phi_{t}$ for a loop $\phi_{t}$. Sub-additivity \ref{item:sub-additivity} yields
  \begin{equation*}
    \gamma_{R}(\psi'_{t})\le \gamma_{R}(\psi_{t})+\gamma_{R}(\phi_{t})=\gamma_{R}(\psi_{t}),
  \end{equation*}
  and reversing the roles of $\psi_{t}$ and $\psi'_{t}$ gives $\gamma_{R}(\psi_{t})=\gamma_{R}(\psi'_{t})$. Thus $\gamma_{R}$ descends to a map on $\mathit{Cont}_{0}(M)$ that we still denote by $\gamma_R$.  It is clear that the resulting map is normalized, i.e.  $\gamma_R(\id)=0$ and subadditive, i.e. $\gamma_R(\varphi \psi)\leq \gamma_R(\varphi)+\gamma_R(\psi)$ for any $\varphi,\psi\in\conto_0(M,\xi)$, and thus is non-negative (see \S \ref{sec:proof-pseudo-norm} below). Symmetry obviously holds, i.e. $\gamma_R(\varphi)=\gamma_R(\varphi^{-1})$ for any $\varphi\in\conto_0(M,\xi)$,  and thus it proves the first part of Theorem \ref{theorem:spectral-oscillation-energy}.

  The identical argument shows that $\nu_{R}$ descends to $\mathit{Cont}_{0}(M,\xi)$, establishing step \ref{stepB}.
\end{proof}

\begin{remark}\label{rem : fundamental group of cont}
  Lemma \ref{lemma : contractile} does not imply that: $$[\varphi_t]=[R_{Nt}]\in\pi_1(\conto(M,\xi)),$$ since the evaluation map $ev : \pi_1(\conto_0(M,\xi))\to \pi_1(M)$ need not be injective. While there are examples of non-hypertight closed prequantizations, such as the standard contact spheres, for which the evaluation map is not injective (see \cite{Casals_2016}), it seems plausible that $\pi_1(\conto(M,\xi))$ is the infinite cyclic group generated by $[R_{0,t}]$ for prequantizations $(M,\alpha_0)$ over aspherical symplectic manifolds. This expectation is supported by a similar phenomenon in symplectic geometry. More precisely, in \cite[Prop. 2.2]{McDuff2004SurveySymplectomorphismGroups}, McDuff shows that the evaluation map $ev:\pi_1(\mathrm{Ham}(W,\omega))\to\pi_1(W)$ is trivial (see also Proposition 1.14 in \cite{McDuff2002Lectures}) for any closed symplectic manifold $(W,\omega)$. Moreover, when $W$ is aspherical, $\pi_1(\mathrm{Ham}(W,\omega))$ is trivial in all known examples (see the discussion following Corollary 1.5 in \cite{McDuff2009Hamiltonian}).
\end{remark}

\subsection{Conjugation invariant norm}
\label{sec:unbo-conj-invar}

This section \S\ref{sec:unbo-conj-invar} is concerned with part \ref{stepC} of the outline in \S\ref{sec:ideas-proof-overview}.

\subsubsection{Conjugation invariance}
\label{sec:conj-invar-1}

\begin{lemma}\label{lem: conjugation invariance}
  Let $(M,\xi)$ be a closed contact manifold and let $R$ be a $1$-periodic Reeb flow. If $c_{R}$ is a spectral selector satisfying the sub-additivity \ref{item:sub-additivity}, monotonicity \ref{item:monotonicity}, and normalization \ref{item:normalization} properties of Theorem \ref{theorem:main-engine}, then the assignment $\varphi_{t}\mapsto \left\lceil c_{R}(\varphi_{t}) \right\rceil $ is conjugation invariant; in particular $\nu_{R}$ as defined in \eqref{eq:1} is conjugation invariant.
\end{lemma}
\begin{proof}
  Consider contact isotopies $\varphi_t$ and $\psi_t\in\overline{\mathit{CI}}(M)$. We want to show that $\lceil c_R(\varphi_t)\rceil =\lceil c_R(\psi_t\varphi_t\psi_t^{-1})\rceil$. To do so, we mimick the proof of Lemma 2.2 \cite{arlove2024contactnonsqueezingvariousclosed} whose original idea comes from Sandon \cite{San11}. 

  \emph{Case 1}. Suppose $\{0\}\notin\spec_R(\varphi_t)$. Therefore $\{0\}\notin\spec_R(\eta_t\varphi_t\eta_t^{-1})$ for any $\eta_t\in\overline{\mathit{CI}}(M)$. Since the Reeb flow is $1$-periodic we have the following equivalence for any contact isotopy $\varphi_t'\in\overline{\mathit{CI}}(M)$
  \[\{0\}\notin \spec_R(\varphi_t')\Leftrightarrow \spec_R(\varphi_t')\cap \Z=\emptyset\]
  and so $\spec_R(\eta_t\varphi_t\eta_t^{-1})\cap\Z=\emptyset$ for all $\eta_t\in\overline{\mathit{CI}}(M)$. Therefore, for any $C^1$-continuous path $[0,1]\ni s\mapsto \psi_t^s\subset \overline{\mathit{CI}}(M)$ such that $\psi_t^0=\id$ and $\psi_t^1=\psi_t$, by Theorem \ref{theorem:automatic-continuity}, the map $s\mapsto c_R(\psi_t^s\varphi_t(\psi_t^s)^{-1})$ is continuous, and thus the map $s\mapsto \lceil c_R(\psi_t^s\varphi_t(\psi_t^s)^{-1})\rceil$ has to be constant.

  \emph{Case 2}. Suppose $\{0\}\in\spec_R(\varphi_t)$. Since $\spec_R(\varphi_t)$ is nowhere dense (\cite[Lemma 2.11]{albers}), there exists a sequence $(\varepsilon_n)_{n\in \N}$ of positive real numbers going to $0$ so that the sequence $\{0\}\notin\spec_R(R_{-\varepsilon_n t}\cdot\varphi_t)$ for all $n\in\N$. Thus by Case 1
  \begin{equation}\label{eq:invariance}
    \left \lceil c_R(\psi_tR_{-\varepsilon_n t}\varphi_t\psi_t^{-1})\right\rceil= \left \lceil c_R(R_{-\varepsilon_n t}\varphi_t)\right\rceil
  \end{equation}

  Since the sequence $(R_{-\varepsilon_n t}\varphi_t)$ converges to $\varphi_t$ in the $C^1$-topology, by Theorem \ref{theorem:automatic-continuity} we deduce that the sequence $(c_R(R_{-\varepsilon_n t}\varphi_t))$ converges to $c_R(\varphi_t)$. Moreover, since $R_{-\varepsilon_n t}\varphi_t\cleq\varphi_t$, the monotonicity implies that for $n$ large enough $\lceil c_R(R_{-\varepsilon_n t}\varphi_t)\rceil =\lceil c_R(\varphi_t)\rceil$. The same argument applies to deduce that for $n$ large enough $\left \lceil c_R(\psi_tR_{-\varepsilon_n t}\varphi_t\psi_t^{-1})\right\rceil=\lceil c_R(\psi_t\varphi_t\psi_t^{-1})\rceil$ and so this yields the desired result. 
\end{proof}

\subsubsection{Proof of the pseudo-norm property}
\label{sec:proof-pseudo-norm}

Let us recall that a \emph{pseudo-norm} is a sub-additive function $\nu:G\to [0,\infty)$ satisfying symmetry $\nu(g)=\nu(g^{-1})$ and normalization $\nu(\id)=0$.
\begin{lemma}
  Let $(M,\xi)$ be a closed contact manifold and let $R$ be a Reeb flow. If $c_{R}$ is a spectral selector satisfying the sub-additivity \ref{item:sub-additivity} and normalization \ref{item:normalization} properties of Theorem \ref{theorem:main-engine} then the maps $\nu_{R}$ as defined in \eqref{eq:1} and $\gamma_R$ as in Theorem \ref{theorem:spectral-oscillation-energy} are pseudonorms.
\end{lemma}
\begin{proof}
  It is a priori clear that $\nu_{R}$ and $\gamma_R$ are symmetric and take non-negative values. The quoted properties of Theorem \ref{theorem:main-engine} yield:
  \begin{equation*}
    0=c_{R}(\id)\le c_{R}(\phi_{t})+c_{R}(\phi_{t}^{-1})=\gamma_R(\phi_t)\implies 0\le \nu_{R}(\phi_{t}).
  \end{equation*}
  Moreover, it is clear (by computation) that $\gamma_R(\id)=\nu_{R}(\id)=0$. The subadditivity property for a pseudonorm is a direct consequence of the sub-additivity property \ref{item:sub-additivity} satisfied by $c_{R}$.
\end{proof}

\subsubsection{Non-degeneracy of the proposed norm}
\label{sec:non-degeneracy}

We continue with step \ref{stepC} of the outline from \S\ref{sec:ideas-proof-overview}. It is clear that $\nu_{R}$ is symmetric and normalized, and the hard part is proving it is non-degenerate.

Two following Propositions will allow us to deduce non-degeneracy. 

\begin{proposition}\label{prop : non-degeneracy}
  Let $(M,\xi)$ be a closed contact manifold admitting a $1$-periodic Reeb flow $R$ and $\psi_t\in\overline{CI}(M)$ a contact isotopy. If $c_{R}$ is a spectral selector satisfying the sub-additivity \ref{item:sub-additivity}, monotonicity \ref{item:monotonicity}, and normalization \ref{item:normalization} properties of Theorem \ref{theorem:main-engine} and there exists $y\in M$ such that $\psi_1(y)\notin \{R_s(y),\ s\in\R\}$ then
  \(c_R(\psi_t)+c_R(\psi_t^{-1})>0.\)
\end{proposition}

Before proving Proposition \ref{prop : non-degeneracy} let us prove the following useful Lemma. 

\begin{lemma}\label{lem: capacity-energy inequality}
  Let $(M,\xi)$ be a closed contact manifold, $R$ be a Reeb flow and $\psi_t\in\overline{\mathit{CI}}(M)$ a contact isotopy. If $c_{R}$ is a spectral selector satisfying the sub-additivity \ref{item:sub-additivity}, monotonicity \ref{item:monotonicity}, and normalization \ref{item:normalization} properties of Theorem \ref{theorem:main-engine} and there exists an open set $U\subset M$ such that $\psi_1(U)\cap \{R_s(U),\ s\in\R\}=\emptyset$ then 
  \[c_R(\psi_t)+c_R(\psi_t^{-1})\geq c_R(\varphi_t)\]
  for any contact isotopy $\varphi_t\in\overline{\mathit{CI}}(M)$ supported in $U$. 
\end{lemma}

\begin{proof}
  Since $\psi_1(U)\cap \{R_s(U),\ s\in\R\}=\emptyset$ and $\varphi_t$ is supported in $U$ we deduce that $\spec_R(\psi_t\cdot \varphi_{st})=\spec_R(\psi_t)$ for all $s\in[0,1]$. Therefore, for all $s\in [0,1]$, spectrality implies that $c_R(\psi_t\cdot\varphi_{st})\in\spec_R(\psi_t)$. As $\spec_R(\psi_t)$ is nowhere dense \cite[Lemma 2.11]{albers} and $c_R$ is $C^1$-continuous by Theorem \ref{theorem:automatic-continuity} we deduce that the map $s\mapsto c_R(\psi_t\cdot\varphi_{st})$ is constant and 
  \[c_R(\psi_t\cdot\varphi_t)=c_R(\psi_t).\]
  Now we conclude using the triangle inequality
  \[c_R(\varphi_t)=c_R(\psi_t^{-1}\psi_t\varphi_t)\leq c_R(\psi_t^{-1})+c_R(\psi_t\varphi_t)=c_R(\psi_t^{-1})+c_R(\psi_t).\qedhere \]
\end{proof}

\begin{proof}[Proof of Proposition \ref{prop : non-degeneracy}]\
  Write $\psi=\psi_1$ and $R_\R(y)=\{R_s(y),\ s\in\R\}$.

  \emph{Step 1}. There exists an open set $U\subset M$ containing $y$ such that $\psi(U)$ and $R_\R(U)$ are disjoint. Indeed, since the Reeb flow is periodic, $R_\R(y)$ is a closed set and therefore there exists open sets $\mathcal{O}_1$ and $\mathcal{O}_2$ containing $\{\psi(y)\}$ and $R_\R(y)$ respectively such that $\mathcal{O}_1\cap\mathcal{O}_2=\emptyset$. Consider the set $\mathcal{O}:=\{([s],x)\in\R/\Z\times M\ |\ R_s(x)\in\mathcal{O}_2\}$ which is open since the map $\R/\Z\times M\to M,\ ([s],x)\mapsto R_s(x)$ is continuous. Because $([s],y)\in\mathcal{O}$  for all $s\in\R$, there exist open neighborhoods  $\mathcal{V}_{[s]}$ and $\mathcal{W}_{[s]}$ of $[s]\in \R/\Z$ and $y\in M$ respectively such that  $\mathcal{V}_{[s]}\times \mathcal{W}_{[s]}\subset \mathcal{O}$. Therefore, $(\mathcal{V}_{[s]})_{s\in\R}$ is an open cover of $\R/\Z$ and since the latter is compact there exists a finite number of times $s_1,\cdots,s_N\in\R$ such that $\mathcal{V}_{[s_1]},\cdots, \mathcal{V}_{[s_N]}$ is a cover of $\R/\Z$. Thus, $\mathcal{U}_2:=\mathcal{W}_{[s_1]}\cap \dots \cap \mathcal{W}_{[s_{N}]}$ is a non empty open neighborhood of $y$ and one can define $U$ as $\psi^{-1}(\mathcal{O}_1)\cap \mathcal{U}_2$.

  \emph{Step 2}. Let $\varphi_t$ be a non-constant and non-negative contact isotopy supported in $U$. By Lemma \ref{lem: capacity-energy inequality} it holds that
  \(c_R(\varphi_t)\leq c_R(\psi_t)+c(\psi_t^{-1}).\)

\emph{Step 3}. Since $\varphi_t$ is non-constant and non-negative, there exists a finite sequence $(\eta_i)_{i\in\llbracket 1, N\rrbracket}$ of contactomorphisms such that: $$\Phi_t:=\textstyle\prod_{i=1}^{N} \eta_i\circ \varphi_t\circ \eta_i^{-1}$$ is a positive isotopy (see for example the proof of Proposition 2.1.B \cite{eliashberg-kim-polterovich-GT-2006} or Lemma 3.6 \cite{allais2023spectral}). We deduce by monotonicity, normalization, and triangle inequality that:
    \[0<c_R(\Phi_t)\leq \textstyle\sum_{i=1}^{N} c_R(\eta_i\circ \varphi_t\circ\eta_i^{-1}).\]
\emph{Step 4}. This implies that there exists $i\in[1,N]$ with $c_R(\eta_i\circ\varphi_t\circ\eta_i^{-1})>0$. We therefore deduce from Lemma \ref{lem: conjugation invariance} that $c_R(\varphi_t)>0$.
\end{proof}

\begin{proposition}\label{prop : reeb orbit implies reeb flow}
  Let $(M,\xi)$ be a contact manifold admitting a Zoll Reeb flow $R$ and $\psi\in\conto(M,\xi)$. If $\psi(y)\in R_\R(y)$ for all $y\in M$, where we denote $R_\R(y)=\{R_s(y),\ s\in\R\}$, then there is $s\in\R$ such that $\psi=R_s$.
\end{proposition}

\begin{proof}
  If there exists a smooth function $\theta : M\to \R/\Z$ such that:
  \begin{equation}\label{eq1}
    \psi(y)=R_{\theta(y)}(y) \text{ for all }y,
  \end{equation}
  then it is easy to show that $\theta$ has to be constant. Indeed, under these assumptions, denoting by $R$ the Reeb vector field, a direct computation shows that for any $Y\in (TM)_y$ it holds that:
  \[\ud\psi(Y)=\ud\theta(Y)R(\psi(y))+\ud R_{\theta(y)}(Y).\]
  Denoting by $\alpha$ the contact form dual to the Reeb vector field $R$ we deduce that  $\psi^*\alpha=\ud\theta+\alpha=e^g\alpha$ where $g:M\to\R$ is the $\alpha$-conformal factor of $\psi$. In particular, $\ud\theta$ vanishes identically on $\xi$ and we claim that this forces $\theta$ to be constant. Indeed, from the previous computation $\ud\theta=f\alpha$ where $f=(e^g-1)$. Since $\ud\circ\ud =0$ we deduce the following
  \[0=\ud(f\alpha)=(\ud f)\wedge \alpha+f\ud \alpha.\] Finally, for any two (locally defined) vector fields $X_1,X_2$ taking values in $\xi$ we obviously have $\ud f\wedge \alpha(X_1,X_2)=0$ and therefore the previous equality implies that $f\ud\alpha(X_1,X_2)=0.$  Since $\ud\alpha$ restricted to $\xi$ is non-degenerate it cannot vanish identically, and thus $f=0$.

  To conclude the proof of the Proposition, it remains to prove the existence of a smooth function $\theta : M\to\R/\Z$ satisfying \eqref{eq1}. Let us denote by $\varphi :\R/\Z\times M\to M,\ ([s],x)\mapsto R_s(x)$ and by $\varphi_y : \R/\Z\to M,\ [s]\mapsto \varphi([s],y)$ for any $y\in M$. Since the Reeb flow is Zoll the map $\varphi_y$ is injective for any $y\in M$ and therefore we deduce the existence and uniqueness of $\theta : M\to\R/\Z$ satisfying $\psi(y)=\varphi_y(\theta(y))$. Moreover, since $\R/\Z$ is compact, $\theta$ is continuous.
  
  Now using essentially the fact that $\varphi_y$ is an embedding, we will deduce  that $\theta : M\to\R$ is smooth. Let $y_0\in M$ and $s_0\in\R$ such that $\psi(y_0)=\varphi(s_0,y_0)=p_0$. By the flow box theorem, there exists a chart $(\mathcal{U},\Phi)$ in a neighborhood of $p_0$ and $\varepsilon>0$ such that for all $s\in(s_0-\varepsilon,s_0+\varepsilon)$
  \[\Phi(R_s(y_0))=(\Phi_1(R_s(y_0)),\cdots,\Phi_N(R_{s}(y_0))=(s,0,\cdots,0).\]
  Let $G : (s_0-\varepsilon,s_0+\varepsilon)\times M\to \R,\ (s,y)\mapsto\Phi_1(R_s(y))-\Phi_1(\psi(y))$. Since $\frac{\partial G}{\partial s}(s_0,y_0)=1\ne 0$ the implicit function theorem guarantees the existence of a non empty neighborhood $\mathcal{V}$ of $y_0$ and a smooth map $g : \mathcal{V}\to (s_0-\varepsilon,s_0+\varepsilon)$ such that $G^{-1}\{0\}\cap (s_0-\varepsilon,s_0+\varepsilon)\times\mathcal{V}=\{(g(y),y)\ |\ y\in\mathcal{V}\}$ (for a possibly smaller $\varepsilon$). Thus $\Phi_1(\varphi([g(y)],y))=\Phi_1(\psi(y))=\Phi_1(\varphi(\theta(y),y))$ for any $y\in\mathcal{V}$. Moreover, since $\theta$ is continuous and the map $[s_0-\frac{\varepsilon}{2},s_0+\frac{\varepsilon}{2}]\to \R,\ s\mapsto \Phi_1(\varphi([s],y_0))=s$ is an embedding, there exists a neighborhood $\mathcal{V}_0\subset\mathcal{V}$ of $y$ such that $\theta(\mathcal{V}_0)\subset  [s_0-\frac{\varepsilon}{2},s_0+\frac{\varepsilon}{2}]$ and $s\mapsto\Phi_1(\varphi([s],y))$ is an embedding for any $y\in\mathcal{V}_0$. The latter claim follows from the fact that the map $\mathcal{V}\to C^\infty([s_0-\frac{\varepsilon}{2},s_0+\frac{\varepsilon}{2}],M)$ , $y\mapsto (s\mapsto \Phi_1(\varphi([s],y))$ is continuous endowing $C^\infty([s_0-\frac{\varepsilon}{2},s_0+\frac{\varepsilon}{2}],M)$ with the $C^\infty$-topology, and that being an embedding is an open condition for the $C^\infty$-topology. Therefore, $\theta|_{\mathcal{V}_0}\equiv [g]|_{\mathcal{V}_0}$ and $\theta$ is smooth.
\end{proof}

We are now ready to prove \ref{stepC} and Theorem \ref{theorem:spectral-oscillation-energy}. 

\begin{proof}[Proof of step \ref{stepC} and Theorem \ref{theorem:spectral-oscillation-energy}]
  We already know by \S\ref{sec:desc-cont-group-2} and \S\ref{sec:proof-pseudo-norm} that $\nu_R$ and $\gamma_R$ are pseudo-norm and that $\nu_R$ is conjugation invariant. It remains to prove the non-degeneracy property. Let $\varphi_t\in\overline{CI}(M)$ be a contact isotopy and denote by $\varphi:=\varphi_1\in\conto(M,\xi)$.

  \emph{Case 1}. Suppose $\varphi$ satisfies the hypothesis of Proposition~\ref{prop : reeb orbit implies reeb flow} (for the Zoll Reeb flow $R$). Then there exists $s\in\R$ such that $\varphi=R_s$. Therefore, $\gamma_R(\varphi)=c_R(R_{st})+c_R(R_{-st})=s-s=0$ and:
  \[\nu_R(\varphi)=\nu_R(R_{st})=\lceil c_R(R_{st})\rceil+\lceil c_R(R_{-st})\rceil =\lceil s\rceil +\lceil -s\rceil\] 
  where the first equality is a consequence of \S \ref{sec:desc-cont-group-2} and the second by normalisation.  Henceforth, $\nu_R(\varphi)=0$ if and only if $s\in\Z$ which itself is equivalent to $\varphi=\id$.

  \emph{Case 2}. if $\varphi$ does not satisfy the assumption of Proposition \ref{prop : reeb orbit implies reeb flow} then it satisfies the assumption of Proposition \ref{prop : non-degeneracy} (for the Zoll Reeb flow $R$). Thus, for any contact isotopy $\varphi_t$ joining the identity to $\varphi$, it holds that:
  \[\nu_R(\varphi)=\lceil c_R(\varphi_t)\rceil +\lceil c_R(\varphi_t^{-1})\rceil\geq  c_R(\varphi_t)+c_R(\varphi_t)=\gamma_R(\varphi)>0.\]
  where the equalities are a consequence of \S \ref{sec:desc-cont-group-2} and the strict inequality comes from Proposition \ref{prop : non-degeneracy}.
\end{proof}

\subsection{Quasi-isometric embedding of $\R^{\infty}$}
\label{sec:quasi-isom-embedd}

We continue in \S\ref{sec:quasi-isom-embedd} with step \ref{stepD} of the outline from \S\ref{sec:ideas-proof-overview}. 

Recall that $\pi : (M,\alpha_0)\to (W,\omega)$ is a prequantization where $(W,\omega)$ is symplectically aspherical, i.e. $(M,\xi=\ker\alpha_0,R_0)$ is a prequantization over $(W,\omega)$ where $R_0$ is the Reeb vector field associated to $\alpha_0$. Then to any smooth function $H: W\to \R$ one associates a unique Hamiltonian vector field $X^\omega_H$ defined by $\omega(X^\omega_H,\cdot)=-\ud H$. Similarly, to any smooth function $h: M\to\R$ one associates a unique contact vector field $X_h^{\alpha_0}$ defined by:
\[\begin{cases}
  \alpha_0(X_h^{\alpha_0})=h\\
  \ud\alpha_0(X_h^{\alpha_0},\cdot)=\ud h(R_{0})\alpha_0-\ud h
\end{cases}\]
where $R_{0}$ is the Reeb vector field of $\alpha_0$. We denote by $(\psi_H^t)_{t\in\R}$ the Hamiltonian flow generated by $X_H^\omega$ and by $(\varphi_h^t)_{t\in\R}$ the contact flow generated by $X_h^{\alpha_0}$. 

\begin{lemma}\label{lem:isometric embedding}
  If $H : W\to \R$ is such that all contractible periodic orbits of the Hamiltonian flow $(\psi_H^t)_{t\in\R}$ of period at most $1$ are constant, then 
  \[c_{R_0}(\varphi_{H\circ\pi}^t)=\max H.\] 
\end{lemma}

The proof of this lemma is inspired by the argument used in the proof of Theorem 1.1 in \cite{allais2024c1localflatnessgeodesicslegendrian}.

\begin{proof}

  First let us show that $c_{R_0}(\varphi_{H\circ\pi}^t)$ is a critical value of $H$. 

  To this end, note that, for any $s\in\R$, the contactomorphism $\varphi_{H\circ\pi}^s$ commutes with the Reeb, preserves the contact form $\alpha_0$ and $\pi\circ\varphi_{H\circ\pi}^s=\psi_H^s\circ\pi$. Therefore, if $T\in\spec_{R_0}(\varphi_{H\circ\pi}^{st})$ and $x\in M$ are such that $[0,1]\ni t\mapsto R_{0,-Tt}\varphi_{H\circ\pi}^{st}(x)$ is contractible, it implies that $[0,1]\ni t\mapsto \psi_{H}^{st}(\pi(x)))$ is contractible. By assumption, this implies that $t\mapsto \psi_{H}^{st}(\pi(x))$ is constant  and $\pi(x)$ is a critical point of $H$. Moreover, a direct computation shows that in this case $\varphi_{H\circ\pi}^{st}(x)=R_{0,(sH(\pi(x))t)}(x)$. The Reeb flow $R_0$ being hypertight, we deduce that 
  \[\spec_{R_0}(\varphi_{H\circ\pi}^{st})=\{sH(x)\ |\ \ud H(x)=0\}.\]
  Hence, by continuity of the map $s\mapsto c_{R_0}(\varphi_{H\circ\pi}^{st})$ and by Sard Theorem, there exists $x_0\in W$ a critical point of $H$ such that
  \[c_{R_0}(\varphi_{H\circ\pi}^{st})=sH(x_0)\quad \text{for any }s\in[0,1].\]

  It now remains to show that $H(x_0)=\max H$. Let us denote by $x_+\in W$ a point where $H$ attains its maximum.

  \textbf{Case 1:} Suppose that $H:W\to\R_{\geq 0}$ is a non-negative Morse function. Thus, in this case, $x_+$ is an isolated critical point and one can construct a cutoff function $\rho : W\to[0,1]$ supported in a small neighborhood of $x_+$ such that 
  $\rho(x_+)=1$
  and $CV(\rho\cdot H)=\{0,\max H\}$. Moreover, there exists $s_0>0$ small enough, such that $t\mapsto \psi_{\rho H}^{st}(x)$ is a contractible orbit for some $s\in[0,s_0]$ and $x\in W$ only if it is a constant orbit. Arguing as before, we deduce that 
  \[c_{R_0}(\varphi_{(\rho H)\circ \pi}^{st})\in\{s\max H,0\}\quad \text{for all }s\in[0,s_0].\] Moreover, $H$ being Morse implies that $\max H>0$ and $(\rho H)\circ\pi$ is non constant. Therefore for $s\in(0,s_0)$ small enough we deduce that the contactomorphism $\varphi_{\rho(H)\circ\pi}^{s}$ is not a Reeb flow and by Theorem \ref{theorem:spectral-oscillation-energy} we get that
  \[c_{R_0}(\varphi_{(\rho H)\circ\pi}^{st})+c_{R_0}((\varphi_{(\rho H)\circ\pi}^{st})^{-1})>0.\]
  $H$ being non-negative implies that \[(\varphi_{(\rho H)\circ \pi}^{st})^{-1}\cleq \id \cleq \varphi_{(\rho H)\circ \pi}^{st}\]
  for any $s\geq 0$ and so by monotonicity and normalization we get that 
  \[c_{R_0}(\varphi_{(\rho H)\circ\pi}^{st})\geq c_{R_0}(\varphi_{(\rho H)\circ\pi}^{st})+c_{R_0}((\varphi_{(\rho H)\circ\pi}^{st})^{-1})>0. \]
  Hence $c_{R_0}(\varphi_{(\rho H)\circ \pi}^{st})=s\max H$ for all $s\in[0,s_0]$. Finally, using again the non-negativity of $H$ we get that $\rho H\leq H$ and so $\varphi_{(\rho H)\circ\pi}^{st}\cleq \varphi_{H\circ \pi}^{st}$ for any $s\in\R_{\geq 0}$. Thus, by monotonicity we get the desired conclusion that
  \[c_{R_0}(\varphi_{H\circ\pi}^{st})=s\max H=sH(x_0) \quad \text{ for all } s\in[0,1]\]
  \textbf{Case 2:} Suppose that $H: W\to\R$ is Morse but not necessarily non-negative. Then  $G :W\to \R_{\geq 0},\ x\mapsto H(x)-\min H$ is a non-negative Morse function. Noticing that $X_G^\omega=X_H^\omega$, the Hamiltonian flow generated by $H$ and $G$ are exactly the same while their contact flows satisfies the following
  \[\varphi_{G\circ\pi}^t=\varphi_{H\circ\pi}^t\circ R_{0,(-\min H)t}.\]
  On the one hand, by the previous case, we get that
  \begin{equation}\label{eq:equation isometric embedding 1}
    c(\varphi_{G\circ\pi}^t)=\max G=\max H-\min H
  \end{equation}
  on the other hand 
  \begin{equation}\label{eq:equation isomoetric embedding 2}\begin{aligned}
    c_{R_0}(\varphi_{G\circ\pi}^t)&=c_{R_0}(\varphi^t_{H\circ\pi}\circ R_{0,(-\min H)t})\\
                                  &\leq c_{R_0}(\varphi^t_{H\circ\pi})+c_{R_0}(R_{0,(-\min H)t})\\
                                  & = H(x_0)-\min H\\
                                  &\leq \max H-\min H.
  \end{aligned}
\end{equation}
Combining \eqref{eq:equation isometric embedding 1} and \eqref{eq:equation isomoetric embedding 2} we get the desired conclusion that $H(x_0)=\max H$.

\textbf{Case 3:} For general $H:W\to\R$, we get the conclusion by approximating $H$ by Morse functions. More precisely let $(H_k:W\to\R)_{k\in\N}$ be a sequence of Morse functions such that $H_k\leq H$ and $(H_k)$ converges in the $C^\infty$-topology to $H$. Arguig as in the previous cases, there exists a sequence $(s_k)_{k\in\N}$ of positive numbers such that 
\[c(\varphi_{H_k\circ\pi}^{s_kt})=s_k\max H_k.\]
Moreover, since $H_k\leq H$ we deduce that $\varphi_{H_k\circ\pi}^{s_kt}\cleq \varphi_{H\circ\pi}^{s_kt}$ and so by monotonicity
\[s_k\max H_k=c(\varphi_{H_k\circ\pi}^{s_kt})\leq c(\varphi_{H\circ\pi}^{s_kt})=s_k H(x_0).\]
Therefore, 
\[\max H=\lim_{k\to\infty}\max H_k\leq H(x_0)\leq \max H,\]
which concludes the proof. 
\end{proof}

From now on, let $H : W\to \R$ be an Hamiltonian function satisfying the hypothesis of Lemma \ref{lem:isometric embedding}, i.e. the contractible orbits of the $1$-parameter subgroup $(\psi_H^t)$ generated by $X_H^\omega$ are constants. Mimicking a construction of Usher \cite{Usher}, we will construct a quasi-isometric embedding induced by an injective group homomorphism 
\[\iota : (\R^\infty,\|\cdot\|_{osc})\to (\conto_0(M,\xi),\nu_{R_0}).\]

To this end, we first observe that, without loss of generality, after replacing $H$ with $\lambda H+C$, for some $\lambda>0$ and $C\in\mathbb R$, we may assume, by compactness and Sard's theorem, that $[0,1]$ is contained in the image of $H$ and consists entirely of regular values of $H$. Now take a smooth function $g :\R\to\R$ such that \begin{enumerate}
\item $g$ is supported in $(0,1)$
\item $\max g=g(1/2)=1$
\item $g$ is strictly increasing on $(0,1/2]$ and strictly descreasing on $[1/2,1)$.
\end{enumerate}
Finally, for any $v=(v_1,v_2,\cdots)\in\R^\infty$ let consider 
\[ f_v : \R\to \R\quad \quad s\mapsto \sum\limits_{i=1}^\infty v_i g(2^i(s-(1-2^{1-i})))\] 
and denote by $H_v : W\to\R$ the Hamiltonian function $H_v:=f_v\circ H$.

\begin{remark}\label{rem:isometric embedding}
  Note that $f_v$ is supported in $(0,1)$. Moreover, the interval $[0,1]$ is covered by the intervals $
  I_i:=[1-2^{1-i},1-2^{-i}]$,
  and, since $g$ is supported in $(0,1)$, the summands defining $f_v$ have pairwise disjoint supports. In particular, the restriction of $f_v$ to each $I_i$ depends only on the parameter $v_i$, and we have $
  f_v|_{I_i}=v_i(g\circ\varphi_i),$
  where $\varphi_i:I_i\to[0,1]$ is the affine bijection given by $
  \varphi_i(s)=2^i(s-(1-2^{1-i})).$

  The idea is thus the following. We have a foliation of $\{0\leq H\leq 1\}$ by smooth hypersurfaces $\Sigma_s:=\{H=s\}$. The Hamiltonian system generated by $H_v$ preserves this foliation, and its Hamiltonian vector field restricts to each hypersurface $\Sigma_s$ as $
  X_{H_v}|_{\Sigma_s}=f_v'(s)X_H|_{\Sigma_s}$. Thus, whenever $f_v'(s)\neq 0$, the Hamiltonian flow of $H_v$ follows the same characteristic leaves as that of $H$, possibly with a different parametrization. Since the characteristic foliation on each $\Sigma_s$ has no closed contractible leaf by assumption, the Hamiltonian flow of $H_v$ can have a contractible periodic orbit contained in $\Sigma_s$ only if $f_v'(s)=0$. As we will see critical values of $f_v$ is precisely $\{v_i\mid i\in\mathbb N\}$.
\end{remark}

Before stating our result, recall that the map 
\[\overline{CI}(M)\to\R\quad \quad \varphi_t\mapsto c_{R_0}(\varphi_t)+c_{R_0}(\varphi_t^{-1})\]
descends to a pseudo-norm $\gamma_R :\conto_0(M,\xi)\to\R$. 

\begin{proposition}
  The map 
  \[\iota : \R^\infty\to \conto_0(M,\xi)\quad \quad v\mapsto \varphi_{H_v\circ\pi}^1\] is an injective homomorphism that satisfies moreover for any $v\in\R^{\infty}$
  \[\gamma_{R_0}(\iota(v))=\|v\|_{osc}.\]

\end{proposition}

In particular we deduce from this Proposition that
\[\|v\|_{osc}\leq \nu_R(\iota(v))\leq \|v\|_{osc}+2,\quad \text{ for any $v\in \R^\infty$}.\]
In other words $\iota$ is a quasi-isometric group embedding of $(\R^\infty,\|\cdot\|_{osc})$ in $(\conto(M,\xi),\nu)$.

\begin{proof}
  For any $x\in W$ and $t\in\R$, a direct computations shows that we have $\varphi_{H_v}^t(x)=\varphi_{H}^{f_v'(H(x))t}$. Moreover, since $f_{v+w}=f_v+f_w$, we get that
  \[\varphi_{H_{v+w}}^t(x)=\varphi_H^{f_v'(H(x))t+f_w'(H(x))t}=\varphi_H^{f_v'(H(x))t}\circ\psi_H^{f_w'(H(x))t}=\varphi_{H_v}^t(x)\circ\psi_{H_w}^t(x).\]
  Therefore $\Phi$
  is a group homomorphism.

  Let us show that the set of critical values of $H_v$, denoted by $CV(H_v)$, is exactly $\{v_i\ |\ i\in\N_{>0}\}$.  First, for any $i\in\N_{>0}$, there exists $s_i$ in the interior of $I_i$ such that $\varphi_i(s_i)=1/2$. Since $I_i$ is included inside $H(W)$, there exists $x_i\in W$ such that $H(x_i)=s_i$.  By Remark \ref{rem:isometric embedding}  we get that $\ud H_v(x_i)=0$ and $H_v(x_i)=v_i$. Thus $\{v_i\ |\ i\in\N_{>0}\}\subset CV(H_v)$. 
  
  To prove the converse inclusion, note that  if $x\in W$ is a critical point of $H_v$ then either $f_v'(H(x))=0$ or $\ud H(x)=0$. 

  \textbf{Case 1:} If $\ud H(x)=0$, then  $H(x)\notin [0,1]$ and $H_v(x)=f_v(H(x))=0$ because $f_v$ is supported in $[0,1]$.

  \textbf{Case 2:} If $f_v'(H(x))=0$ and $f_v(H(x))\ne 0$. In particular $s:=H(x)$ is in $(0,1)$ since $f_v$ is supported there. Therefore, there exists some $i\in\N_{>0}$ such that $s$ is in the interior of $I_i$. Thus, by Remark \ref{rem:isometric embedding}, $f_v'(s)=v_i g'(\varphi_i(s))\varphi_i'(s)=0$ and we deduce that $g'(\varphi_i(s))=0$. But the only critical point of $g$ in $(0,1)$ is $1/2$, so $\varphi_i(s)=1/2$, and $f_v(s)=v_ig(\varphi_i(s))=v_ig(1/2)=v_i$.

  Hence, we have proven that 
  \[CV(H_v)=\{v_i\ |\ i\in\N_{>0}\}.\] 

  Therefore, by Lemma \ref{lem:isometric embedding}
  \[c_{R_0}(\varphi_{H_v\circ\pi}^t)=\max_{i\in\N_{>0}} v_i.\]
  Moreover, since $(\varphi_{H_v\circ\pi}^t)^{-1}=\varphi_{-H_v\circ\pi}^t$ we get that 
  \[\begin{aligned}
    c_{R_0}(\varphi_{H_v\circ\pi}^t)+c_{R_0}(\varphi_{-H_v\circ\pi}^t)&=\max_{i\in\N_{>0}} v_i+\max_{i\in\N_{>0}}(-v_i)=\|v\|_{osc}
  \end{aligned}\]
and this concludes the proof. 
\end{proof}

\subsection{Proof of Theorems \ref{theorem:FPR} and \ref{prop: comparison with colin-sandon oscillation}}
In this short subsection we prove Theorems \ref{theorem:FPR} and \ref{prop: comparison with colin-sandon oscillation}.

\begin{proof}[Proof of Theorem \ref{theorem:FPR}]
  Let $\varphi_{t}$ be a contact isotopy and set $N_{+}:=\ell_{R}(\varphi_{t})\in \Z$ and $N_{-}:=\ell_{R}(\varphi_{t}^{-1})\in \Z$. By definition of $\ell_{R}$ we have
  \[\varphi_{t}\cleq R_{N_{+}t}\quad\text{and}\quad \varphi_{t}^{-1}\cleq R_{N_{-}t}.\]
  By monotonicity \ref{item:monotonicity} and normalization \ref{item:normalization} of $c_{R}$, we deduce that
  \[c_{R}(\varphi_{t})\leq N_{+}\quad\text{and}\quad c_{R}(\varphi_{t}^{-1})\leq N_{-}.\]
  Since $N_{+},N_{-}\in\Z$, taking ceilings yields: $$\nu_{R}(\varphi_{t})=\lceil c_{R}(\varphi_{t})\rceil+\lceil c_{R}(\varphi_{t}^{-1})\rceil\leq N_{+}+N_{-}=\ell_{R}(\varphi_{t})+\ell_{R}(\varphi_{t}^{-1}),$$ as desired.
\end{proof}

\begin{proof}[Proof of Theorem \ref{prop: comparison with colin-sandon oscillation}]
  To prove Theorem \ref{prop: comparison with colin-sandon oscillation} it is enough to show that $c_R(\varphi_t)\leq \widetilde{\nu_{\mathrm{osc}}^+}([\varphi_t])$ for any contact isotopy $\varphi_t\in\overline{CI}(M)$. 

  To do so, first remark that $c_R(\varphi_t)<1$ for any embedded contact isotopy $\varphi_t$ starting at the identity. Indeed, by Theorem \ref{theorem:automatic-continuity}, the map $c:[0,1]\to\R,\ s\mapsto c_R(\varphi_{st})$ is continuous. Moreover, by normalization, $c(0)=0$. If we assume by contradiction that $c_R(\varphi_t)=c(1)\geq 1$ it implies that there exists $s\in(0,1]$ such that $c(s)=c_R(\varphi_{st})=1$. Thus $\{1\}\in\spec_R(\varphi_{st})$ and since $R$ is $1$-periodic it implies that $\Z\subset \spec_R(\varphi_{st})$. In particular we get the contradiction that the isotopy $\varphi_t$ is not embedded. 

  Now let $k=\widetilde{\nu_{\mathrm{osc}}^+}(\tphi)$. By definition it means that there exists $N\in\N$ embedded monotone isotopies $\varphi_t^1,\cdots,\varphi_t^N$ starting at the identity, $k$ of which are positive and, $[\varphi_t^1\circ\cdots\circ\varphi_t^N]=\tphi$. Denoting by $\varphi_t^{\sigma(1)},\cdots,\varphi_t^{\sigma(k)}$ the positive isotopies, we deduce that
  \[c_R(\tphi)=c_R(\varphi_t^1\circ\cdots\circ\varphi_t^N)\leq \sum\limits_{i=1}^N c_R(\varphi_t^i)\leq \sum\limits_{i=1}^k c_R\left(\varphi_t^{\sigma(i)}\right)\leq k\]
  where the first inequality is a consquence of subadditivity of $c_R$, the second comes from monotonicity of $c_R$, and the last from the above discussion. This concludes the proof. \end{proof}

\subsection{Proof of Theorem \ref{theorem:non-squeezing}}
In this Section we use the notations of \S \ref{sec:non-squeezing} and don't recall them.

\begin{proof}[Proof of Theorem \ref{theorem:non-squeezing}]

  The fact that $C_R(U_1)\leq a_1$ is a consequence of Lemma \ref{lem: capacity-energy inequality}. More precisely, for any $\delta>0$ there exists a contact isotopy $\psi_t$ such that $\psi_1(U_1)\cap
  R_\R(U_1)=\emptyset$ and 
  \[c_{R}(\psi_t)+c_{R}(\psi_t^{-1})\leq  a_1+\delta.\]   For the construction of $\psi_t$ we refer the reader to Proposition 6.3 and Proposition 8.4 \cite{arlove2024contactnonsqueezingvariousclosed}.

  Now let us prove that $C_R(U_2)\geq a_2$ by mimicking \cite{arlove2024contactnonsqueezingvariousclosed}.  Consider $0<\varepsilon< a_2$ and a smooth function $f : \R_{\geq 0}\to\R_{\geq0}$ supported in $[0,\frac{a_2}{\pi})$
  that satisfies moreover :
  \begin{enumerate}
  \item $f(t)=a_2-\varepsilon$ for $t$ in a non-empty neighborhood of $\{0\}$
  \item $-\pi <f'(t)\leq 0$ for all $t\in\R_{\geq 0}$
  \item $f'(t)=0$ if and only if $f(t)\in\{a_2-\varepsilon,0\}$
  \end{enumerate}
  Let $G:W\to \R$ be the Hamiltonian function defined by 
  \[G:W\to\R \quad  \quad 
    x\mapsto \left\{
      \begin{array}{ll}
        f(\|e_2^{-1}(x)\|) & \text{ if } x\in e_2(B(a_2))\\
        0 & \text{ otherwise}
      \end{array}
    \right. \]
  where $\|\cdot\|$ denotes the standard Euclidean norm in $\R^{2n}$. Finally, consider the $\alpha$-contact Hamiltonian 
  \[h : M\to \R\quad \quad x\mapsto G(\pi(x))\]
  where $\alpha$ is the contact form dual to $R$. Let us denote by $\varphi_h^t$ the contact isotopy $h$ generates, i.e. $\alpha(\frac{d}{dt}\varphi_h^t)=h(\varphi_h^t)$. A direct computation shows that for any $T\in[0,1]$ the universal spectrum satisfies
  \[\spec_{R}^{univ}(\varphi_{tT})=\left\{0,T(a_2-\varepsilon)\right\}.\]
  Since $\id\cleq\varphi_{tT}$ and $\varphi_{tT}\ne \id$ for  $T>0$ small enough, we deduce that $c_{R}(\varphi_{tT})=T(a-\varepsilon)$ (for example see the steps 3 and 4 of the proof of Proposition \ref{prop : non-degeneracy}). Thus $c_R(\varphi_t)=T(a_2-\varepsilon)$ by continuity. Since $\varphi_t$ is supported in $U_2$ and $\varepsilon>0$ can be choosen arbitrary small this concludes the proof. \end{proof}

\section{A contact Floer cohomology for hypertight contact manifolds}
\label{sec:symplectic-cohomology}

We will construct spectral selectors using contact Floer cohomology with the exact filling replaced by the symplectization $SM$ with a particular type of Hamiltonian system near the negative end. Other than this treatment of the negative end, the construction emulates that of \cite{cant-JFPTA-2026,cant-JTA-2025,djordjević2025quantitativecontacthamiltoniandynamics} in the case of Liouville fillings.

We will work with the \emph{contractible free homotopy class component} of symplectic cohomology. In practice, this means that all Floer complexes are defined using only contractible orbits.

Throughout this section, we assume that $(M,\alpha)$ is a hypertight contact manifold; this means the Reeb flow $R_{0}$ associated to the contact form $\alpha$ has no contractible periodic orbits.

The main result we aim to prove is Theorem \ref{theorem:main-engine}, concerning the existence of a spectral selector $c_{R}$ satisfying properties \ref{item:universal-spectrality} through \ref{item:normalization} (for any Reeb flow, including $R\ne R_{0}$). The spectral selector we will ultimately define in \S\ref{sec:constr-spectr-select} is in fact defined in terms of a more basic measurement $\mathbf{B}$ \S\ref{sec:cont-morph} taking values in $\set{0,1}$. The overview of \S\ref{sec:symplectic-cohomology} is:
\begin{itemize}
\item admissible Hamiltonian systems \S\ref{sec:hamiltonian-systems-on-SM};
\item SFT type almost complex structures \S\ref{sec:reeb-admiss-almost};
\item Floer cohomology complex \S\ref{sec:floer-cohomology};
\item Hamiltonian connections and the Floer TQFT \S\ref{sec:floers-equat-assoc};
\item the basic $\set{0,1}$-valued measurement $\mathbf{B}$ \S\ref{sec:the-basic-measurement};
\item construction of the spectral selectors $c_{R}$ \S\ref{sec:constr-spectr-select};
\item proofs involving connections on the cylinder \S\ref{sec:connections-on-a-cylinder};
\item proofs involving connections on the pair of pants \S\ref{sec:pair-pants-product},
\item a priori estimates (energy, gradient, $L^{\infty}$) \S\ref{sec:priori-estimates},
\end{itemize}

\subsection{Hamiltonian systems on the symplectization of a contact manifold}
\label{sec:hamiltonian-systems-on-SM}

The spectral selectors are extracted from the Hamiltonian Floer theory of certain Hamiltonian systems on the symplectization of a contact manifold. In this section, we explain the precise class of systems we will use as inputs to the Floer theory.

\subsubsection{The universal property for the symplectization}
\label{sec:recoll-sympl}

Recall that each cooriented contact manifold $M$ can be presented as the quotient of an exact symplectic manifold $(SM,\lambda)$ by its Liouville flow, and we may suppose that:
\begin{enumerate}
\item\label{symplectization:1} the \emph{Liouville vector field} $Z$, satisfying $\d\lambda(Z,-)=\lambda$, is complete,
\item the flow generated by $Z$ is a free and proper $\R$-action,
\item\label{symplectization:3} there is a submersion $\pi:SM\to M$ whose fibers are the flow lines of $Z$ and such that any section $\alpha:M\to SM$ is such that $\ker(\alpha^{*}\lambda)=\xi$, with the correct coorientation.
\end{enumerate}
The item \ref{symplectization:3} can be summarized as saying that the choice of a \emph{cooriented contact form} for $(M,\xi)$ is the same as the choice of a section of $SM\to M$.

The data of $(SM,\lambda,\pi:SM\to M)$ satisfying \ref{symplectization:1} through \ref{symplectization:3} is determined up to a unique diffeomorphism preserving $\lambda$ and $\pi$. We call any such manifold $(SM,\lambda,\pi:SM\to M)$ the \emph{symplectization} of $M$.

\begin{remark}
  There are various explicit constructions of the symplectization in the literature; see \cite[Chapter 4, \S2.1]{arnold-givental-EMS-1990}.

\end{remark}

\subsubsection{Contact Hamiltonian vector fields}
\label{sec:cont-hamilt-vector-fields}

Let $SM$ denote the symplectization of a contact manifold $(M,\xi)$, and let $Z$ denote the Liouville vector field on $SM$, as above.
\begin{definition}
  A smooth function $H:SM\to \R$ is said to be \emph{contact Hamiltonian function} provided that:
  \begin{equation*}
    \d H(Z)-H=\mathit{const}.
  \end{equation*}
  This is equivalent to requiring that the Hamiltonian vector field $X_{H}$ satisfying $\d\lambda(-,X_{H})=\d H$ satisfies $[Z,X_{H}]=0$.

  In this case, we say that $X_{H}$ is a \emph{contact Hamiltonian vector field}; the class of contact Hamiltonian vector fields will be denoted $\mathfrak{V}(M)$.
\end{definition}

The following lemma shows that the choice of a contact Hamiltonian vector field on $SM$ is equivalent to the choice of a contact vector field on $M$; see \cite[Chapter 4, \S2.2]{arnold-givental-EMS-1990}, \cite[\S2.1.1]{brocic-cant-JFPTA-2024}.
\begin{lemma}\label{lemma:1-1-correspondence}
  If $(SM,\lambda,\pi)$ is the symplectization of $(M,\xi)$, then for any contact Hamiltonian vector field $X$ on $SM$, there is a vector field $X_{M}$ on $M$ such that:
  \begin{equation*}
    \d\pi(X)=X_{M}\circ \pi
  \end{equation*}
  and the flow of $X_{M}$ on $M$ preserves the contact distribution, i.e., $X_{M}$ is a contact vector field for $(M,\xi)$.

  Conversely, given a contact vector field $X_{M}$ on $M$, there is a unique symplectic vector field $X$ on $SM$ such that $\d\pi(X)=X_{M}\circ \pi$, and moreover $X$ is a contact Hamiltonian vector field.
\end{lemma}

\subsubsection{Contact isotopies and the discriminant}
\label{sec:cont-isot-discr}

Let us denote by $\overline{\mathit{CI}}(M)$ the group of contact isotopies of $M$, namely smooth families: $$t\in [0,1]\mapsto \varphi_{t}\in \conto(M,\xi)$$ such that $\varphi_{0}=\id$. We agree to denote an element of $\overline{\mathit{CI}}(M)$ by the symbol $\varphi_{t}$ when there is no loss of confusion (the letter $t$ acts as a placeholder).

\begin{definition}
  A contact isotopy $\varphi_t\in \overline{\mathit{CI}}(M)$ is called \emph{non-discriminant} if $\varphi_0=\id$ and if it does not admit contractible discriminant point, i.e. if $x$ is a discriminant point of $\varphi_1$ then the loop $t\mapsto \varphi_{t}(x)$ is required to be non-contractible. The set of non-discriminant contact isotopies will be denoted by $\mathit{CI}(M)$; see \cite{cant-kilgore-zhang-arXiv-2026} and the references therein.
\end{definition}

\subsubsection{$R$-admissible Hamiltonian vector fields}
\label{sec:admiss-hamilt-vector-fields}

Fix a Reeb vector field $R$ on $M$; by Lemma \ref{lemma:1-1-correspondence}, there exists a contact Hamiltonian function: $$r:SM\to \R$$ such that $X_{r}$ is related to $R$ under the projection $\pi:SM\to M$. Moreover:
\begin{itemize}
\item we may uniquely determine $r$ by requiring that $\d r(Z)=r$; then,
\item because $R$ is Reeb, it holds that $r>0$.
\end{itemize}

\begin{definition}\label{definition:R-admissible-VF}
  A Hamiltonian vector field $X$ on $SM$ is called \emph{$R$-admissible}, with radius $r_{0}$, provided that:
  \begin{enumerate}
  \item\label{item:slope} $X=-aX_{r}$ for some $a\ge 0$ on the region $\set{r\le 1}$;
  \item\label{item:IR} $X$ agrees with a contact Hamiltonian vector field on $\set{r\ge r_{0}}$.
  \end{enumerate}
  Let us denote this class of vector fields by the symbol $\mathfrak{X}(R,r_{0})$. Let:
  \begin{equation*}
    a:\mathfrak{X}(R,r_{0})\to [0,\infty),\quad
    \mathit{IR}:\mathfrak{X}(R,r_{0})\to \mathfrak{V}(M)
  \end{equation*}
  be the functions which associate $X$ to:
  \begin{itemize}
  \item the unique number $a\ge 0$ so that \ref{item:slope} holds,
  \item the contact Hamiltonian vector field $\mathit{IR}(X)$ which agrees with $X$ in the region $r\ge r_{0}(X)$; we call $\mathit{IR}(X)$ the \emph{ideal restriction} of $X$.
  \end{itemize}
  We topologize $\mathfrak{X}(R,r_{0})$ using the  $C^{\infty}_{\mathit{loc}}$ topology (inherited from the space of all vector fields on $SM$). Then both $a$ and $\mathit{IR}$ are continuous functions (the space of contact Hamiltonian vector fields $\mathfrak{V}(M)$ has the $C^{\infty}_{\mathit{loc}}$ topology).

  Finally, we define $\mathfrak{X}(R)$ to be the union of the subspaces $\mathfrak{X}(R,r_{0})$, topologized as a direct limit.
\end{definition}

\subsubsection{$R$-admissible Hamiltonian isotopies}
\label{sec:admiss-hamilt-isotopies}

\begin{definition}
  An \emph{$R$-admissible Hamiltonian isotopy} $t\in [0,1]\mapsto \varphi_{t}$ is an isotopy of $SM$ whose infinitesimal generator $X_{t}$ satisfies $X_{t}\in \mathfrak{X}(R)$ for all time $t\in [0,1]$. More precisely, the map:
  \begin{equation}\label{eq:generators}
    t\in [0,1]\to X_{t}\in \mathfrak{X}(R)
  \end{equation}
  should factor through $\mathfrak{X}(R,r_{0})$ for some $r_{0}$ large enough (as $\mathfrak{X}(R)$ is considered as a direct limit), should be a smooth family of vector fields in the usual sense, and should satisfy $\int_{0}^{1}a(X_{t})\d t>0$. The set of such isotopies is denoted $\mathit{HI}(R)$.

  We topologize $\mathit{HI}(R)$ via its identification with the set of smooth maps \eqref{eq:generators}.
\end{definition}
\begin{lemma}\label{lemma:sub-semigroup}
  The set $\mathit{HI}(R)$ is a sub-semigroup of the group of all isotopies, i.e., it is closed under composition.
\end{lemma}
\begin{proof}
  The generator of $\varphi_{t}\circ \psi_{t}$ is equal to:
  \begin{equation}\label{eq:generator-compo}
    X_{t}+\d\varphi_{t}\circ Y_{t}\circ \varphi_{t}^{-1}
  \end{equation}
  where $X_{t},Y_{t}$ are the generators of $\varphi_{t},\psi_{t}$, respectively. It therefore is sufficient to prove that \eqref{eq:generator-compo} remains in the set $\mathfrak{X}(R)$. This is a straightforward verification. The first key idea is that:
  \begin{itemize}
  \item $\varphi_{t}^{-1}$ preserves $\set{r\le 1}$ and the vector field $X_{r}$ on the region $\set{r\le 1}$;
  \end{itemize}
  this is used to prove $X_{t}+\d\varphi_{t}\circ Y_{t}\circ \varphi_{t}^{-1}$ satisfies \ref{item:slope}. The next ideas are:
  \begin{itemize}
  \item $\varphi_{t}$ and $\varphi_{t}^{-1}$ commute with the positive Liouville flow on $\set{r\ge r_{1}}$,
  \item $\varphi_{t}^{-1}$ maps the region $\set{r\ge r_{2}}$ into $\set{r\ge r_{0}}$.
  \end{itemize}
  Here $r_{1},r_{2}$ are chosen large enough (with $r_{2}$ chosen relative $r_{0}$). Then, on $\set{r\ge \max\set{r_{1},r_{2}}}$, it holds that $X_{t}+\d\varphi_{t}\circ Y_{t}\circ \varphi_{t}^{-1}$ commutes with the positive Liouville flow, provided that $X_{t}$ and $Y_{t}$ commute with the positive Liouville flow on $\set{r\ge r_{0}}$. This is used to establish \ref{item:IR}. This completes the proof.
\end{proof}
\begin{remark}
  The proof of Lemma \ref{lemma:sub-semigroup} uses the full space $\mathfrak{X}(R)$ rather than $\mathfrak{X}(R,r_{0})$. Moreover, it requires that the ``slope'' $a(t)$ in the negative end is allowed to vary (indeed, under composition, the slopes add).
\end{remark}

\begin{definition}\label{definition:non-degenerate-R-admissible}
  An $R$-admissible isotopy $\varphi_{t}$ is said to be \emph{non-degenerate} provided all contractible loops of the form: $$t\in [0,1]\mapsto \varphi_{t}(x)$$ are such that $\d\varphi_{1,x}$ does not have $1$ as an eigenvalue.

  Let us agree to denote by $\mathscr{O}(\varphi_{t})$ the collection of such contractible loops, and note that it is a finite set if $\varphi_{t}$ is non-degenerate.
\end{definition}

\subsubsection{The ideal restriction map}
\label{sec:ideal-restriction-map}

There is an induced map:
\begin{equation*}
  \mathit{IR}:\mathit{HI}(R)\to \overline{\mathit{CI}}(M)
\end{equation*}
which sends the $R$-admissible isotopy $\varphi_{t}$ generated by $X_{t}$ to the contact isotopy generated by $\mathit{IR}(X_{t})$. The fibers of this map are convex, as they are identified with families $t\mapsto X_{t}$ with fixed ideal restriction $\mathit{IR}(X_{t})$ (and this is a convex subset of $\mathfrak{X}(R)$).

\begin{lemma}
  If $\varphi_{t}$ is non-degenerate, then $\mathit{IR}(\varphi_{t})$ is a non-discriminant contact isotopy, i.e., $\mathit{IR}(\varphi_{t})\in \mathit{CI}(M)$.
\end{lemma}
\begin{proof}
  This is because $\mathscr{O}(\varphi_{t})$ is finite, and so cannot have contractible orbits outside of a compact subset of $SM$.
\end{proof}

\subsection{Reeb-admissible almost complex structures and Floer's equation}
\label{sec:reeb-admiss-almost}

In this section we define the class of almost complex structures used in the construction of the Floer complex in \S\ref{sec:floer-cohomology}.

\subsubsection{The class of Reeb-admissible almost complex structures}
\label{sec:class-reeb-admiss}

Throughout we let $R$ denote a Reeb flow on $M$, and let $X_{r}$ denote the corresponding vector field on $SM$, and $r:SM\to (0,\infty)$ the associated contact Hamiltonian function, as in \S\ref{sec:admiss-hamilt-vector-fields}.

\begin{definition}
  An almost complex structure $J$ is said to be $R$-admissible provided that:
  \begin{enumerate}[label=(J\arabic*)]
  \item\label{item:J1} $\lambda J=\d r$ and $JZ=R$,
  \item\label{item:J2} $J\d Z_{s}=\d Z_{s}J$ (where $Z_{s}$ denotes the Liouville flow by time $s$), and,
  \item\label{item:J3} $J$ is $\d\lambda$-compatible, i.e., $g_{J}(v,w):=\d\lambda(v,Jw)$ is a Riemannian metric on $SM$.
  \end{enumerate}
  We denote the class of such almost complex structures by $\mathit{ACS}(R)$; see \cite[\S2.2]{hofer-inventiones-1993}, \cite[\S1.4]{eliashberg-givental-hofer-GAFA-2000}, \cite[\S2.1]{BEHWZ-GT-2003}, \cite[\S3.2]{abouzaid-seidel-GT-2010}, \cite[\S1.3]{WendlSFTLectures2020} for similar conditions.
\end{definition}
\begin{remark}\label{remark:le-metric}
  Because of condition \ref{item:J2}, the rescaled metric $g:=r^{-1}g_{J}$ is a Liouville equivariant Riemannian metric on $SM$, i.e., the Liouville flow $Z_{s}$ acts by isometries, and satisfies $\d\lambda(v,Jv)=r\abs{v}_{g}^{2}$.
\end{remark}

\subsubsection{The twist of an almost complex structure}
\label{sec:twist-an-almost}

In our approach to Floer theory on $SM$, the following ``twisting'' operation will prove useful. Suppose that $J\in \mathit{ACS}(R)$ and $\tau:\R/\Z\to \R$.

\begin{definition}
  The \emph{twist} of $J$ by $\tau$ is the $t$-dependent family of almost complex structures given by:
  \begin{equation*}
    R_{\tau(t)}^{*}J:=\d R_{-\tau(t)}J\d R_{\tau(t)},
  \end{equation*}
  where $R_{s}$ denotes the time $s$ flow by $R=X_{r}$. We note that $R_{\tau(t)}^{*}J$ remains in $\mathit{ACS}(R)$ for each $t$.
\end{definition}
The significance of this operation is the following:
\begin{lemma}\label{lemma:effect-under-twisting}
  A map $w:[a,b]\times \R/\Z\to SM$ solves:
  \begin{equation*}
    \partial_{s}w+J(w)\partial_{t}w=0
  \end{equation*}
  if and only if:
  \begin{itemize}
  \item $u(s,t):=Z_{-\bar{a}s}R_{-\tau(t)}(w(s,t))$,
  \item $J_{t}:=R_{\tau(t)}^{*}J$
  \end{itemize}
  solves:
  \begin{equation*}
    \partial_{s}u+J_{t}(u)(\partial_{t}u-(\bar{a}-\tau'(t))R(u))=0.
  \end{equation*}
\end{lemma}
\begin{proof}
  This is a straightforward computation.
\end{proof}

\subsubsection{The canonical twist for an $R$-admissible Hamiltonian isotopy}
\label{sec:canon-twist-assoc}

Let $\varphi_{t}\in \mathit{HI}(R)$ be generated by $X_{t}\in \mathfrak{X}(R)$. By Definition \ref{definition:R-admissible-VF}, we can write:
\begin{equation*}
  X_{t}=a(t)R\text{ in the region }r\le 1.
\end{equation*}
Since $a:\R/\Z\to (-\infty,0]$ is a smooth function with $\bar{a}:=\int_{0}^{1}a(t)\d t<0$, we can write it as:
\begin{equation*}
  a(t)=\bar{a}-\tau'(t)\text{ for a unique function }\tau:\R/\Z\to \R\text{ with }\tau(0)=0.
\end{equation*}
\begin{definition}
  Given $\varphi_{t}$, let $\bar{a}$ and $\tau$ be as above. We define: $$J_{t}:=R_{\tau(t)}^{*}J$$ to be the \emph{canonical twist} of $J\in \mathit{ACS}(R)$ by $\varphi_{t}$.
\end{definition}
\begin{lemma}\label{lem:twisting lemma}
  Suppose that $\varphi_{t}\in \mathit{HI}(R)$, $X_{t}$ is its generating vector field, and $J_{t}$ be the canonical twist of $J$ associated to $\varphi_{t}$. Given a solution to the problem:
  \begin{equation}\label{eq:twisted-cylinder}
    \left\{
      \begin{aligned}
        &\Sigma\subset \R\times \R/\Z\text{ a smooth subdomain},\\
        &u:I\times \R/\Z\to SM,\text{ (where }I\subset \R\text{ is an interval)},\\
        &\partial_{s}u+J_{t}(u)(\bd_{t}u-X_{t}(u))=0,\\
        &u(\Sigma)\subset \set{r\le 1},
      \end{aligned}
    \right.
  \end{equation}
  it holds that $w(s,t)=Z_{\bar{a}s}R_{\tau(t)}(u(s,t))$ is $J$-holomorphic:
  \begin{equation*}
    \left\{
      \begin{aligned}
        &w:\Sigma\to SM,\\
        &\partial_{s}w+J(w)\bd_{t}w=0,
      \end{aligned}
    \right.
  \end{equation*}
  where $X_{t}=a(t)R$ on $\set{r\le 1}$, $a(t)=\bar{a}-\tau'(t)$, and $J_{t}=R_{\tau(t)}^{*}J$, as above.
\end{lemma}
\begin{proof}
  This is an obvious corollary of Lemma \ref{lemma:effect-under-twisting}.
\end{proof}
The purpose of this lemma is that the $J$-holomorphic map $w$ in the symplectization $SM$ can be analyzed via SFT methods \cite{BEHWZ-GT-2003}. Such analysis is used in the proof of the ``minimum principle'' needed to establish compactness results for the moduli space of solutions to Floer's equation (for this ``minimum principle'' we will also invoke the hypertight requirement $R$ has no contractible periodic orbits). We return to this point in \S\ref{sec:priori-estimates}.

\subsection{The Floer cohomology of a contact-at-infinity isotopy}
\label{sec:floer-cohomology}

Throughout this section we fix a Reeb flow $R$ on $M$ which has no contractible periodic orbits. The purpose of this section is the construction of the Floer complex $\mathit{CF}(\varphi_{t},J)$ associated to a \emph{Floer datum} $(\varphi_{t},J)$.
\begin{definition}\label{definition:floer-datum}
  A \emph{Floer datum} $(\varphi_{t},J)\in \mathit{FD}(R)$ is a pair consisting of:
  \begin{itemize}
  \item an $R$-admissible Hamiltonian isotopy $\varphi_{t}\in \mathit{HI}(R)$ (see \S\ref{sec:admiss-hamilt-isotopies}),
  \item an $R$-admissible almost complex structure $J\in \mathit{ACS}(R)$ (see \S\ref{sec:reeb-admiss-almost}),
  \end{itemize}
  that is sufficiently generic that $\varphi_{t}$ is non-degenerate in the sense of Definition \ref{definition:non-degenerate-R-admissible} and the moduli space of Floer cylinders \S\ref{sec:moduli-space-floer} is  cut transversally; see \S\ref{sec:suff-gener-data} for details on the latter point.
\end{definition}
The construction requires the choice of a coefficient field; we fix $\mathbf{F}$ a field of characteristic two. The output of the construction is an:
\begin{quote}
  $\mathbf{F}$-vector space $\mathit{CF}(\varphi_{t},J)$ with a differential $d$,
\end{quote}
i.e., an object of the category of chain complexes $\mathit{Ch}(\mathbf{F})$. The homology of the resulting complex is denoted $\mathit{HF}(\varphi_{t},J)$, and is an $\mathbf{F}$-vector space, i.e., an object of the category $\mathit{Vect}(\mathbf{F})$.

The remainder of this section \S\ref{sec:floer-cohomology} is dedicated to the construction of the Floer chain complex $\mathit{CF}:\mathit{FD}(R)\to \mathit{Ch}(\mathbf{F})$, which happens in \S\ref{sec:defin-floer-compl}.

\subsubsection{Moduli space of Floer cylinders}
\label{sec:moduli-space-floer}

Let $\mathscr{M}$ denote the moduli space:
\begin{equation}\label{eq:floers-equation}
  \mathscr{M}:=\left\{
    \begin{aligned}
      &u:\R\times \R/\Z\to SM,\\
      &t\mapsto u(0,t)\text{ is contractible},\\
      &\partial_{s}u+J_{t}(u)(\bd_{t}u-X_{t}(u))=0,\\
      &\mathit{FE}(u):=\textstyle\int \omega(\partial_{s}u,\partial_{t}u-X_{t}(u))\d s\d t<\infty
    \end{aligned}
  \right.
\end{equation}
where:
\begin{itemize}
\item $X_{t}$ is the generator of $\varphi_{t}$,
\item $J_{t}$ is the canonical twist of $J$ associated to $\varphi_{t}$, as in \S\ref{sec:canon-twist-assoc}.
\end{itemize}
\begin{remark}\label{remark:free-or-not-free}
  There is an $\R$-action on $\mathscr{M}$ by reparametrizations; it is a free action on the component where $\mathit{FE}(u)>0$. The piece where $\mathit{FE}(u)=0$ is a collection of so-called ``stationary solutions'' solving $u(s,t)=\gamma(t)$.
\end{remark}

\subsubsection{Moduli space with asymptotics}
\label{sec:moduli-space-with}

Assume that $\varphi_{t}$ is non-degenerate in the sense of Definition \ref{definition:non-degenerate-R-admissible}. As is well-known (see \cite{Salamon1999}) each $u\in \mathscr{M}$ is asymptotic at its ends to $1$-periodic orbits $\gamma_{-},\gamma_{+}\in \mathscr{O}(\varphi_t)$. We can therefore partition $\mathscr{M}$ into components indexed by asymptotics:
\begin{equation*}
  \mathscr{M}(\gamma_+,\gamma_-):=\{
  u\in \mathscr{M}:\lim_{s\to\pm\infty}u(\pm s,t)=\gamma_{\pm}(t)
  \}.
\end{equation*}
It is clear that the asymptotics $\gamma_{\pm}$ are contractible, by the definition \eqref{eq:floers-equation}.

\subsubsection{Sufficiently generic data}
\label{sec:suff-gener-data}

We continue to assume $\varphi_{t}$ is non-degenerate. At each solution $u\in \mathscr{M}$ one can linearize the PDE \eqref{eq:floers-equation} and obtain a Fredholm operator:
\begin{itemize}
\item $D_{u}:W^{1,p}(u^{*}TSM)\to L^{p}(u^{*}TSM)$ for $p>2$,
\end{itemize}
by the standard linearization procedure which we recall in greater detail in a more complicated setting \S\ref{sec:line-being-tranv}. We say that $u$ is \emph{regular} if
\begin{equation*}
  \dim \ker D_{u}=\mathit{index}(D_{u}).
\end{equation*}
If all solutions $u\in \mathscr{M}$ are regular, then we say $\mathscr{M}$ is cut transversally. This is what we require of $(\varphi_{t},J)$ in Definition \ref{definition:floer-datum}. The seminal work of \cite{floer-hofer-salamon-duke-1995} establishes that this holds for generic Floer data, and so $\mathit{FD}(R)$ is non-empty. The precise statement we are using is:
\begin{proposition}\label{prop:transversality}
  Fix $J\in \mathit{ACS}(R)$, $\varphi_{t}\in \mathit{HI}(R)$, and let $X_{t}$ denote the generator of $\varphi_{t}$. Let $U(\varphi_{t},r_{0})\subset \mathit{HI}(R)$ be all Hamiltonian isotopies $\varphi'_{t}$ whose generators $X'_{t}$ agree with $X_{t}$ outside the band $A(r_{0})=\set{r\in (1,r_{0})}$. If every contractible $1$-periodic orbit of $\varphi_{t}$ intersects $A(r_{0})$, then there is a dense open subset of $\varphi_{t}'\in U(\varphi_{t},r_{0})$ such that $(\varphi_{t}',J)\in \mathit{FD}(R)$.
\end{proposition}
\begin{proof}
  This follows from the arguments of \cite{floer-hofer-salamon-duke-1995}; see also \cite{mcduff-salamon-book-2012}.
\end{proof}

As usual in Floer theory, when transversality can be achieved, it holds that $\mathscr{M}$ is a manifold, with components of varying dimensions and a natural $\R$ action induced by translation in the $\R$-coordinate. The component with given asymptotics $\mathscr{M}(\gamma_{-},\gamma_{+})$ may itself be decomposed into pieces $\mathscr{M}_k(\gamma_-,\gamma_+)$ of dimension $k\in\mathbb{N}$.

\subsubsection{Statement of the a priori estimates}
\label{sec:stat-priori-estim}

The other important pre-requisite to do Floer theory (beyond having moduli spaces which are cut out transversally) are the a priori estimates needed in Floer theoretic compactness arguments. The compactness statements are a bit involved to state precisely in a unified way since they involve ``breaking'' where a sequence of solutions $u_{k}\in \mathscr{M}$ ``breaks'' into multiple components. However, by now, these compactness arguments are well understood and are known to apply provided that one can ensure various a priori estimates. On this front, we have:
\begin{proposition}
  Suppose that $(\varphi_{t},J)\in \mathit{FD}(R)$, as above. Then, with respect to a Liouville equivariant Riemannian metric $g$, all sequences $u_{n}$ of \eqref{eq:floers-equation} satisfy:
  \begin{enumerate}[label=(A\arabic*)]
  \item\label{apriori-1} $\sup_{n}\mathit{FE}(u_{n})<\infty$, (energy bound)
  \item\label{apriori-2} $\sup_{n}\sup_{z\in \Sigma}\abs{\d u_{n}(z)}_{g}<\infty$, (gradient bound)
  \item\label{apriori-3} $\sup_{n}\mathit{diam}_{g}(u_{n})<\infty$, (diameter control, aka, $L^{\infty}$ bound),
  \end{enumerate}
  (recall that we assume $R$ is a hypertight Reeb flow).
\end{proposition}
We defer the proof to \S\ref{sec:priori-estimates}; briefly \ref{apriori-1} is a simple application of Stokes' theorem; \ref{apriori-2} uses SFT bubbling analysis à la \cite{BEHWZ-GT-2003} and hypertightness; \ref{apriori-3} uses similar SFT breaking analysis and hypertightness.

\subsubsection{Definition of the Floer complex}
\label{sec:defin-floer-compl}

Let $(\varphi_{t},J)\in \mathit{FD}(R)$. The three a priori estimates in \S\ref{sec:stat-priori-estim} are sufficient to build the Floer complex; let us introduce:
\begin{equation*}
  \mathit{CF}(\varphi_{t})=\mathbf{F}\text{ vector space generated by }\mathscr{O}(\varphi_{t});
\end{equation*}
see Definition \ref{definition:non-degenerate-R-admissible}.\footnote{If $\mathscr{O}(\varphi_{t})=\emptyset$, then $\mathit{CF}(\varphi_{t})=0$; this observation is used in \S\ref{sec:prop-basic-invariant} when we compute the Floer cohomology in the case $\varphi_{t}=R_{-\epsilon t}$.}

\begin{proposition}
  For regular data $(\varphi_{t},J)$, the mod two Floer differential:
  \begin{equation*}
    d(\gamma_{+})=\sum_{\gamma_{-}}\#(\mathscr{M}_1(\gamma_{+},\gamma_{-})/\R)\gamma_{-}
  \end{equation*}
  (counting the rigid solutions in $\mathscr{M}/\R$ asymptotic to $\gamma_{\pm}$) is a well-defined endomorphism $d:\mathit{CF}(\varphi_{t})\to \mathit{CF}(\varphi_{t})$ and satisfies $d^{2}=0$.
\end{proposition}
\begin{proof}
  The argument uses only \ref{apriori-1}, \ref{apriori-2}, and \ref{apriori-3}, as well as regularity of all solutions in $\mathscr{M}$, and is standard Floer theory \cite{floer-comm-math-phys-1989,Salamon1999}.
\end{proof}
The resulting chain complex, with its differential, is denoted by $\mathit{CF}(\varphi_{t},J)$; its homology is denoted by $\mathit{HF}(\varphi_{t},J)$.

\subsection{Floer's equation associated to a Hamiltonian connection}
\label{sec:floers-equat-assoc}

In the sequels \S\ref{sec:connections-on-a-cylinder} and \S\ref{sec:pair-pants-product} we require the general framework of \emph{Floer's equation associated to a Hamiltonian connection}, as in \cite[\S8]{mcduff-salamon-book-2012}, \cite[\S A]{alizadeh-atallah-cant-math-z-2025}, \cite[\S3.1]{cant-JFPTA-2026}, \cite[\S3.2]{brocic-cant-arXiv-2025}. The goals of the present section are to develop the parts specific to working in the symplectization $SM$ (where $M$ admits a hypertight Reeb flow) and then implement a Floer theory TQFT in the sense of \cite{schwarz-thesis-1995,Ritter2013}; see \S\ref{sec:floer-tqft}.

We continue in the context of \S\ref{sec:floer-cohomology} and fix a hypertight Reeb vector field $R$ on $M$ with associated radial coordinate $r:SM\to (0,\infty)$.

\subsubsection{Overview}
\label{sec:overview}

For each triple $(\mathfrak{H},J_{z},j)$ where:
\begin{itemize}
\item $\mathfrak{H}$ is a Hamiltonian connection on the bundle $\Sigma\times SM\to \Sigma$,
\item $(\Sigma,j)$ is a smooth Riemann surface,
\item $J_{z}\in \mathit{ACS}(R)$ is a family of $R$-admissible almost complex structures \S\ref{sec:class-reeb-admiss} on the symplectization $SM$, parametrized by $z\in \Sigma$,
\end{itemize}
one associates a PDE generalizing Floer's equation \eqref{eq:twisted-cylinder} as follows: first of all, since $\mathfrak{H}$ is an Ehresmann connection on $\Sigma \times SM\to \Sigma$ (\S\ref{sec:hamilt-conn-via}), there is a unique almost complex structure $J_{\mathfrak{H}}$ on $SM\times \Sigma$ such that:
\begin{itemize}
\item $J_{\mathfrak{H}}|_{T(\set{z}\times SM)}=J_{z}$,
\item $J_{\mathfrak{H}}$ preserves $\mathfrak{H}$,
\item the projection $\Sigma\times SM\to \Sigma$ is $(J_{\mathfrak{H}},j)$-holomorphic.
\end{itemize}
Then the aforementioned PDE is simply:
\begin{equation}\label{eq:general-floer}
  \left\{
    \begin{aligned}
      &u:\Sigma\to SM,\\
      &z\mapsto \bar{u}(z):=(z,u(z))\text{ is $(j,J_{\mathfrak{H}})$-holomorphic},\\
      &\mathit{FE}(u,\mathfrak{H})<\infty.
    \end{aligned}
  \right.
\end{equation}
The \emph{Floer energy} $\mathit{FE}(u,\mathfrak{H})$ is defined as follows.
\begin{definition}
  The \emph{Floer energy of $u$ relative $\mathfrak{H}$ of a domain $D\subset \Sigma$} is the integral of the two-form:
  \begin{equation}\label{eq:FE-energy-global}
    \mathit{FE}(u,\mathfrak{H},D):=\int_{D}\omega(\Pi_{\mathfrak{H}}\d\bar{u},\Pi_{\mathfrak{H}}\d\bar{u}),
  \end{equation}
  where $\Pi_{\mathfrak{H}}:T(\Sigma\times SM)\to TSM$ is the projection whose kernel is $\mathfrak{H}$. In the special case that $D=\Sigma$ we write $\mathit{FE}(u,\mathfrak{H},D)=\mathit{FE}(u,\mathfrak{H})$; in cases where the connection $\mathfrak{H}$ is obvious, we will sometimes write $\mathit{FE}(u)$.
\end{definition}
\begin{remark}
  In \S\ref{sec:moduli-space-floer} we already used the symbol $\mathit{FE}(u)$ for the Floer energy in the context of the $s$-independent equation (used to define the Floer differential). In that context, $\mathfrak{H}$ is the connection generated by $\mathfrak{a}=H_{t}\d t$.
\end{remark}
\begin{remark}\label{non-negativity-for-solutions}
  It holds that $\mathit{FE}(u,\mathfrak{H},D)\ge 0$ for all subdomains $D$, provided that $u$ solves \eqref{eq:general-floer} for the connection $\mathfrak{H}$. This is because the vertical complex structures $J_{z}$ are $\omega$-tame.
\end{remark}

\begin{remark}
  The idea that inhomogeneous perturbations of the $\bar\partial$-equation can be re-expressed as holomorphic sections of a fiber bundle appears already in the paper of Gromov \cite[\S1.4.C]{gromov-inventiones-1985}.
\end{remark}

\subsubsection{Hamiltonian connections via connection potentials}
\label{sec:hamilt-conn-via}

A Hamiltonian connection is a specific type of Ehresmann connection, defined in terms of a connection potential:
\begin{definition}\label{definition:conn-pot}
  A \emph{connection potential} for $\Sigma\times SM\to \Sigma$ is a smooth $1$-form $\mathfrak{a}$ on $\Sigma\times SM$ which vanishes on the vectors tangent to the vertical distribution $\set{z}\times SM$, $z\in \Sigma$. In local coordinates $s+it$ on $\Sigma$, we can write:
  \begin{equation}\label{eq:connection-potential}
    \mathfrak{a}=K_{s,t}\d s+H_{s,t}\d t
  \end{equation}
  where $K_{s,t},H_{s,t}$ are smooth functions on $SM$, dependent on $(s,t)$.
\end{definition}

\begin{definition}\label{definition:conn-from-potential}
  The \emph{Hamiltonian connection} $\mathfrak{H}$ \emph{associated to a connection potential} $\mathfrak{a}$ is defined to be the complement of the vertical distribution with respect to the two-form $\omega-\d \mathfrak{a}$. A connection is called Hamiltonian if it can be generated in this fashion.

  In local coordinates as in Definition \ref{definition:conn-pot}, it is spanned by vector fields:
  \begin{equation*}
    \partial_{s}+X_{K_{s,t}}\text{ and }\partial_{t}+X_{H_{s,t}}.
  \end{equation*}
  In particular, the parallel transport diffeomorphisms $\set{z}\times SM\to \set{z'}\times SM$ are Hamiltonian diffeomorphisms, for any smooth path joining $z$ to $z'$.
\end{definition}
\begin{remark}
  The connection potential $\mathfrak{a}$ is uniquely determined by $\mathfrak{H}$ up to addition of a one-form pulled back from the base (assuming $M$ is connected). Suitable normalization conditions on $H_{s,t}$ and $K_{s,t}$ fix this ambiguity.
\end{remark}

\begin{remark}
  From the local coordinate expressions from Definitions \ref{definition:conn-pot} and \ref{definition:conn-from-potential}, it follows that, if $u$ solves \eqref{eq:general-floer} then it locally solves:
  \begin{equation*}
    \bd_{s}u-X_{K_{s,t}}(u)+J_{s+it}(u)(\bd_{t}u-X_{H_{s,t}}(u))=0,
  \end{equation*}
  and the integrand of \eqref{eq:FE-energy-global} is locally given by:
  \begin{equation*}
    \omega(\Pi_{\mathfrak{H}}\d\bar{u},\Pi_{\mathfrak{H}}\d\bar{u})=\omega(\bd_{s}u-X_{K_{s,t}}(u),\bd_{t}u-X_{H_{s,t}}(u))\d s \wedge \d t,
  \end{equation*}
  where $\bar{u}(z)=(z,u(z))$.
\end{remark}

\subsubsection{Curvature of a Hamiltonian connection}
\label{sec:curv-hamilt-conn}

In local coordinates where $\mathfrak{a}=K_{s,t}\d s + H_{s,t}\d t$, we define the curvature two-form:\footnote{We explain the source of the name ``curvature'' for this object; see \cite[\S A.3]{cant-JFPTA-2026} for further discussion. Given any Ehresmann connection $\mathfrak{H}$, and any two (local) vector fields $v,w$ on $\Sigma$ one can define a curvature tensor:
  \[\mathbf{R}(v,w):=\Pi_{\mathfrak{H}}[v^\mathfrak{H},w^{\mathfrak{H}}]\]
  where the brackets denote the Lie bracket and $\Pi_{\mathfrak{H}} : T(\Sigma\times SM)\to T(SM)$ is the projection whose kernel is $\mathfrak{H}$. This is a ``tensorial'' object and can be considered as a two-form on $\Sigma$ with values in the space of vector fields of $SM$. Then $\omega(-,\mathbf{R}(v,w))=\d \mathfrak{R}(v,w)$. Thus our $\mathfrak{R}(v,w)$ is the simply Hamiltonian generator of the vector-field valued curvature tensor.}
\begin{equation*}
  \mathfrak{R}:=(\frac{\partial H_{s,t}}{\partial s}-\frac{\partial K_{s,t}}{\partial t}+\omega(X_{K_{s,t}},X_{H_{s,t}}))\d s \wedge \d t;
\end{equation*}
these local descriptions glue together to a two-form $\mathfrak{R}$ on $\Sigma\times SM$ that vanishes on vertical vectors \cite[\S8]{mcduff-salamon-book-2012}, \cite[\S A.2]{alizadeh-atallah-cant-math-z-2025}, \cite[\S A.3]{cant-JFPTA-2026}.

\begin{remark}\label{remark:normalization}
  For the local descriptions of $\mathfrak{R}$ to match exactly on overlaps, one should normalize the Hamiltonian functions $H_{s,t},K_{s,t}$ in some fashion; in this text the Hamiltonian functions will agree with contact Hamiltonian functions in the positive end \S\ref{sec:cont-hamilt-vector-fields}, and so we can normalize them so that $H_{s,t},K_{s,t}$ are one-homogeneous (with respect to $Z$) at infinity.
\end{remark}

Curvature will play an essential role in what follows. Indeed, we will show that moduli spaces associated with connections whose curvature is bounded from above satisfy the compactness properties required to implement a Hamiltonian Floer TQFT structure à la \cite{schwarz-thesis-1995,seidel_book,Ritter2013}; we return to this point in \S\ref{sec:floer-tqft}.

\subsubsection{Cylindrical ends}
\label{sec:cylindrical-ends}

\begin{definition}\label{definition:cylindrical-end-structure}
  A \emph{cylindrical end structure} on a smooth oriented surface $\Sigma$ is the data of:
  \begin{itemize}
  \item a compact oriented surface $\bar{\Sigma}$ (potentially with boundary),
  \item two collections of orientation preserving embeddings of disks:\footnote{In this context, $D(1)\subset \C$ is the unit disk, and not the disk of symplectic capacity $1$.} $$v_{\zeta}:D(1)\to \bar{\Sigma},\quad \zeta\in \Gamma_{\pm},$$ with disjoint images (taking values in the interior if $\bar{\Sigma}$ has boundary),
  \item and an orientation preserving diffeomorphism:
    \begin{equation*}
      \phi:(\bar{\Sigma}-\set{v_{\zeta}(0):\zeta\in \Gamma_{+}\cup \Gamma_{-}})\to \Sigma.
    \end{equation*}
  \end{itemize}
  We abbreviate this structure with the notation $\Gamma$, and say that $(\Sigma,\Gamma)$ is an oriented surface with a cylindrical end structure.
\end{definition}

\begin{definition}\label{definition:standard}
  The \emph{standard cylindrical end structure on the pair of pants surface}: $$\Sigma=\mathit{CP}^{1}-\set{0,1,\infty}$$ is the one with $\bar{\Sigma}=\mathit{CP}^{1}$, $\Gamma_{+}=\set{0,1}$ and $\Gamma_{-}=\set{\infty}$ and:
  \begin{equation*}
    v_{0}(z)=[z:3]\quad v_{1}(z)=[z+3:3]\quad v_{\infty}(z)=[3:z];
  \end{equation*}
  the 3 is chosen so that these disks have disjoint images.
  
  The same formulas give \emph{standard cylindrical end structures} on:
  \begin{itemize}
  \item $\R\times \R/\Z\simeq \mathit{CP}^{1}-\set{0,\infty}$ with $\Gamma_{+}=\set{0}$ and $\Gamma_{-}=\set{\infty}$,
  \item $\C=\mathit{CP}^{1}-\set{\infty}$ with $\Gamma_{+}=\emptyset$ and $\Gamma_{-}=\set{\infty}$;
  \end{itemize}
  in the first bullet, we use the biholomorphism:
  \begin{equation*}
    (s,t)\in \R\times \R/\Z\mapsto e^{-2\pi(s+it)}.
  \end{equation*}
  These are the only three Riemann surfaces with cylindrical end structures we will have occasion to use in this text. In our conventions, punctures $\zeta\in \Gamma_{+}$ are \emph{inputs} (parametrized on $[0,\infty)\times \R/\Z$ by $e^{-2\pi(s+it)}$, so the puncture lies ``on the right'' as $s\to +\infty$), while punctures $\zeta\in \Gamma_{-}$ are \emph{outputs} (parametrized on $(-\infty,0]\times \R/\Z$ by $e^{2\pi(s+it)}$, so the puncture lies ``on the left'' as $s\to -\infty$).
\end{definition}

\subsubsection{Reeb-admissible Hamiltonian connections}
\label{sec:reeb-admissible-hamilt}

In this section we define the class of Hamiltonian connections used in the sequel; the definitions are very similar to those introduced in \S\ref{sec:admiss-hamilt-vector-fields}.

\begin{definition}\label{definition:hc-on-sigma}
  Let $(\Sigma,\Gamma)$ be a smooth oriented surface with a cylindrical end structure $\Gamma$, and let $\phi=\phi_{\Gamma}$. Suppose the associated data of $\Gamma$ is denoted as in Definition \ref{definition:cylindrical-end-structure}. A Hamiltonian connection $\mathfrak{H}$ on $\Sigma\times SM\to \Sigma$ is said to be \emph{Reeb-admissible with radius $r_{0}$ and collar length $s_{0}\ge 0$} provided the following conditions hold.
  \begin{enumerate}
  \item\label{item:general-form} for any $v\in T\Sigma_{z}$ the horizontal lift $v\oplus X^{v}_{z}\in \mathfrak{H}$ satisfies:
    \begin{itemize}
    \item $X^{v}_{z}=c_{v}R$ for some $c_{v}\in \R$ on the region $r\le 1$,
    \item $X^{v}_{z}$ agrees with a contact Hamiltonian vector field on $\set{r\ge r_{0}}$;
    \end{itemize}
  \item\label{item:collar} on the collar $\phi\circ v_{\zeta}:D(1)^{\times}=D(1)\setminus\{0\}\to \Sigma$, $\zeta\in \Gamma_\pm$, with coordinates $s+it$ defined by $\phi\circ v_{\zeta}(e^{\mp 2\pi (s+it)})$, we require:
    \begin{itemize}
    \item $X^{\partial_{t}}_{s+it}\in \mathfrak{X}(R,r_{0})$ \S\ref{sec:admiss-hamilt-vector-fields} with $\int_{0}^{1}a(X^{\partial_{t}}_{s+it})\d t>0$ for $\abs{s}\ge s_{0}$,
    \item $X^{\partial_{s}}_{s+it}=0$, and 
    \item $\partial_{s}X^{\partial_{t}}_{s+it}=0$, for $\abs{s}\ge s_{0}$;
    \end{itemize}
  \item\label{item:non-positive} on the region $\set{r\ge r_{0}}$, the curvature $\mathfrak{R}$ \S\ref{sec:curv-hamilt-conn} is non-positive.
  \end{enumerate}
  We denote this class of Hamiltonian connections by $HC(\Sigma,\Gamma,R,r_{0},s_{0})$; this set is topologized using the $C^{\infty}_{\mathit{loc}}$ topology inherited from the space of all Ehresmann connections. The union of these spaces over $r_{0},s_{0}$ is denoted $\mathit{HC}(\Sigma,j,\Gamma,R)$, and is topologized as a direct limit.

  In particular, on puncture $\zeta\in \Gamma_{\pm}$, one has a loop: $$t\in \R/\Z\mapsto X^{\partial_{t}}_{s+it},$$ and therefore an element $\varphi_{\zeta,t}\in \mathit{HI}(R)$, which is independent of $s$ provided $s$ is chosen large enough. These Hamiltonian isotopies are called the \emph{asymptotic systems} of $\mathfrak{H}$;
\end{definition}

\begin{definition}
  A Hamiltonian connection $\mathfrak{H}\in \mathit{HC}(\Sigma,\Gamma,R)$ is said to be \emph{non-degenerate} provided that each of the asympyotic systems $\varphi_{\zeta,t}\in \mathit{HI}(R)$ are non-degenerate in the sense of Definition \ref{definition:non-degenerate-R-admissible}.
\end{definition}

\subsubsection{Conformal structures}
\label{sec:conformal-structures}

\begin{definition}
  Consider a cylindrical end structure $\Gamma$ on an oriented surface $\Sigma$ whose associated data is denoted as in Definition \ref{definition:cylindrical-end-structure}. A \emph{conformal structure} $j$ on $\Sigma$ is said to be \emph{compatible} with $\Gamma$ if $\phi^{*}j$ agrees with the conformal structure pushed forward by $v_{\zeta}$ on the image of $v_{\zeta}(D(e^{-s_{0}}))$, for some $s_{0}\ge 0$. The space of such compatible conformal structures is denoted $\mathit{CS}(\Sigma,\Gamma)$, and is topologized as a direct limit, as in \S\ref{sec:admiss-hamilt-isotopies}.
\end{definition}

\subsubsection{Almost complex structures for Reeb admissible connections}
\label{sec:almost-compl-struct}

In order to set-up the moduli space described in \S\ref{sec:overview}, it is necessary to pick almost complex structures; the following definition makes precise the almost complex structures we will use.

\begin{definition}
  The space $\mathit{ACS}(\Sigma,\Gamma,R)$ consists of those $$z\in \Sigma\mapsto J_{z}\in \mathit{ACS}(R)$$ such that, in each cylindrical end, it eventually holds that:
  \begin{equation*}
    J_{s+it}=J_{t}:=R_{\tau(t)}^{*}J;
  \end{equation*}
  for some function $\tau:\R/\Z\to \R$ and some fixed $J\in \mathit{ACS}(R)$. There is one such $J_{\zeta}$ and function $\tau_{\zeta}:\R/\Z\to \R$ for each puncture $\zeta\in \Gamma$, and these are considered as part of the data. Similarly to Definitions \ref{definition:hc-on-sigma} and \ref{definition:R-admissible-VF}, we topologize $\mathit{ACS}(\Sigma,j,\Gamma,R)$ as a direct limit.
\end{definition}

\subsubsection{Floer data revisited}
\label{sec:floer-data-revisited}

In Definition \ref{definition:floer-datum}, we defined $\mathit{FD}(R)$ to be those pairs $(\varphi_{t},J)$ where $\varphi_{t}\in \mathit{HI}(R)$, and $J\in \mathit{ACS}(R)$ which satisfied a regularity condition. In this section, we consider a different notion of Floer data, namely, the data needed to define operations in the Floer TQFT \S\ref{sec:floer-tqft}.

\begin{definition}\label{definition:space-of-floer-data}
  Let $(\Sigma,\Gamma)$ be a smooth oriented surface with a cylindrical end structure. The \emph{space of Floer data}
  $\mathit{FD}(\Sigma,\Gamma,R)$ consists of triples:
  \begin{enumerate}
  \item\label{FD1} $P$ a smooth manifold, potentially with boundary,
  \item\label{FD2} a smooth map $\mathfrak{H}:P\to \mathit{HC}(\Sigma,\Gamma,R)$
  \item\label{FDCS} a smooth map $j:P\to \mathit{CS}(\Sigma,\Gamma)$
  \item\label{FD3} a smooth map $J:P\to \mathit{ACS}(\Sigma,\Gamma,R)$
  \end{enumerate}
  such that the asymptotics $(\varphi_{\zeta,t},J_{\zeta},\tau_{\zeta})$ at $\zeta\in \Gamma$ are independent of the parameter space $P$. We require that:
  \begin{itemize}
  \item $X_{\zeta,t}=(\bar{a}-\tau_{\zeta}'(t))R$,
  \item $(\varphi_{\zeta,t},J_{\zeta})\in \mathit{FD}(R)$,
  \end{itemize}
  where $X_{\zeta,t}$ is the generator of the $\zeta$th asymptotic system of $\mathfrak{H}$, as in \S\ref{sec:reeb-admissible-hamilt}. Let us denote such choices by the symbol $\mathfrak{D}$.
  
  Finally, we require that the parametric moduli space of pairs $(p,u)$ solving:
  \begin{equation}\label{eq:general-parametric-moduli-space}
    \mathscr{M}(\mathfrak{D}):=\left\{
      \begin{aligned}
        &p\in P\\
        &
          \begin{aligned}[t]
            &\text{$u$ solves the PDE \eqref{eq:general-floer} in \S\ref{sec:overview}}\\
            &\hspace{.5cm}\text{for the data \ref{FD2}, \ref{FDCS}, and \ref{FD3}}\\
            &\hspace{.5cm}\text{at parameter $p\in P$, and the loops $t\mapsto u(s,t)$}\\
            &\hspace{.5cm}\text{are contractible in each cylindrical end}
          \end{aligned}
      \end{aligned}
    \right.
  \end{equation}
  is transversally cut out, and similarly for the version restricted to the boundary $p\in \partial P$ (we explain this phrase in \S\ref{sec:line-being-tranv} below).
\end{definition}

\begin{remark}
  We emphasize that $u\in \mathscr{M}(\mathfrak{D})$ is asymptotic to $1$-periodic orbits of the asymptotic systems $(\varphi_{\zeta,t},J_{\zeta})$ at the $\zeta$th puncture; this is because we require the asymptotic systems are non-degenerate, and the solutions of \eqref{eq:general-floer} to have finite Floer energy; see \cite{Salamon1999} for details.
\end{remark}

\subsubsection{The Floer TQFT}
\label{sec:floer-tqft}

Briefly, Floer data $\mathfrak{D}$ with parameter space:
\begin{enumerate}
\item $P=\mathit{pt}$ define chain maps on the Floer complexes,
\item $P=[0,1]$ prove the chain homotopy classes of these maps are independent under deformations of the data,
\item $P=[0,\infty)$ prove the (chain homotopy classes of the) maps are ``functorial'' with respect to ``breaking'' the data; as $p\in [0,\infty)$ approaches $\infty$, the data should break into a ``concatenation'' of data (see \S\ref{sec:conc-conn}); this is used, e.g., in \S\ref{sec:prelude-proof-lemma-flat-iso} to prove that pairs of continuation maps are chain homotopy inverses of each other.
\end{enumerate}
The ideas surrounding the Floer TQFT are well-known. In our case, due to the non-compactness of the target space, one has to take some care to establish the a priori $L^{\infty}$ bound; we return to this point in \S\ref{sec:priori-estimates}.

The idea of the Floer TQFT is put on rigourous footing in previous work, for instance: the Ph.D. thesis of Mattias Schwarz \cite{schwarz-thesis-1995}, the book of Seidel \cite{seidel_book}, and the work of Ritter \cite{Ritter2013}. These ideas are used in some of the papers of the second named author in \cite{alizadeh-atallah-cant-math-z-2025,cant-JFPTA-2026,brocic-cant-arXiv-2025}. We assume the reader is familiar with these ideas, and we will try not to belabour the point too much in the subsequent sections.

\subsubsection{Linearization and being transversally cut out}
\label{sec:line-being-tranv}

See \cite[\S2]{floer-comm-math-phys-1989}, \cite[\S2.2]{Salamon1999}, \cite[\S(8i)]{seidel_book}, \cite[\S4.2]{cant-thesis-2022}, \cite[\S4.1.2]{brocic-cant-JFPTA-2024} for linearization schemes.

Briefly, let $2n=\dim SM$, and fix a cylindrical metric on $\Sigma$ compatible with $\Gamma$. For a solution $(p,u)\in \mathscr{M}(\mathfrak{D})$ with asymptotic orbits $\gamma_{\zeta}\in \mathscr{O}(\varphi_{\zeta,t})$ at the ends $\zeta\in \Gamma_{\pm}$, one defines a ``coordinate chart'' containing $u$ to be a smooth family $\Phi_{z}:B(a)\to SM$ of Darboux balls (where $B(a)\subset \R^{2n}$ is the standard open ball of capacity $a$) such that $u(z)\in \Phi_{z}(B(a))$ for each $z\in \Sigma$. We also require that in each cylindrical end $\Phi_{s+it}$ is $s$-independent for $\abs{s}\ge s_{0}$ with $\Phi_{s+it}(0)=\gamma_{\zeta}(t)$. Since $u$ converges exponentially to $\gamma_{\zeta}$ in each end \cite[\S2.7]{Salamon1999}, $\xi_{0}:=\Phi^{-1}(u)$ lies in $W^{1,q}(\Sigma,B(a))$ for $q>2$. This presents a neighborhood of $u$ as an open subset of a linear space, namely, $W^{1,q}(\Sigma,B(a))$.
\begin{remark}
  In general there is an obstruction, $u^{*}c_{1}(TSM)$, to finding such a family of balls for a smooth map from a closed surface; however, in the case when $\Sigma$ is open (as is always the case in this text) there is no such obstruction and we can always find such travelling Darboux coordinates around any map $u$ appearing in one of the moduli spaces $\mathscr{M}(\mathfrak{D})$ under consideration.
\end{remark}

One can differentiate the non-linear problem:
\begin{equation*}
  \mathit{NL}:(p,u)\mapsto \d u+J_{p}(u)\circ \d u\circ j_{p}-A_{p}(u)\in \mathit{Hom}(T\Sigma,u^{*}TSM),
\end{equation*}
where $A_{p}(u)\in \mathit{Hom}(T\Sigma,u^{*}TSM)$ is given by: $$A_{p}(u)(v)=X^{v}_{p}(u)+J_{p}(u)X^{j_{p}v}_{p}(u)$$ for $v\in T\Sigma_{z}$ (with $v\oplus X^{v}_{p,z}\in \mathfrak{H}_{p}$ the horizontal lift as in Definition \ref{definition:hc-on-sigma}). In the coordinates furnished by $\Phi$, $\mathit{NL}$ takes the form:
\begin{equation*}
  \mathit{NL}_{\Phi}:P\times W^{1,q}(\Sigma,B(a))\to L^{q}(\Sigma,\mathit{Hom}(T\Sigma,\R^{2n})),
\end{equation*}
and is given by:
\begin{equation*}
  \mathit{NL}_{\Phi}(p,\xi)=\d\Phi(\xi)^{-1}\mathit{NL}(p,\Phi(\xi)),
\end{equation*}
where $\Phi(\xi)$ is shorthand for $z\mapsto \Phi_{z}(\xi(z))$, etc. With some thought, after inspection of \eqref{eq:general-floer}, one sees that for each $(p,\xi)\in P\times W^{1,q}(\Sigma,B(a))$, the section $\mathit{NL}_{\Phi}(p,\xi)$ is valued in the bundle $\mathit{Hom}^{0,1}(T\Sigma,\R^{2n})$ of antiholomorphic maps for $j_{p,z}$ and $J'_{p}(\xi):=\d\Phi(\xi)^{-1}J_{p}(\Phi(\xi))\d\Phi(\xi)$. This has the following consequence at a solution:
\begin{claim}
  If $(p,\xi_{0})\in P\times W^{1,q}(\Sigma,B(a))$ satisfies $\mathit{NL}_{\Phi}(p,\xi_{0})=0$, then $\d\mathit{NL}_{\Phi}|_{(p,\xi_{0})}$ takes values in $L^{q}(\mathit{Hom}^{0,1}(T\Sigma,\R^{2n}))$ for $j_{p}$ and $J'_{p}(\xi_{0})$.
\end{claim}
\begin{proof}
  Differentiating the identity $\mathit{NL}_{\Phi}(p,\xi)\circ j_{p}+J'_{p}(\xi)\circ \mathit{NL}_{\Phi}(p,\xi)=0$ at $(p,\xi_{0})$ and using $\mathit{NL}_{\Phi}(p,\xi_{0})=0$ eliminates the derivatives of $j_{p}$ and $J'_{p}$, yielding the desired result; compare \cite[\S3.1]{mcduff-salamon-book-2012} and \cite[\S4.2]{cant-thesis-2022}.
\end{proof}

Then, for each $(p,u)\in \mathscr{M}(\mathfrak{D})$ we define the linearized operator:
\begin{equation*}
  D_{p,u}:TP_{p}\oplus W^{1,q}(u^{*}TSM)\to L^{q}(\mathit{Hom}^{0,1}(T\Sigma,u^{*}TSM)),
\end{equation*}
by the formula:
\begin{equation*}
  D_{p,u}(\delta p, \delta u)=\d\Phi(\xi_{0})\circ \d \mathit{NL}_{\Phi}|_{(p,\xi_{0})}(\delta p,\d\Phi(\xi_{0})^{-1}(\delta u)),
\end{equation*}
where $\xi_{0}=\Phi^{-1}(u)$. As we assume $(p,u)$ is a solution, a standard argument \cite[\S4.4]{cant-thesis-2022} shows that $D_{p,u}$ is independent of the choice of $\Phi$.

The assumptions we have placed on Floer data\footnote{including contractibility of the ends and non-degeneracy of $\varphi_{\zeta,t}$, which together with the a priori bounds of \S\ref{sec:priori-estimates} imply exponential convergence to orbits $\gamma_{\zeta}\in \mathscr{O}(\varphi_{\zeta,t})$} ensure that the restriction of $D_{p,u}$ to only variations of $u$ is a specific type of Fredholm operator, namely a \emph{Cauchy--Riemann operator with non-degenerate asymptotics} \cite{floer-comm-math-phys-1989,SZ92}. Well-known formulae \cite[Theorem 3.3.11]{schwarz-thesis-1995}, \cite[Theorem 5.4]{WendlSFTLectures2020}, \cite[Theorem 6.2]{cant-thesis-2022} express the Fredholm index $\mathit{index}(D_{p,u})$ as:
\begin{equation*}
  \mathit{index}(D_{p,u})=\dim P + n\chi(\Sigma)+2c_{1}(u,\mathfrak{s})+\sum_{\Gamma_{+}}\mathit{CZ}(\gamma_{+},\mathfrak{s})-\sum_{\Gamma_{-}}\mathit{CZ}(\gamma_{-},\mathfrak{s}),
\end{equation*}
where $\chi(\Sigma)$ is the Euler characteristic of $\Sigma$, $\mathfrak{s}$ is a choice of non-vanishing section of $\gamma_{\zeta}^{*}\det_{\C}TSM$ along the asymptotic orbits, and $c_{1}(u,\mathfrak{s})$ is the signed count of zeros of a transverse section of $u^{*}\det_{\C}TSM$ agreeing with $\mathfrak{s}$ in the cylindrical ends; the definition of the Conley-Zehnder indices in terms of $\mathfrak{s}$ is well-known; see, e.g., \cite[\S2.2.4]{cant-JFPTA-2026}.

This leads us to the definition:
\begin{definition}
  The moduli space $\mathscr{M}(\mathfrak{D})$ is \emph{transversally cut out} if:
  \begin{equation*}
    \dim \ker D_{p,u}=\mathit{index}(D_{p,u})
  \end{equation*}
  for all $(p,u)\in \mathscr{M}(\mathfrak{D})$ (equivalently, $D_{p,u}$ is surjective). The version restricted to the boundary $p\in \partial P$ is transversally cut out if the same holds with $TP_{p}$ replaced by $T(\partial P)_{p}$ (and $\dim P$ by $\dim \partial P$).
\end{definition}
By the implicit function theorem \cite[\S3.1, Appendix A.3]{mcduff-salamon-book-2012}, \cite[\S(9k)]{seidel_book}, when both $\mathscr{M}(\mathfrak{D})$ and its boundary restriction are transversally cut out it holds that:
\begin{itemize}
\item $\mathscr{M}(\mathfrak{D})$ is a smooth manifold with boundary $\partial \mathscr{M}(\mathfrak{D})=\mathscr{M}(\mathfrak{D}|_{\partial P})$,
\item $\dim \mathscr{M}(\mathfrak{D})=\mathit{index}(D_{p,u})$ nearby $(p,u)$.
\end{itemize}

\subsubsection{Transversality is generic}
\label{sec:transv-gener}

In this final subsection of \S\ref{sec:floers-equat-assoc}, we record the following transversality is generic statement. For the purposes of this section, let us say that data $\mathfrak{D}_{0}$ is \emph{non-generic Floer data} if it satisfies everything in Definition \ref{definition:space-of-floer-data} except for the condition that $\mathscr{M}(D_{0})$ is cut transversally.

\begin{proposition}\label{proposition:transversality-is-generic}
  Let $\mathfrak{D}_{0}$ be non-generic Floer data defined with a parameter space $P$. Suppose that the restriction of $\mathfrak{D}_{0}$ to $\partial P$ is Floer data (that is to say, $\mathscr{M}(\mathfrak{D}_{0}|_{\partial P})$ is cut out transversally). Then there exists a $C^{\infty}$ small perturbation of $p\mapsto \mathfrak{H}_{p}$ (in the space of $R$-admissible Hamiltonian connections) that:
  \begin{itemize}
  \item is supported away from $p\in \partial P$,
  \item only changes the connections in the region $r\in [1,r_{0}]$,
  \item does not change the connection above points $z\in \Sigma$ which lie in the region $\abs{s}\ge s_{0}(p)$, in each cylindrical end,
  \end{itemize}
  and so that the perturbed data $\mathfrak{D}$ with the modified connection makes $\mathscr{M}(\mathfrak{D})$ cut transversally, for some number $r_{0}>1$, and some continuous function $s_{0}:P\to [0,\infty)$.

  Moreover, if transversality is achieved outside of some compact subset of the parameter space $P$, then one can pick the perturbation (and the function $s_{0}$) so that it is compactly supported in $P$.
\end{proposition}
\begin{proof}
  This is a standard ingredient in Floer theory:
  \begin{quote}
    {\itshape
      transversality is achieved by generic perturbation; if transversality is already attained on $\partial P$, then we do not need to perturb the data along $\partial P$.
    }
  \end{quote}
  the usual reference being \cite{floer-hofer-salamon-duke-1995}; see also \cite[Theorem 8.3.3]{mcduff-salamon-book-2012} and \cite[\S(9k)]{seidel_book}. Modulo a few details specific to Floer theory, the general scheme (including the parts about transversality already being achieved in some part of the parameter space) follows the lines of the Thom transversality theorem from smooth topology
  \cite[\S1.3.2(D)]{gromov1986partial}, \cite[\S2.3]{cieliebak-eliashberg-mishachev-book-2024}.

  The key geometric result one needs to establish is that every solution of the unperturbed space $\mathscr{M}(\mathfrak{D})$ passes through the region of $SM\times \Sigma$ where the perturbation is allowed to be non-zero. In our case, we adopt a somewhat brutal approach by allowing the perturbation to be supported in the region $\abs{s}\le s_{0}(p)$ which can grow large as $p$ wanders around the parameter space.

  The key observation is that, for any sequence of solutions $(p_{k},u_{k})$ with $p_{k}$ convergent, $u_{k}$ must map sufficiently deep circles in the cylindrical ends close to the union of orbits of the asymptotic systems (this is a sort of a priori estimate; see \S\ref{sec:priori-estimates} for further such estimates). These orbits all lie in $(1,r_{0})$ for some $r_{0}$, by our assumption. We can pick a continuous function $s_{0}:P\to [0,\infty)$ so that the complement of the cylindrical ends $\set{s}\ge s_{0}$ intersects the region $r\in (1,r_{0})$. Thus we achieve the desired property that each solution intersects the perturbation region. The rest of the argument follows the standard lines cited above.  
\end{proof}

\subsubsection{Concatenation of Floer data}
\label{sec:conc-conn}

An important operation in the Floer TQFT is that of \emph{concatenation of Floer data}, which we briefly recall here.

Let $\mathfrak{D}_{i}$ be a Floer data with parameter space $P_{i}$, $i=1,2$, and suppose that one of the output asymptotics of $\mathfrak{D}_{1}$ matches one of the input asymptotics of $\mathfrak{D}_{2}$. Then one can truncate sufficiently deep cylindrical ends at these matching asymptotics, and glue the resulting connections and almost complex structures (with an inserted neck of variable length $\ell$) to form non-generic Floer data $\mathfrak{D}_{2}\# \mathfrak{D}_{1}$ with parameter space $P_{2}\times [0,\infty)\times P_{1}$, where the $[0,\infty)$ coordinate records the neck length. For later use, we introduce the symbol $\mathfrak{D}_{2}\#_{\ell}\mathfrak{D}_{1}$ to denote the restriction of $\mathfrak{D}_{2}\# \mathfrak{D}_{1}$ to $P_{2}\times \set{\ell}\times P_{1}$.

The underlying smooth surface $\mathfrak{D}_{2}\# \mathfrak{D}_{1}$ can be chosen to be fixed, but the conformal structure $j$ depends on the neck length.

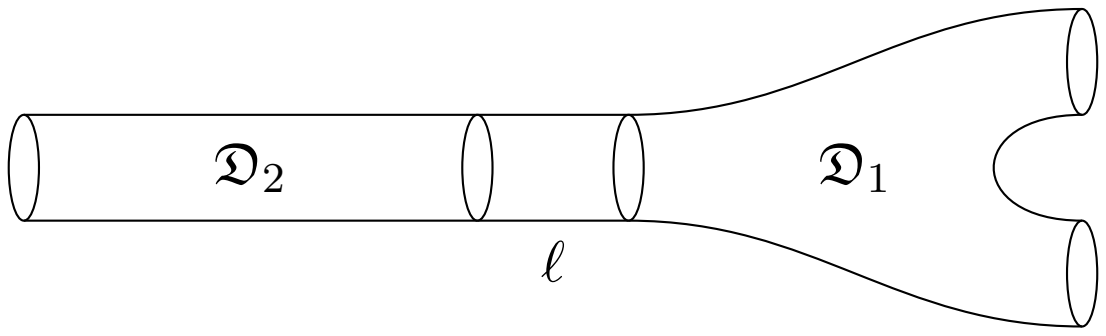
\begin{figure}[h]
  \begin{tikzpicture}[xscale=-1,yscale=.7]
    \begin{scope}
      \draw (0,1) coordinate(A) circle (0.1 and 0.5) (0,-1)coordinate(B) circle (0.1 and 0.5) (3,0) coordinate(C) circle (0.1 and 0.5);
      \path (A)+(0,.5) coordinate (Atop) +(0,-0.5)coordinate(Abot) (B)+(0,.5) coordinate (Btop) +(0,-.5) coordinate (Bbot) (C)+(0,.5) coordinate (Ctop) +(0,-.5) coordinate (Cbot);
      \draw (Atop)to[out=0,in=180](Ctop) (Cbot)to[out=180,in=0](Bbot) (Btop)to[out=0,in=0,looseness=2](Abot);
      \node at (1.5,0) {$\mathfrak{D}_{1}$};
    \end{scope}
    \begin{scope}[shift={(4,0)}] 
      \draw (3,0) circle (0.1 and 0.5);
      \draw (0,0.5)--+(3,0) (0,-0.5)--+(3,0);
      \node at (1.5,0) {$\mathfrak{D}_{2}$};
    \end{scope}
    \begin{scope}[shift={(1,0)}] 
      \draw (3,0) circle (0.1 and 0.5);
      \draw (2,0.5)--+(1,0) (2,-0.5)--node[below]{$\ell$}+(1,0);
    \end{scope}
  \end{tikzpicture}  
  \caption{A concatenation $\mathfrak{D}_{2}\# \mathfrak{D}_{1}$ of two Floer data.}
  \label{fig:concat}
\end{figure}

\begin{remark}
  This non-generic Floer data depends on the auxiliary choice of where to make the initial cuts (prior to gluing in the neck). For two such choices, there exists a shift $\delta\in \R$ such that the resulting Floer data are isomorphic, for $\ell$ large enough, via the map on parameter spaces:
  \begin{equation*}
    (p_{2},\ell,p_{1})\in P_{2}\times [\ell_{0},\infty)\times P_{1}\mapsto (p_{2},\ell+\delta,p_{1})\in P_{2}\times [\ell_{0}+\delta,\infty)\times P_{1}
  \end{equation*}
  which lifts to a map identifying the glued Riemann surfaces, Hamiltonian connections, and almost complex structures. Thus, in a certain sense, the ``germ at infinity'' of $\mathfrak{D}_{2}\# \mathfrak{D}_{1}$ is canonically associated to $\mathfrak{D}_{1},\mathfrak{D_{2}}$ and does not depend on the initial location of the cuts.
\end{remark}

The key gluing lemma required to do Floer theory relates transversality of $\mathscr{M}(\mathfrak{D}_{1})$ and $\mathscr{M}(\mathfrak{D}_{2})$ to transversality of $\mathscr{M}(\mathfrak{D}_{2}\# \mathfrak{D}_{1})$, perhaps after restriction to $\ell\in [\ell_{0},\infty)$ for sufficiently large $\ell_{0}$.

\begin{lemma}
  Suppose that $\mathfrak{D}_{i}\in \mathit{FD}(R)$, $i=1,2$, are such that $P_{i}$ are compact manifolds. Suppose moreover that $\mathfrak{D}_{2},\mathfrak{D}_{1}$ have a matching of asymptotics so that the truncation $\mathfrak{D}_{2}\# \mathfrak{D}_{1}$ can be defined as above.

  After restriction to $\ell\in [\ell_{0},\infty)$ for sufficiently large $\ell_{0}$, it holds that $$\mathfrak{D}_{2}\# \mathfrak{D}_{1}\in \mathit{FD}(R),$$ i.e., the moduli space $\mathscr{M}(\mathfrak{D}_{2}\# \mathfrak{D}_{1})$ is cut transversally.

  Moreover, for $\ell_{0}$ large enough, it holds that $\mathfrak{D}_{2}\#_{\ell}\mathfrak{D}_{1}\in \mathit{FD}(R)$ for each $\ell\ge \ell_{0}$, and there is a diffeomorphism:
  \begin{equation*}
    \mathscr{M}(\mathfrak{D}_{2}\# \mathfrak{D}_{1})\simeq (\mathscr{M}(\mathfrak{D}_{2})\times_{\mathscr{O}(\varphi_{t})} \mathscr{M}(\mathfrak{D}_{1}))\times [\ell_{0},\infty)
  \end{equation*}
  sending $\mathscr{M}(\mathfrak{D}_{2}\#_{\ell}\mathfrak{D}_{1})$ diffeomorphically onto $(\mathscr{M}(\mathfrak{D}_{2})\times_{\mathscr{O}(\varphi_{t})} \mathscr{M}(\mathfrak{D}_{1}))\times \set{\ell}$; here $\times_{\mathscr{O}(\varphi_{t})}$ denotes the fiber product over the matching pair of asymptotics.
\end{lemma}
\begin{proof}
  This follows from standard parametric Floer-theoretic gluing arguments (especially since the parameter spaces $P_{1},P_{2}$ are compact, and the a priori estimates of \S\ref{sec:priori-estimates}--\S\ref{sec:priori-estimates-breaking} provide uniform control on the moduli spaces); see, e.g., \cite{floer-comm-math-phys-1989,schwarz-thesis-1995,Salamon1999} and \cite[\S(8j), \S(9l)]{seidel_book}.
\end{proof}

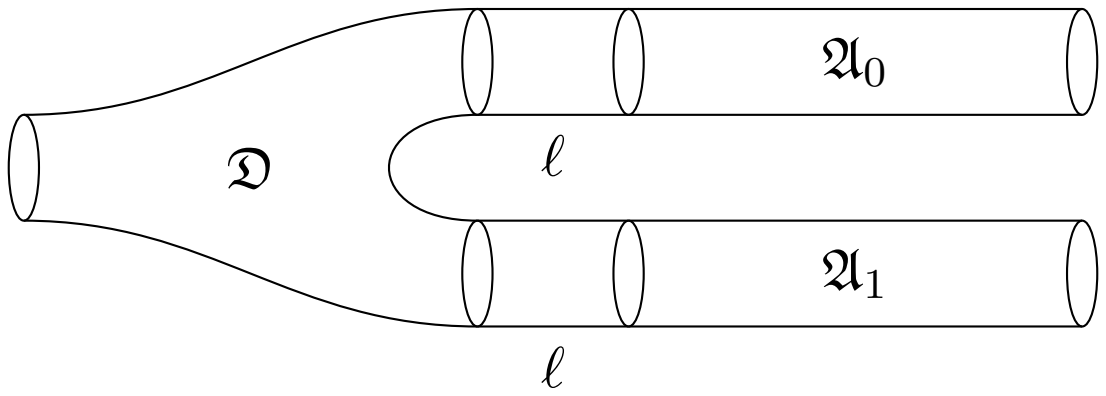
\begin{figure}[h]
  \begin{tikzpicture}[xscale=-1,yscale=.7]
    \begin{scope}
      \draw (0,1) coordinate(A) circle (0.1 and 0.5) (0,-1)coordinate(B) circle (0.1 and 0.5) (3,0) coordinate(C) circle (0.1 and 0.5);
      \path (A)+(0,.5) coordinate (Atop) +(0,-0.5)coordinate(Abot) (B)+(0,.5) coordinate (Btop) +(0,-.5) coordinate (Bbot) (C)+(0,.5) coordinate (Ctop) +(0,-.5) coordinate (Cbot);
      \draw (Atop)to[out=0,in=180](Ctop) (Cbot)to[out=180,in=0](Bbot) (Btop)to[out=0,in=0,looseness=2](Abot);
      \node at (1.5,0) {$\mathfrak{D}$};
    \end{scope}
    \begin{scope}[shift={(-4,1)}] 
      \draw (0,0) circle (0.1 and 0.5);
      \draw (0,0.5)--+(3,0) (0,-0.5)--+(3,0);
      \node at (1.5,0) {$\mathfrak{A}_{0}$};
    \end{scope}
    \begin{scope}[shift={(-4,-1)}] 
      \draw (0,0) circle (0.1 and 0.5);
      \draw (0,0.5)--+(3,0) (0,-0.5)--+(3,0);
      \node at (1.5,0) {$\mathfrak{A}_{1}$};
    \end{scope}
    \begin{scope}[shift={(-1,1)}] 
      \draw (0,0) circle (0.1 and 0.5);
      \draw (0,0.5)--+(1,0) (0,-0.5)--node[below]{$\ell$}+(1,0);
    \end{scope}
    \begin{scope}[shift={(-1,-1)}] 
      \draw (0,0) circle (0.1 and 0.5);
      \draw (0,0.5)--+(1,0) (0,-0.5)--node[below]{$\ell$}+(1,0);
    \end{scope}
  \end{tikzpicture}  
  \caption{A multiple concatenation of two Floer data.}
  \label{fig:concat-2}
\end{figure}

\begin{remark}\label{remark:multiple-neck-lengths}
  One can also do multiple concatenations, for instance, if the output asymptotics of $\mathfrak{A}_{0},\mathfrak{A}_{1}$ match two of the input asymptotics of $\mathfrak{D}$, then one can form a concatenation $(\mathfrak{D}\#_{\ell}\mathfrak{A}_{0})\#_{\ell}\mathfrak{A}_{1}$; see Figure \ref{fig:concat-2}.
\end{remark}

\subsection{The basic measurement}
\label{sec:cont-morph}
\label{sec:the-basic-measurement}

\subsubsection{First output of the TQFT}
\label{sec:first-output-of-the-TQFT}

Consider the set of Floer data $\mathit{FD}(R)$ as in \S\ref{sec:floer-cohomology} as the objects of a directed graph $\mathscr{F}$.

\begin{definition}
  The objects (vertices) of $\mathscr{F}$ are elements:
  \begin{itemize}
  \item $(\varphi_{t},J)\in \mathit{FD}(R)$;
  \end{itemize}
  and the arrows (directed edges) are:
  \begin{itemize}
  \item Floer data $\mathfrak{D}\in \mathit{FD}(\R\times \R/\Z,R)$ with $P=\mathit{pt}$;
  \end{itemize}
  see \ref{definition:space-of-floer-data}. Each arrow has input (source) and output (target) as the $s\to\pm\infty$ asymptotics of $\mathfrak{D}$.
\end{definition}

Every directed graph gives rise to a category (somewhat brutally), let $\mathit{Cat}(\mathscr{F})$ by the free category generated by the directed graph $\mathscr{F}$; see \cite[p.~48]{maclean-cat-working-math}.

The Floer TQFT approach suggests to simply count elements of the moduli space $\mathscr{M}_0(\mathfrak{D})$ via the formula:
\begin{equation}\label{eq:continuation-map}
  \mathit{CF}(\mathfrak{D})(\gamma_{+})=\sum_{\gamma_{-}} \#\mathscr{M}_{0}(\mathfrak{D},\gamma_{-},\gamma_{+})\gamma_{-}
\end{equation}
to produce a chain map between the Floer complexes that is commonly called the \emph{continuation map}.
\begin{remark}\label{remark:finite-sum}
  One might worry that the sum in \eqref{eq:continuation-map} is infinite. However, it follows from the a priori estimates of \ref{sec:priori-estimates} that all solutions in this sum \emph{remain in a compact subset of $SM$, and have a bounded gradient}, and therefore the Arzelà-Ascoli compactness theorem combined with the presumed non-degeneracy of the linearized operators for solutions in $\mathscr{M}_{0}(\mathfrak{D})$ implies $\mathscr{M}_{0}(\mathfrak{D})$ is a finite set.
\end{remark}
\begin{remark}\label{remark:no-more-complicated}
  Similar arguments to Remark \ref{remark:finite-sum} apply throughout this section: due to the a priori estimates of \S\ref{sec:priori-estimates} (and those of \S\ref{sec:priori-estimates-breaking} involving Floer data with $P=[0,\infty)$ which breaks according to \S\ref{sec:conc-conn}), the subsequent arguments are, for all intents and purposes, no more complicated than those of classical Floer theory \cite{floer-comm-math-phys-1989,schwarz-thesis-1995,Salamon1999}.
\end{remark}
  
By definition of ``free category'' this implies the existence of natural functor:
\begin{equation}
  \mathit{CF}:\mathit{Cat}(\mathscr{F})\to \mathit{Ch}(\mathbf{F}),
\end{equation}
which sends objects $(\varphi_{t},J)$ to the Floer complex $\mathit{CF}(\varphi_{t},J)$, defined in \S\ref{sec:defin-floer-compl}, and sends an arrow $\mathfrak{D}$ to the continuation map \eqref{eq:continuation-map}. Taking homology yields a functor $\mathit{HF}$ valued in $\mathit{Vect}(\mathbf{F})$.

The free category generated by a directed graph is quite a wild thing, however, we will be able to phrase our main results in terms of this structure.

\subsubsection{Homotopic arrows}
\label{sec:homotopic-arrows}

One Floer theoretic principle of the TQFT \S\ref{sec:floer-tqft} is useful to us:
\begin{proposition}\label{proposition:main-principle}
  If $\mathfrak{D}\in \mathit{FD}(\R\times \R/\Z,R)$ is Floer data with $P=[0,1]$, then the arrows $\mathfrak{D}_{0}$ and $\mathfrak{D}_{1}$ in $\mathscr{F}$ (associated to the restrictions of $\mathfrak{D}$ to the two boundary points) define chain homotopic maps.\hfill$\square$
\end{proposition}
As in Remark \ref{remark:no-more-complicated}, the proof is the same as the one in classical Floer theory \cite[Lemma 6.3]{SZ92}.

\begin{definition}\label{definition:homotopic-arrows}
  If two arrows $\mathfrak{D}_{0},\mathfrak{D}_{1}$ can be joined by a Floer data $\mathfrak{D}$ as in Proposition \ref{proposition:main-principle}, then we say they are \emph{homotopic arrows}.
\end{definition}

\subsubsection{The obvious (monotone) arrows}
\label{sec:obvious-arrows}

Suppose that $H_{0,t},H_{1,t}$ are the Hamiltonian generators of objects $(\varphi_{0,t},J_{0})$ and $(\varphi_{1,t},J_{1})$ in $\mathscr{F}$, and suppose that:
\begin{equation*}
  H_{0,t}(x)\le H_{1,t}(x)\text{ for all }x\text{ satisfying }r(x)\ge r_{0}.
\end{equation*}
Then the connection $\mathfrak{H}_{0}$ generated by:\footnote{Here $\beta$ is a standard cut-off function: non-decreasing, smooth, with $\beta'(s)$ supported in $(0,1)$, $\beta(0)=0$ and $\beta(1)=1$.}
\begin{equation*}
  \mathfrak{a}_{0}=\left[\beta(s)H_{0,t}+(1-\beta(s))H_{1,t}\right]\d t,
\end{equation*}
has non-positive curvature on the region $\set{r\ge r_{0}}$. A generic perturbation of this (for some choice of almost complex structure), as in Proposition \ref{proposition:transversality-is-generic}, defines valid arrows $\mathfrak{M}$ from $(\varphi_{0,t},J_{0})$ to $(\varphi_{1,t},J_{1})$. The continuation maps associated to such monotone arrows are well-studied, going back to at least the work of \cite{floer-hofer-math-z-1994}.

Slightly more generally, one can consider connections generated by:
\begin{equation*}
  \mathfrak{a}_{0}=H_{s,t}\d t
\end{equation*}
where $t\mapsto H_{s,t}$ generates an isotopy in $\mathit{HI}(R)$, for each $s$, and:
\begin{enumerate}
\item\label{item:obvious-arrow-1} $\partial_{s}H_{s,t}=0$ for $s\not\in I$, for some compact interval $I$,
\item\label{item:obvious-arrow-2} $\partial_{s}H_{s,t}(x)\le 0$ holds for $r(x)\ge r_{0}$, for some $r_{0}$.
\end{enumerate}
These connections also satisfy the curvature condition, and we also refer to the resulting arrows $\mathfrak{M}$ as \emph{monotone arrows}; such arrows play a role in \S\ref{sec:proof-lemma-unit-not-zero} and \S\ref{sec:proof-lemma-central-lemma}.

\subsubsection{The role of flat connections}
\label{sec:role-flat-conn}

Using Proposition \ref{proposition:main-principle}, we will prove:
\begin{lemma}\label{lemma:flat-iso}
  Suppose that $\mathfrak{D}$ is an arrow in $\mathscr{F}$ (i.e., is a Floer datum on the cylinder with $P=\mathit{pt}$), with input $(\varphi_{t},J)$ and output $(\varphi_{t}',J')$. If the connection $\mathfrak{H}$ has zero curvature \S\ref{sec:curv-hamilt-conn} outside of the region $\set{r\le r_{0}}$, for some $r_{0}$, then $\mathfrak{D}$'s continuation map: $$\mathit{HF}(\mathfrak{D}):\mathit{HF}(\varphi_{t},J)\to \mathit{HF}(\varphi_{t}',J')$$ is an isomorphism.
\end{lemma}
The argument is not dissimilar from \cite[\S3.2.2, Remark 3.6]{cant-JFPTA-2026}; we give the proof in \S\ref{sec:proof-lemma-flat-iso}. This suggests a definition and lemma (see \S\ref{sec:proof-lemma-conjugated-flat-arrow} for the proof):
\begin{definition}
  An arrow $\mathfrak{D}$ of $\mathscr{F}$ is \emph{flat} provided the curvature of $\mathfrak{H}$ vanishes outside $\set{r\le r_{0}}$ for some $r_{0}$ (as in Lemma \ref{lemma:flat-iso}).
\end{definition}
\begin{lemma}\label{lemma:conjugated-flat-arrow}
  If $(\varphi_{t},J)$ and $(\varphi_{t}',J')$ have ideal restrictions $\phi_{t}=\mathit{IR}(\varphi_{t})$ and $\phi_{t}'=\mathit{IR}(\varphi_{t}')$ such that:
  \begin{equation*}
    \phi_{t}'=g_{t}^{-1}\phi_{t}g_{0}
  \end{equation*}
  for some \emph{contractible loop} $g_{t}\in \mathit{Cont}_0(M,\xi)$, then there exists a flat arrow joining $(\varphi_{t},J)$ to $(\varphi_{t}',J')$.
\end{lemma}

\subsubsection{The second output of the TQFT: the unit element}
\label{sec:unit-element}

Let us declare an object $(\varphi_{t},J)$ in $\mathscr{F}$ to be \emph{strongly unital} provided that the Hamiltonian generator $H_{t}$ of $\varphi_{t}$ is bounded from below.

In the strongly unital case, the affine cut-off $\mathfrak{a}=\beta(-s)H_{t}\d t$ on $\R\times \R/\Z$, where $\beta$ is a standard cut-off function as in \S\ref{sec:obvious-arrows}, extends smoothly to the compactification $\C$ (where $s\to\infty$ corresponds to $0\in \C$), and the resulting pair $(\mathfrak{H},J)$ defines ``non-generic Floer data;'' thus Proposition \ref{proposition:transversality-is-generic} implies compactly supported perturbations can be used to construct chains in the Floer chain complexes. The key point is:
\begin{lemma}
  If the Hamiltonian generator of $\varphi_{t}$ is bounded from below, then the curvature of the connection $\mathfrak{H}$ is non-positive on $\set{r\ge r_{0}}$ (and bounded from above everywhere), and so part \ref{item:non-positive} of Definition \ref{definition:hc-on-sigma} holds (the other parts \ref{item:general-form} and \ref{item:collar} are clear in the present context).
\end{lemma}
\begin{proof}
  This is a standard computation, using the same energy estimates as those in \cite{schwarz,frauenfelderschlenk}.
\end{proof}
Let $\mathfrak{D}$ denote a generic perturbation of $(\mathfrak{H},J)$, as in Proposition \ref{proposition:transversality-is-generic}. Define:
\begin{equation*}
  \mathscr{M}_0(\mathfrak{D};\gamma)=\set{u\in \mathscr{M}_0(\mathfrak{D}):\lim_{s\to -\infty}u(e^{-2\pi(s+it)})=\gamma(t)};
\end{equation*}
this consists only of the rigid solutions in $\mathscr{M}(\mathfrak{D})$ with output asymptotic orbit equal to $\gamma$. By counting the solutions $\mathscr{M}_{0}(\mathfrak{D};\gamma)$, one obtains a chain:
\begin{equation*}
  1_{\mathfrak{D}}:=\sum\limits_{\gamma\in\mathscr{O}(\varphi_t)} \#(\mathscr{M}_0(\mathfrak{D};\gamma))\gamma.
\end{equation*}
\begin{remark}
  As in Remark \ref{remark:finite-sum}, \ref{remark:no-more-complicated}, the a priori estimates of \S \ref{sec:priori-estimates} imply there is a compact set in $SM$ so that any solution $u\in\mathcal{M}(\mathfrak{D},\gamma)$ remains in this compact set, and that the norm of derivative of $u$ is uniformly bounded from above. This provides the necessary compactness result to conclude $1_{\mathfrak{D}}$ is a finite sum.
\end{remark}

Importantly, in our setting, it holds that:
\begin{lemma}\label{lemma:unit-not-zero}
  The cycle $1_{\mathfrak{D}}$ is not an exact cycle.
\end{lemma}
The proof uses the hypertight Reeb flow, and is given in \S\ref{sec:proof-lemma-unit-not-zero}. 

\subsubsection{Weakly unital objects}
\label{sec:weakly-unital-objects}

We say $(\varphi_{t},J)$ is \emph{weakly unital} provided there is a morphism $(\varphi_{t},J)\to (\varphi_{t}',J')$ in $\mathit{Cat}(\mathscr{F})$ where $(\varphi_{t}',J')$ is strongly unital, and the associated map hits the unit element.

By Lemma \ref{lemma:flat-iso} strongly unital objects are automatically weakly unital.

\subsubsection{The basic measurement}
\label{sec:basic-measurement}

The basic measurement used in the sequel \S\ref{sec:constr-spectr-select} to construct spectral selectors is the following; for objects of $\mathscr{F}$ we define:

\begin{itemize}
\item $\mathbf{B}(\varphi_{t},J)=1$ if $(\varphi_{t},J)$ is weakly unital, and 
\item $\mathbf{B}(\varphi_{t},J)=0$ otherwise.
\end{itemize}

\subsubsection{Properties of the basic measurement}
\label{sec:prop-basic-invariant}

The following properties are evident from the definition and the above Lemmas \ref{lemma:flat-iso} and \ref{lemma:conjugated-flat-arrow}:
\begin{enumerate}[label=(B\arabic*),series=basic]
\item (invariance) if $\mathit{IR}(\varphi_{t})=g_{t}^{-1}\mathit{IR}(\varphi_{t}')g_{0}$ for a contractible loop $t\mapsto g_{t}$ in $\mathit{Cont}_{0}(M,\xi)$ then $\mathbf{B}(\varphi_{t},J)=\mathbf{B}(\varphi_{t}',J')$.
\end{enumerate}
\begin{remark}
  Thus $\mathbf{B}$ descends to a measurement on $\mathit{CI}(Y)$, and even to a conjugation invariant measurement on the universal cover of $\mathit{Cont}_{0}(Y)$, as $\mathbf{B}(\phi_{t}):=\mathbf{B}(\varphi_{t},J)$ for any object $(\varphi_{t},J)$ with $\mathit{IR}(\varphi_{t})=\phi_{t};$
  for this reason, we henceforth write $\mathbf{B}(\phi_{t})$; see Remark \ref{remark:achievements}.
\end{remark}

The next more-or-less obvious property of the basic invariant is that:
\begin{enumerate}[resume*=basic]
\item\label{item:basic-non-triviality} (non-triviality) if $\phi_{t}$ is a non-negative isotopy, then $\mathbf{B}(\phi_{t})=1$;
\end{enumerate}
this is because $\phi_{t}$ is the ideal restriction of Floer data $(\varphi_{t},J)$ which is strongly unital (and therefore weakly unital). Relatedly:
\begin{enumerate}[resume*=basic]
\item\label{item:basic-vanishing} (vanishing) if $\phi_{t}=R_{-\epsilon t}$ for any $\epsilon>0$, then $\mathbf{B}(\phi_{t})=0$;
\end{enumerate}
this is because $\phi_{t}$ is the ideal restriction of Hamiltonian system generated by $H_{t}=-\epsilon r$, which has no contractible orbits at all, and so is not weakly unital (the Floer cohomology cannot possibly hit any unit element). Here we are using Lemma \ref{lemma:unit-not-zero}.

There are two less trivial properties of $\mathbf{B}$, which are nonetheless well understood at this stage by \cite{UljarevicZhang2022,cant-hedicke-kilgore-arXiv-2023,djordjević2025quantitativecontacthamiltoniandynamics,cant-JFPTA-2026,cant-kilgore-zhang-arXiv-2026}.
As these properties are not so obvious from what has been said so far in the present text, we state them formally, and prove them in \S\S\ref{sec:proof-lemma-B-mono} and \ref{sec:proof-lemma-B-continuity}.
\begin{lemma}\label{lemma:B-mono}
  The measurement $\mathbf{B}$ satisfies:
  \begin{enumerate}[resume*=basic]
  \item\label{item:basic-monotonicity} (monotonicity) if $\phi_{t}\preceq \phi_{t}'$ then $\mathbf{B}(\phi_{t})\le \mathbf{B}(\phi_{t}')$;
  \end{enumerate}  
\end{lemma}
\begin{lemma}\label{lemma:B-continuity}
  The measurement $\mathbf{B}$ satisfies:
  \begin{enumerate}[resume*=basic]
  \item\label{item:basic-continuity} (continuity) $\mathbf{B}(\phi_{t})$ is continuous with the $C^{\infty}$ topology on $\mathit{CI}(M)$;
  \end{enumerate}
  in particular, along any path in $\overline{\mathit{CI}}(M)$, the only times $\mathbf{B}$ can jump discontinuously is when the path crosses the contractible discriminant; see \S\ref{sec:cont-isot-discr}.
\end{lemma}

\subsubsection{Third output of the TQFT}
\label{sec:third-output-tqft}

The third output of the TQFT we will require is the \emph{pair-of-pants product}; using this operation, we will prove the following in \S\ref{sec:pair-pants-product}:
\begin{lemma}\label{lemma:product-axiom}
  If $(\varphi_{t},J),(\varphi'_{t},J')$ and $(\varphi_{t}'',J'')$ are three objects of $\mathscr{F}$, with $\varphi_{t}''=\varphi_{t}'\varphi_{t}$, and $(\varphi_{t},J)$ and $(\varphi_{t}',J')$ are weakly unital, then $(\varphi_{t}'',J'')$ is also weakly unital. In particular:
  \begin{enumerate}[resume*=basic]
  \item\label{item:basic-product} (product) $\mathbf{B}(\phi_{t})\mathbf{B}(\phi_{t}')\le \mathbf{B}(\phi_{t}\phi_{t}')$ whenever $\phi_{t},\phi_{t}',\phi_{t}\phi_{t}'\in \mathit{CI}(M)$.
  \end{enumerate}  
\end{lemma}

\subsection{Construction of spectral selectors}
\label{sec:constr-spectr-select}

In this section, let us denote the hypertight Reeb flow $R$ used in the construction by the symbol $R_{0}$, and free the symbol $R$ to denote some other (potentially non-hypertight) Reeb flow. The goal is to prove that:
\begin{equation*}
  c_{R}(\phi_{t}):=\inf\set{s:\mathbf{B}(\phi_{t}^{-1}R_{st})=1}
\end{equation*}
satisfies Theorem \ref{theorem:main-engine}.

\subsubsection{Proof of universal spectrality}
\label{sec:proof-spectrality}

Let $(\phi_t)$ be any contact isotopy. First, by Property \ref{item:basic-monotonicity} and Property \ref{item:basic-vanishing} we get that $c:=c_R(\phi_t)\in\R\cup\{+\infty\}$ (where $\inf\emptyset=+\infty)$. By Property \ref{item:basic-non-triviality} we deduce that $c\in\R$.

Let $\kappa$ denote the class of the contractible looops, and let: $$\mathit{Spec}^{\mathit{univ}}_{R}(\phi_{t})=\mathit{Spec}_{R}(\phi_{t},\kappa)$$ denote the universal spectrum, as in Definition \ref{definition:spectrum}.

Let us assume, in search of a contradiction, that $c\notin\spec^{univ}_R(\phi_t)$. Since $M$ is compact, a direct argument shows that $\spec_R^{\mathit{univ}}(\phi_t)$ is closed. Thus, there exists $\varepsilon>0$ such that $[c-\varepsilon,c+\varepsilon]\cap \spec^{univ}_R(\phi_t)=\emptyset$. Therefore the path 
\[[0,1]\ni s\mapsto \phi_t^{-1}R_{c-s\varepsilon}\]
stays inside $CI(M)$. But this leads to contradiction, since by applying \ref{item:basic-continuity} we would deduce that $c=c_R(\phi_t)\leq c-\varepsilon$. 

\subsubsection{Proof of sub-additivity}
\label{sec:proof-subadditivity}
Let $(\phi_t)$ and $(\psi_t)$ be any two contact isotopies. By nowhere density of the spectrum, for any $\varepsilon>0$, one can find $u,v\in\R$ such that $c_R(\phi_t)<u<c_R(\phi_t)+\varepsilon$ and $c_R(\psi_t)<v<c_R(\psi_t)+\varepsilon$ such that $v\notin\spec^{univ}_R(\psi_t)$ and $u+v\notin \spec_R^{univ}(\phi_t\psi_t)$. Since $u>c_R(\phi_t)$ and $v>c_R(\psi_t)$, by \ref{item:basic-monotonicity} we deduce that $\mathbf{B}(\phi_t^{-1}R_{ut})=\mathbf{B}(\psi_t^{-1}R_{vt})=1$. Moreover, because $v\notin\spec_R(\psi_t,\kappa)$, the path $s\mapsto \psi_{st}\psi_t^{-1}R_{vt}\psi_{st}^{-1}$ stays in $CI(M)$, and by \ref{item:basic-continuity} we deduce that $\mathbf{B}(R_{vt}\psi_t^{-1})=1$. Now, applying \ref{item:basic-product} we deduce that $\mathbf{B}(\phi_t^{-1}R_{(u+v)t}\psi_t^{-1})=1$ since
\[1=\mathbf{B}(\phi_t^{-1}R_{ut})\mathbf{B}(R_{vt}\psi_t^{-1})\leq \mathbf{B}(\phi_t^{-1}R_{ut}R_{vt}\psi_t^{-1}).\]
As $(u+v)\notin \spec_R^{\mathit{univ}}(\phi_t\psi_t)$, the path 
\[[0,1]\ni s\mapsto \psi_{st}^{-1}\phi_t^{-1}R_{(u+v)t}\psi_t^{-1}\psi_{st}\]
stays inside $CI(M)$. Thus, applying \ref{item:basic-continuity} again, we deduce that 
\[\mathbf{B}(\phi_t^{-1}R_{(u+v)t}\psi_t^{-1})=\mathbf{B}(\psi_t^{-1}\phi_t^{-1}R_{(u+v)t})=1.\]
Hence, letting $\varepsilon$ goes to $0$ yields the desired conclusion.

\subsubsection{Proof of monotonicity}
\label{sec:proof-monotonicity}

This is a straightforward consequence of \ref{item:basic-monotonicity}.

\subsubsection{Proof of normalization}
\label{sec:proof-normalization}

It is clear from \ref{item:basic-non-triviality} that:
\begin{equation*}
  \mathbf{B}(R_{\epsilon t})=1\text{ for all }\epsilon>0.
\end{equation*}
Thus, in order to prove part \ref{item:normalization} of Theorem \ref{theorem:main-engine}, it is necessary and sufficient to prove that $\mathbf{B}(R_{-\epsilon t})=0$ for all $\epsilon>0$; this was obvious when $R=R_{0}$, since then we could directly use the Hamiltonian $H=-\epsilon r$ without contractible orbits --- this was how we established \ref{item:basic-vanishing}. In general, we use \ref{item:basic-monotonicity}, as it holds that $R_{-\epsilon t}\preceq R_{0,-\delta t}$ for some $\delta>0$ small enough.

\subsection{Connections on a cylinder}
\label{sec:connections-on-a-cylinder}

\subsubsection{Prelude to the proof of Lemma \ref{lemma:flat-iso}}
\label{sec:prelude-proof-lemma-flat-iso}

The proof of Lemma \ref{lemma:flat-iso} occupies the next few pages; modulo the details about the behaviour in positive end of $SM$, it is a standard Floer theoretic argument, and is exceedingly similar to the argument that the composition of a continuation map in one direction with the continuation map in the reverse direction is chain homotopic to the identity map. See \cite[\S3.2.2, Lemma 3.5 and Remark 3.6]{cant-JFPTA-2026} and \cite[\S A.6]{cant-JFPTA-2026} (cf.\ \cite[\S A.2.4]{alizadeh-atallah-cant-math-z-2025}, \cite[\S8.1--8.2]{mcduff-salamon-book-2012}, and the classical continuation-isomorphism arguments in \cite[Theorem 4]{floer-comm-math-phys-1989}, \cite[\S6]{SZ92}, \cite[Theorem 5.2]{HoferSalamon1995}, \cite[\S5.2, \S5.4]{schwarz-thesis-1995}, \cite[\S3.4]{Salamon1999}, \cite[\S(8j)]{seidel_book}, \cite[Theorem 12.1.3]{mcduff-salamon-book-2012}, \cite[Ch.~9, \S6.2--6.3]{abouzaid-monograph-2015}).

Let $\mathfrak{K}$ be a flat connection on $SM$ over the cylinder $\Sigma=\R\times \R/\Z$ generated by $\mathfrak{b}=K_{s,t}\d s+H_{s,t}\d t$ where $H_{s,t},K_{s,t}$ are contact Hamiltonian functions \S\ref{sec:cont-hamilt-vector-fields}. Assume that $\mathfrak{K}$ is the ideal restriction\footnote{Technically we have not yet defined the ``ideal restriction of a connection;'' the idea is simple: we simply restrict $\mathfrak{H}$ to the set $\Sigma\times \set{r\ge r_{0}}$ for sufficiently large $r_{0}$, and then extend the restriction to all of $SM$ by requiring equivariance with respect to the Liouville flow; two connections in $\mathit{HC}(\Sigma,R)$ have the same ideal restriction if the agree on $\Sigma\times \set{r\ge r_{0}}$ for some $r_{0}$.} of a connection $\mathfrak{H}\in \mathit{HC}(\Sigma,R)$ (Definition \ref{definition:hc-on-sigma}); this constrains the connection potential $\mathfrak{b}$ in that it requires $\partial_{s}H_{s,t}=0$ and $K_{s,t}=0$ outside of a compact set. Moreover, the curvature requirement \ref{item:non-positive} on $\mathfrak{H}$ is automatically satisfied by our assumption that $\mathfrak{K}$ is flat.

\paragraph*{Digression on pulling back connections}

In fact, for any proper smooth map $f:\R\to \R$, one can consider the pullback $f^{*}\mathfrak{H}$ of $\mathfrak{H}$ under the map:
\begin{equation*}
  f:(s,t,x)\in \Sigma\times SM \mapsto (f(s),t,x)\in \Sigma\times SM.
\end{equation*}
This pullback operation is the main tool used in the construction of the moduli spaces used to prove Lemma \ref{lemma:flat-iso}; we digress for a moment and discuss why this operation remains in the class $\mathit{HC}(\Sigma,R)$.

First of all, the inverse image $f^{*}\mathfrak{H}=\d f^{-1}(\mathfrak{H})$ is again an Ehresmann distribution on $\Sigma\times SM\to \Sigma$. It is clear from Definition \ref{definition:conn-from-potential} that $f^{*}\mathfrak{H}$ is generated by the connection potential $f^{*}\mathfrak{a}$, so Definition \ref{definition:hc-on-sigma} \ref{item:general-form} holds.

Properness of $f$ ensures that $f^{*}\mathfrak{H}$ has the correct asymptotic form so as to satisfy requirement \ref{item:collar} for belonging in $\mathit{HC}(\Sigma,R)$, since the asymptotic form of $\mathfrak{a}$ is invariant under pullback by functions only of $s$. It could happen that $f(-\infty)=+\infty$, etc, in which case the $-\infty$ asymptotic of $f^{*}\mathfrak{H}$ is actually the $+\infty$ asymptotic of $\mathfrak{H}$. 

Finally, the curvature requirement \ref{item:non-positive} for $f^{*}\mathfrak{H}$ is automatically satisfied because $f^{*}\mathfrak{K}$ is flat; this is because the curvature tensor of $f^{*}\mathfrak{K}$ is the pullback of the curvature tensor of $\mathfrak{K}$, which vanishes identically, by hypothesis.

\begin{remark}
  If $\mathfrak{K}$ were not flat, but instead merely was non-positive $\mathfrak{R}\le 0$, then $f^{*}\mathfrak{R}$ switches to \emph{non-negative} at places where $\d f$ reverses orientation, and therefore no longer remains in the space $\mathit{HC}(\Sigma,R)$.
\end{remark}

\paragraph*{Digression on pulling back almost complex structures}

Since $\d f$ acts identically on the vertical subspaces $T(\set{z}\times SM)$, where $f(s,t,x)=(f(s),t,x)$, one can pullback the vertical almost complex structure via: $$(f^{*}J)_{z}=J_{f(z)}$$ to obtain a pulled back vertical almost complex structure on $\Sigma \times SM\to \Sigma$, which we agree to denote by $f^{*}J$.

\subsubsection{The proof of Lemma \ref{lemma:flat-iso}}
\label{sec:proof-lemma-flat-iso}

Let $f_{0}(s)$ be a smooth function which agrees with $\abs{s}$ outside of a compact interval, and for $p\in \R$ let:
\begin{equation*}
  f_{p}(s)=f_{0}(s)+p.
\end{equation*}
This gives a family of smooth proper functions.

Recall that the statement of Lemma \ref{lemma:flat-iso} reserves the symbol $\mathfrak{D}$ for a particular arrow in $\mathscr{F}$ (namely, one whose connection $\mathfrak{H}$ has a flat ideal restriction). Let us consider an auxiliary Floer datum $\mathfrak{B}\in \mathit{FD}(\Sigma,R)$ with parameter space $P=\R$ such that:
\begin{equation}\label{eq:parametric-data-for-flat-iso}
  \begin{aligned}
    \mathfrak{H}_{p}&=\text{$C^{\infty}$ small perturbation of $f_{p}^{*}\mathfrak{H}$},\\
    J_{p}&=f_{p}^{*}J,
  \end{aligned}
\end{equation}
where $(\mathfrak{H},J)$ are the data appearing in the original data $\mathfrak{D}$. Due to the discussion in the previous digression, $\mathfrak{B}$ is valid non-generic Floer data \S\ref{sec:transv-gener}, in that the connections $\mathfrak{H}_{p}$ and almost complex structures $J_{p}$ satisfy the necessary axioms (Definition \ref{definition:space-of-floer-data}), except $\mathscr{M}(\mathfrak{B})$ might not be cut transversally. However, a sufficiently generic choice of $C^{\infty}$ small perturbation term will render this transverse; see \S\ref{sec:transv-gener}.

Let us analyze the non-compact ends of $\mathscr{M}_{1}(\mathfrak{B})$ (the $1$-dimensional component) in relation to the map $\mathscr{M}_{1}(\mathfrak{B})\to P=\R$. Each non-compact end of a one-manifold can be ``probed'' by a sequence $(p_{k},u_{k})$ which remains in the non-compact end without convergent subsequence. There are three possibilities for such a sequence:
\begin{enumerate}
\item\label{item:mfB1} a sequence of points $(p_{k},u_{k})$ fails to converge\footnote{when we say ``fails to converge'' we really mean that there is no convergent subsequence (and so should be understood as a failure of compactness).} since $p_{k}\to+\infty$,
\item\label{item:mfB2} a sequence of points $(p_{k},u_{k})$ fails to converge since $p_{k}\to-\infty$,
\item\label{item:mfB3} a sequence of points $(p_{k},u_{k})$ fails to converge even though $p_{k}$ remains bounded.
\end{enumerate}
In case \ref{item:mfB1}, because $p_{k}\to+\infty$, it holds that $f_{p}$ diverges to $+\infty$ \emph{uniformly}. Since $\mathfrak{H}$ is $s$-independent on $s\ge s_{0}$ (generated by $\mathfrak{a}=H_{+,t}\d t$) and similarly $J_{z}=J_{+,t}$ is $s$-independent, it follows that, in case \ref{item:mfB1}, $u_{k}$ will eventually solve the standard Floer differential equation:
\begin{equation*}
  \partial_{s}u+J_{+,t}(u)(\partial_{t}u-X_{+,t}(u))=0
\end{equation*}
where $X_{+,t}$ is the generator of $H_{+,t}$. Because $(p_{k},u_{k})\in \mathscr{M}_{1}(\mathfrak{B})$, it holds from the index formula in \S\ref{sec:line-being-tranv} that the index of $u_{k}$ considered as a solution of Floer's differential equation \S\ref{sec:moduli-space-floer} is zero. To make a long story short, for $p_{0}$ large enough, it holds that:
\begin{equation*}
  \mathscr{M}_{1}(\mathfrak{B})|_{\set{p>p_{0}}}=\mathscr{M}_{0}(H_{+,t},J_{+,t})\times (p_{0},\infty),
\end{equation*}
i.e., the $u$ component of the equation stabilizes and the moduli space appears as a cylinder over $\mathscr{M}_{0}(H_{+,t},J_{+,t})$. For this to hold, we require the final clause in Proposition \ref{proposition:transversality-is-generic}; since the moduli space $\mathscr{M}(\mathfrak{B})$ is already cut transversally when $p>p_{0}$ (since the equation agrees with Floer's differential equation) we do not need the perturbation term in \eqref{eq:parametric-data-for-flat-iso}.

Due to the free $\R$-action on the non-stationary solutions, and the supposed transversality of the moduli space of solutions to \eqref{eq:floers-equation}, the only solutions in $\mathscr{M}_{0}(H_{+,t},J_{+,t})$ are the stationary solutions. Thus if one counts the points in $\mathscr{M}_{1}(\mathfrak{B})$ in the fiber over a sufficiently positive value $p>p_{0}$ as defining an endomorphism of $\mathit{CF}(H_{+,t},J_{+,t})$ one obtains the identity map.

The non-compact ends of type \ref{item:mfB2} are a bit more complicated to consider, as there the solutions do not stabilize, but rather ``break'' into a configuration $u_{-}\in \mathscr{M}(f_{-}^{*}\mathfrak{D})$ and $u_{+}\in \mathscr{M}(f_{+}^{*}\mathfrak{D})$, where $f_{-}(s)=-s$ and $f_{+}(s)=s$.

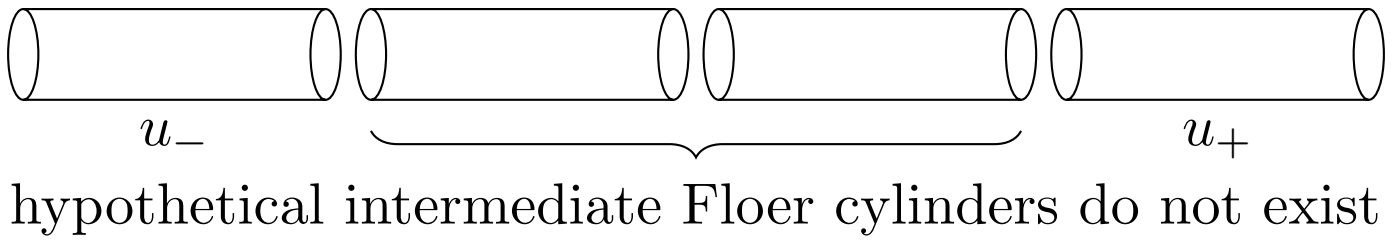
\begin{figure}[h]
  \centering
  \begin{tikzpicture}
    \begin{scope}
      \draw[yscale=.3] (0,0) circle (.1 and 1) (2,0) circle (.1 and 1) (0,1)--+(2,0) (0,-1)--+(2,0);
      \node at (1,-.3) [below] {$u_{-}$};
    \end{scope}
    \begin{scope}[shift={(2.3,0)}]
      \draw[yscale=.3] (0,0) circle (.1 and 1) (2,0) circle (.1 and 1) (0,1)--+(2,0) (0,-1)node(X){}--+(2,0);
    \end{scope}
    \begin{scope}[shift={(4.6,0)}]
      \draw[yscale=.3] (0,0) circle (.1 and 1) (2,0) circle (.1 and 1) (0,1)--+(2,0) (0,-1)--+(2,0)node(Y){};
    \end{scope}

    \draw[decorate, decoration={brace, mirror, amplitude=5pt, raise=2pt}]
    (X.south) -- (Y.south) node[midway, below=8pt] {hypothetical intermediate Floer cylinders do not exist};
    \begin{scope}[shift={(6.9,0)}]
      \draw[yscale=.3] (0,0) circle (.1 and 1) (2,0) circle (.1 and 1) (0,1)--+(2,0) (0,-1)--+(2,0);
      \node at (1,-.3) [below] {$u_{+}$};
    \end{scope}
  \end{tikzpicture}
  \caption{Floer theoretic breaking as $p_{k}\to-\infty$; the hypothetical intermediate non-stationary pieces of the limit (and, unshown, hypothetical Floer cylinders at either end) do not exist due to index reasons and the transversality hypotheses on $\mathscr{M}(H_{-,t},J_{-,t})$ and $\mathscr{M}(H_{+,t},J_{+,t})$.}
  \label{fig:broken}
\end{figure}

Indeed, $f_{p}^{*}\mathfrak{D}$ can be considered as a concatenation of the two Floer data $f_{-}^{*}\mathfrak{D}$ and $f_{+}^{*}\mathfrak{D}$ if $p$ is sufficiently negative; to be clear, if $(p_{k},u_{k})\in \mathscr{M}(\mathfrak{B})$, and $p_{k}\to -\infty$, then:
\begin{equation*}
  u_{-,k}(s,t)=u_{k}(s+p_{k},t)\text{ and }u_{+,k}(s,t)=u_{k}(s-p_{k},t)
\end{equation*}
solve the equations for $f_{-}^{*}\mathfrak{D}$ and $f_{+}^{*}\mathfrak{D}=\mathfrak{D}$ on large compact subsets, which exhaust the entire domain $\R\times \R/\Z$ as $k\to\infty$. Since $f_{p}^{*}\mathfrak{K}$ is flat outside $\set{r\le r_{0}}$ and the two transition regions of $(f_{p}^{*}\mathfrak{H},f_{p}^{*}J)$ (where the data is $s$-dependent) have uniformly bounded length (and the perturbation term stabilizes to the concatenated perturbations on $f_{-}^{*}\mathfrak{D}$ and $f_{+}^{*}\mathfrak{D}$), the a priori energy, gradient, and $L^{\infty}$ estimates of \S\ref{sec:priori-estimates} hold uniformly for $p\le -p_{0}$. By standard Floer theoretic compactness results, these shifted sequences $u_{\pm,k}$ converge (after passing to a subsequence) to the aforementioned limits $u_{-},u_{+}$. The original sequence $u_{k}$ converges, in the Gromov--Floer sense, to a configuration of many solutions (see Figure \ref{fig:broken}) containing $u_{-},u_{+}$ as components, with possibly Floer differential cylinders as additional components.

However, due to the fact $(p_{k},u_{k})\in\mathscr{M}_{1}(\mathfrak{B})$ (index is only $1$) one can preclude the existence of these additional components by index reasons.

\begin{remark}\label{remark:recursive-perturbations}
  In this argument, we require that the perturbation term in \eqref{eq:parametric-data-for-flat-iso} is expressed as a concatenation of perturbation data for $f_{-}^{*}\mathfrak{D}$ and $f_{+}^{*}\mathfrak{D}$ (although the latter perturbation can be taken to be zero, since we assume $\mathfrak{D}$ is regular). It is important that $f_{-}^{*}\mathfrak{D}$ is perturbed so that $\mathscr{M}(f_{-}^{*}\mathfrak{D})$ is cut transversally. In this sense, the perturbations are constructed ``recursively'' in a manner similar to \cite[\S(9i), Lemma 9.5]{seidel_book}.
\end{remark}

The other part of the argument in the case $p_{k}\to -\infty$ is a gluing argument; any such configuration $(u_{-},u_{+})$ (with matching output asymptotic of $u_{+}$ and input asymptotic of $u_{-}$) \emph{does} actually appear as a limit of a non-compact end of $\mathscr{M}_{1}(\mathfrak{B})$; we refer the reader to \cite[\S3.3, Lemma 3.11]{Salamon1999}, \cite[\S4.4, Proposition 5.4.4]{schwarz-thesis-1995} for details of this gluing step. In summary, one proves that the count of non-compact ends of $\mathscr{M}_{1}(\mathfrak{B})$, as $p\to-\infty$, considered as an endomorphism of $\mathit{CF}(H_{+,t},J_{+,t})$, corresponds to the \emph{composition} of the continuation maps for $f_{-}^{*}\mathfrak{D}$ and $f_{+}^{*}\mathfrak{D}=\mathfrak{D}$.

The non-compact ends of type \ref{item:mfB3} are breakings which appear above a finite parameter value $p\in P$, where a sequence of solutions in $\mathscr{M}_{1}(\mathfrak{B})$ breaks into one in $\mathscr{M}_{0}(\mathfrak{B})$ with a Floer differential cylinder at either end. These are well understood to correspond to ``chain homotopy terms'' relating the counts extracted from the $p\to\infty$ and $p\to-\infty$ limits; see \cite[Lemma 6.3]{SZ92}, \cite[\S5.2, Corollary 5.2.7]{schwarz-thesis-1995}.

In this fashion, one proves:
\begin{equation*}
  \begin{aligned}
    &\id-\mathit{CF}(f_{-}^{*}\mathfrak{D})\circ \mathit{CF}(\mathfrak{D})\\
    &\hspace{1.5cm}=\d (\text{chain homotopy term})+(\text{chain homotopy term})\d,
  \end{aligned}
\end{equation*}
where the chain homotopy term counts the (rigid) solutions in $\mathscr{M}_{0}(\mathfrak{B})$ (which occur at isolated parameter values $p$). Note that this count is finite: for $\abs{p}>p_{0}$ there are no solutions in $\mathscr{M}_{0}(\mathfrak{B})$ by the same index and transversality arguments as in cases \ref{item:mfB1} and \ref{item:mfB2}.

This proves that the composition of the continuation maps associated to the arrows $\mathfrak{D}=f_{+}^{*}\mathfrak{D}$ and $f_{-}^{*}\mathfrak{D}$ is chain homotopic to the identity map $\id:\mathit{CF}(H_{+,t},J_{+,t})\to \mathit{CF}(H_{+,t},J_{+,t})$.

The same argument with $f_{0}$ replaced by $-f_{0}$ proves the composition in the opposite order is chain homotopic to $\id:\mathit{CF}(H_{-,t},J_{-,t})\to \mathit{CF}(H_{-,t},J_{-,t})$, and the proof is complete.\hfill$\square$

\subsubsection{Proof of Lemma \ref{lemma:conjugated-flat-arrow}}
\label{sec:proof-lemma-conjugated-flat-arrow}

Let $\phi_{t}:=\mathit{IR}(\varphi_{t})$ and $\phi_{t}':=\mathit{IR}(\varphi_{t}')$. Lift $\phi_{t}$ and $\phi_{t}'$ to contact Hamiltonian isotopies on $SM$ via Lemma \ref{lemma:1-1-correspondence}, and let $H_{+,t}^{\mathit{IR}}$ and $H_{-,t}^{\mathit{IR}}$ be their normalized ($1$-homogeneous, Remark \ref{remark:normalization}) Hamiltonian generators.

First of all, recall that the ideal restrictions are assumed to satisfy:
\begin{equation*}
  \phi_{t}'=g_{t}^{-1}\phi_{t}g_{0}
\end{equation*}
for some contractible loop $g_{t}\in \mathit{Cont}(Y,\xi)$, based at the point $g_{0}\in \mathit{Cont}(Y,\xi)$. Under this hypothesis, gauge transformation tricks (see Remark \ref{remark:gauge-transformation-tricks} below) produce a flat Hamiltonian connection $\mathfrak{K}$ on $(\R\times \R/\Z)\times SM$, generated by a normalized connection potential $\mathfrak{b}=K_{s,t}\d s+H_{s,t}\d t$, such that $K_{s,t},H_{s,t}$ are contact Hamiltonian functions \S\ref{sec:cont-hamilt-vector-fields} and:
\begin{equation*}
  \mathfrak{b}=H_{+,t}^{\mathit{IR}}\d t\quad\text{for }s\ge s_{0},\qquad
  \mathfrak{b}=H_{-,t}^{\mathit{IR}}\d t\quad\text{for }s\le -s_{0},
\end{equation*}
for some $s_{0}>0$.

Once one constructs this $\mathfrak{K}$, one can find a connection $\mathfrak{H}\in \mathit{HC}(\R\times \R/\Z,R)$ whose ideal restriction is $\mathfrak{K}$ and whose input asymptotics are $\varphi_{t},\varphi_{t}'$ (because the only ``non-contractible'' hypothesis we put on $\mathfrak{H}$ was the curvature condition on the ideal restriction, and $\mathfrak{K}$ solves this problem for us). One can similarly appeal to contractibility to conclude $(z\mapsto J_{z})\in \mathit{ACS}(\R\times \R/\Z,R)$ interpolating between $J$ and $J'$. By a generic perturbation one can ensure that $(\mathfrak{H},z\mapsto J_{z})$ defines a valid arrow in $\mathscr{F}$.\hfill$\square$

\begin{remark}[Summary of the construction of $\mathfrak{K}$]\label{remark:gauge-transformation-tricks}
  There are many ways to construct this $\mathfrak{K}$, and we refer the reader to \cite{schwarz-thesis-1995,schwarz} for likely the earliest work in this direction (see also \cite{seidel-GAFA-1997} and \cite[\S8.1--\S8.2]{mcduff-salamon-book-2012} for the Hamiltonian fibration and gauge transformation viewpoint).
  
  The trick in \cite[\S A]{cant-JFPTA-2026} and \cite[\S A]{alizadeh-atallah-cant-math-z-2025} is that of a \emph{Hamiltonian gauge transformation}. If $g_{s,t}\in \mathit{Ham}(SM)$, $(s,t)\in \R\times \R/\Z$, is generated by contact Hamiltonians, then the map:
  \begin{equation*}
    g(s,t,x)=(s,t,g_{s,t}(x))
  \end{equation*}
  is a fiber-preserving diffeomorphism of $\Sigma\times SM$. Under this diffeomorphism, one can pull back any Hamiltonian connection $\mathfrak{H}$ to a new connection $g^{*}\mathfrak{H}$, and the result remains a Hamiltonian connection.

  The monodromy of $g^{*}\mathfrak{H}$ along a circle $\set{s}\times \R/\Z$ starting at $(s,0)$ equals:
  \begin{equation}\label{eq:crucial-gauge-transformation}
    g_{s,t}^{-1}\phi_{t}g_{s,0}
  \end{equation}
  where $\phi_{t}$ is the monodromy of $\mathfrak{H}$ around this same circle.

  The monodromy isotopies of $\mathfrak{H}$ in the cylindrical ends determine the asymptotics, e.g., if $\mathfrak{H}$ is generated by $\mathfrak{a}=H_{t}\d t$, then differentiating the monodromy of $\mathfrak{H}$ along circles determines $X_{t}$ (and also $H_{t}$ provided we use the normalization of Remark \ref{remark:normalization}).
\end{remark}
\begin{remark}\label{remark:achievements}
  The formula $g_{t}^{-1}\phi_{t}g_{0}$ appearing in \eqref{eq:crucial-gauge-transformation} achieves two things:
  \begin{itemize}
  \item if $\phi_{t}$ and $\psi_{t}$ satisfy $\psi_{t}=g_{t}^{-1}\phi_{t}$ for a contractible loop \emph{based at $\id$} in $\mathit{Cont}_{}(M,\xi)$ then there is a flat connection joining $\phi_{t}$ to $\psi_{t}$ (by taking $g_{s,t}$ to satisfy $g_{0,t}=\id$, $g_{s,t}=g_{t}$ for $s$ large enough, and $g_{s,0}=\id$),
  \item if $\phi_{t}$ and $\psi_{t}$ satisfy $\psi_{t}=g^{-1}\phi_{t}g$ for a fixed $g\in \mathit{Cont}_{0}(M,\xi)$, then there is a flat connection joining $\phi_{t}$ to $\psi_{t}$ (by taking $g_{s,t}$ to satisfy $g_{s,t}=g_{s}$ where $g_{0}=\id$ and $g_{s}=g$ for $s\ge 1$).
  \end{itemize}
  It is an easy lemma to see that, if $\psi_{t}=b_{t}^{-1}\phi_{t}b_{t}$, then:
  \begin{equation*}
    \psi_{\sigma,t}=b_{\sigma+(1-\sigma)t}^{-1}\phi_{t}b_{\sigma+(1-\sigma)t}
  \end{equation*}
  is a deformation with fixed endpoints between $\psi_{t}$ and $b^{-1}\phi_{t}b$, and hence by the first item there is a flat connection joining $b^{-1}\phi_{t}b$ and $\psi_{t}$. By the second item, there is a flat connection between $\phi_{t}$ and $b^{-1}\phi_{t}b$. Thus we conclude (by transitivity of existence of flat connections between two systems) a flat connection between the flat connections with monodromies $\phi_{t}$ and $b_{t}\phi_{t}b_{t}^{-1}$.
\end{remark}

\subsubsection{PSS moduli space and the unit element}
\label{sec:pss-moduli-space}

See \cite{PSS96}, \cite[\S4]{frauenfelderschlenk}, \cite[\S3.4.1, \S4.1]{cant-JFPTA-2026}, \cite[\S3.3]{cant-kilgore-zhang-arXiv-2026}. The ideas are well-explored and so we will try to be brief.

Let $(\varphi_{t},J)\in \mathit{FD}(R)$ be a strongly unital object \S\ref{sec:unit-element}, so that its Hamiltonian generator $H_{t}$ is bounded from below. Fix a cut-off function $\beta$ as in \S\ref{sec:obvious-arrows}. In the cylindrical end coordinates $(s,t)\mapsto e^{-2\pi(s+it)}$ on $\C$, the connection potential
\begin{equation*}
  \mathfrak{a}_{0}:=\beta(-s)H_{t}\d t
\end{equation*}
vanishes identically for $s\ge 0$ (i.e., on a neighborhood of $0\in \C$), and hence extends smoothly across $0\in \C$. Since $H_{t}$ is bounded from below and normalized to be $1$-homogeneous on $\set{r\ge r_{0}}$ (Remark \ref{remark:normalization}), it is necessarily non-negative on $\set{r\ge r_{0}}$, so the curvature $\mathfrak{R}=-\beta'(-s)H_{t}\,\d s\wedge\d t$ is non-positive on $\set{r\ge r_{0}}$. Let $\mathfrak{H}_{0}$ be the connection generated by $\mathfrak{a}_{0}$.

Extending the canonical twist $J_{t}$ of $J$ to $(z\mapsto J_{z})\in \mathit{ACS}(\C,R)$ and applying Proposition \ref{proposition:transversality-is-generic} (with $P=\mathit{pt}$) produces regular Floer data $\mathfrak{D}\in \mathit{FD}(\C,R)$; the connection of $\mathfrak{D}$ is a small perturbation $\mathfrak{H}$ of $\mathfrak{H}_{0}$, and the $\mathit{ACS}(R)$ part of $\mathfrak{D}$ is $z\mapsto J_{z}$.

The a priori estimates of \S\ref{sec:priori-estimates} (energy, gradient, minimum, and maximum principles) apply to $\mathscr{M}(\mathfrak{D})$.

Compactness up to breaking of Floer differential cylinders at the negative (output) end $s\to -\infty$ ensures that the $0$-dimensional component $\mathscr{M}_{0}(\mathfrak{D};\gamma)$ is finite for each $\gamma\in \mathscr{O}(\varphi_{t})$ (so the chain $1_{\mathfrak{D}}$ is well-defined), and ensures that the non-compact ends of the $1$-dimensional component $\mathscr{M}_{1}(\mathfrak{D};\gamma)$ correspond to breakings into pairs in $(\mathscr{M}_{1}(\gamma',\gamma)/\R)\times \mathscr{M}_{0}(\mathfrak{D};\gamma')$ (with matching input and output asymptotics); more standard gluing shows that $1_{\mathfrak{D}}$ is a cycle.

Given two regular perturbations $\mathfrak{D}_{0},\mathfrak{D}_{1}\in \mathit{FD}(\C,R)$ for the same strongly unital data $(\varphi_{t},J)$, linearly interpolating their connection potentials preserves non-positive curvature in the positive end (since the perturbations vanish when $r$ is large enough). Applying Proposition \ref{proposition:transversality-is-generic} with $P=[0,1]$ yields a $1$-parametric moduli space whose $1$-dimensional component gives a chain homotopy $1_{\mathfrak{D}_{1}}-1_{\mathfrak{D}_{0}}=\d K$, so the homology class $1=[1_{\mathfrak{D}}]\in \mathit{HF}(\varphi_{t},J)$ is independent of the choice of perturbation $\mathfrak{D}$.

If $\mathfrak{D}'$ is an arrow in $\mathscr{F}$ between two strongly unital objects $(\varphi_{t},J)\to (\varphi_{t}',J')$, standard Floer theory gluing (as in \S\ref{sec:proof-lemma-flat-iso} and \cite[\S2.2.8, Lemma 2.5]{cant-JFPTA-2026}) identifies the image of $1$ under the continuation map associated to $\mathfrak{D}'$ with the homology class of the cycle defined by counting solutions in the moduli space associated to the concatenated connection $\mathfrak{D}'\#_{\ell}\mathfrak{D}$ on $\C$ (for sufficiently large neck length $\ell$); see \S\ref{sec:conc-conn} and Remark \ref{remark:recursive-perturbations}.

Whenever this concatenated connection can be deformed within the space $\mathit{HC}(\C,R)$ to the standard PSS connection for $(\varphi_{t}',J')$, the same parametric moduli space argument with $P=[0,1]$ implies the continuation map sends $1$ to $1$; we will appeal to this fact in \S\ref{sec:proof-lemma-unit-not-zero}.

\subsubsection{Proof of Lemma \ref{lemma:unit-not-zero}}
\label{sec:proof-lemma-unit-not-zero}

\begin{figure}[h]
  \centering
  \begin{tikzpicture}
    \draw (0,1)node[left]{slope $-a<0$}--(1,0)node[below]{$1$}--(2,0)node[below]{$3$}--(3,2)node[right]{slope $b>0$};
  \end{tikzpicture}
  \caption{The graph of $\mu_{a,b}:(0,\infty)\to \R$.}
  \label{fig:graph-mu}
\end{figure}
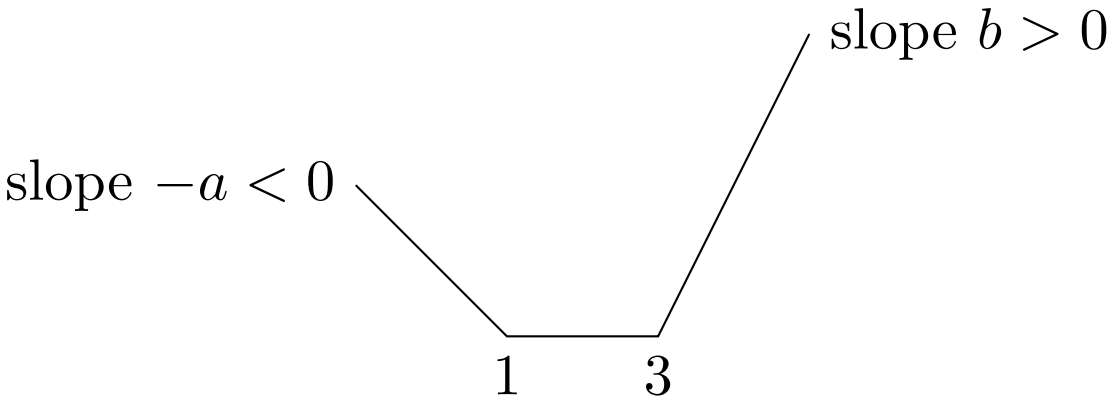

In this section we prove that $[1_{\mathfrak{D}}]$ is not zero. Consider $\mu_{a,b}(r)$ where $r$ is the radial coordinate corresponding to the hypertight Reeb flow, and $\mu_{a,b}$ is described by the graph in Figure \ref{fig:graph-mu} depending on parameters $a,b>0$.

This piecewise affine function of $r$ is not smooth, and therefore $\mu_{a,b}(r)$ is not a valid $R$-admissible Hamiltonian system.

Let $\kappa(r)$ be a smooth non-negative bump function supported in $(0,1)$ and with $\int_{\R} \kappa(r)=1$, and let:
\begin{equation}\label{eq:standard-form}
  H_{a,b}=\kappa\ast \mu_{a,b}(r)+W+F_{t}
\end{equation}
where $\ast$ denotes the usual convolution (smoothing):
\begin{equation*}
  \kappa\ast \mu(r)=\int_{\R} \kappa(r')\mu(r-r')\d r',
\end{equation*}
where $F_{t}$ is a $C^{\infty}$ small non-negative perturbation term, and $W$ is a \emph{standard well} in the region $r\in (2,3)$.

\paragraph*{Digression on standard wells}

We refer the reader to \cite{brocic-cant-arXiv-2025} for further discussion. For the purposes of this document, a radial well $W$ in a symplectic manifold $U$, e.g., $U=\set{r\in (2,3)}$, requires the data of two things:
\begin{itemize}
\item an embedding of a darboux ball $B(2c)\to U$,
\item a choice of slope $\epsilon<1$.
\end{itemize}
In the coordinates $(x_{1},y_{1},\dots,x_{n},y_{n})$ induced by the darboux ball, one can consider the radial function:
\begin{equation*}
  \rho=\sum \pi(x_{i}^{2}+y_{i}^{2}).
\end{equation*}
Considers the piecewise affine function $f_{\epsilon}(\rho)=\epsilon (\rho-c)$ for $\rho < c$ and $f(\rho)=0$ for $\rho \ge c$.

We define $W=\kappa_{c}\ast f_{\epsilon}(\rho)$, using the convolution function $\kappa_{c}(\rho)=c^{-1}\kappa(\rho/c)$, so that $W$ is supported in $B(2c)$, and so that $W$ is affine function of $\rho$ with slope $\epsilon$ on the inner ball $B(c)$. We assume that the perturbation $F_{t}$ vanishes on the image of $B(c)$, so $H_{a,b}=W$ holds there.

\paragraph*{A representative of the unit contain the minimum}

By our construction of $H_{a,b}$, there is a distinguished generator $\gamma_{0}(t)$ of $\mathit{CF}(H_{a,b})$ corresponding to the minimum at the basin of the well $W$.

\begin{claim}\label{claim:one-rep}
  For some choice of PSS data $\mathfrak{D}$  as in \S\ref{sec:pss-moduli-space}, it holds that:
  \begin{equation*}
    1_{\mathfrak{D}}=\gamma_{0}+(\text{terms not containing $\gamma_{0}$}).
  \end{equation*}
\end{claim}
\begin{proof}[Proof of Claim \ref{claim:one-rep}]
  One picks $\mathfrak{D}$ to be a perturbation of the connection generated by $H_{a,b}$ where the pertubation term $F_{t}$ is chosen very small. It is well known that there is a constant PSS solution taking values in the ball $B(c)$, for the standard connection arising from linear interpolation. This constant solution is also well-known to be cut transversally.

  Thus, the only way the lemma could fail is if there were \emph{another} PSS solution which spends some time outside of $B(c)$ (where the perturbations are turned on) and then enters $B(c)$ and converges asymptotically to $\gamma_{0}$. However, this cannot happen for energy reasons, as we now explain.

  First, observe that $H_{a,b}-\min W-\min \mu_{a,b}\ge 0$. Thus, if one defines a connection by linearly interpolating between $H_{a,b}-\min W-\min \mu_{a,b}$ on the output end and $0$ on the input end, one obtains a connection potential $\mathfrak{a}_{0}$ whose connection $\mathfrak{H}$ has non-positive curvature (and so the perturbation of $\mathfrak{H}$ used in $\mathfrak{D}$ still has non-positive curvature on the region $\set{r\ge r_{0}}$ for some $r_{0}$). But then by the energy identity (Lemma \ref{lem:Floer energy}) any solution asymptotic to $\gamma_{0}$ must have positive symplectic area, unless it is identically constant equal to the unique minimizer $\gamma_{0}$. Since $SM$ is aspherical, we conclude the only solution asymptotic to $\gamma_{0}$ is the constant one.
\end{proof}

\paragraph*{The unit has the lowest action amongst contractible orbits}

If one picks the perturbation term $F_{t}$ small enough, then all contractible orbits of $H_{a,b}$ are located near the region $r\in [2,3]$ and arise from perturbing the constant orbits of $\kappa\ast \mu_{a,b}+W$ located there. This is because the $1$-periodic orbits of $\kappa\ast \mu_{a,b}+W$ outside of $r\in [2,3]$ are precisely the Reeb orbits with varying speeds, lying on various levels $\set{r=r_{0}}$; since we assume all non-constant Reeb orbits are non-contractible, we conclude the only contractible orbits of $\kappa\ast \mu_{a,b}+W$ are the constant orbits located in $r\in [2,3]$.

On the other hand, the orbit $\gamma_{0}$ at the center of the ball has action equal to $\min \mu_{a,b}+\min W$. For sufficiently $C^{\infty}$-small perturbation $F_{t}$, the other contractible orbits of $H_{a,b}$ (which are not equal to $\gamma_{0}$) have action close to $\min \mu_{a,b}$.  Thus $\gamma_{0}$ has the lowest action amongst all orbits, and by standard Floer theory, $\gamma_{0}$ cannot be the output of the Floer differential $d$. Thus $1_{\mathfrak{D}}$ as constructed in Claim \ref{claim:one-rep} is not an exact cycle.

\paragraph*{Comparison with general strongly unital objects}

The argument above is independent of the slopes $a,b>0$ and of the overall additive normalization of $\mu_{a,b}$. Given any strongly unital object $(\varphi_{t},J)$ in $\mathscr{F}$, its normalized ($1$-homogeneous on $\set{r\ge r_{0}}$, Remark \ref{remark:normalization}) Hamiltonian generator $H_{t}$ is bounded above by $b'r$ on $\set{r\ge r_{0}}$ for sufficiently large $b'>0$ (by compactness of $M\times \R/\Z$). Choosing $H_{a,b}$ of the form \eqref{eq:standard-form} (shifted by a constant so that its normalized generator equals $br$ on $\set{r\ge r_{0}}$ for $r_{0}\ge 4$), we have $H_{t}(x)\le H_{a,b}(x)$ for all $x$ with $r(x)\ge r_{0}$; note that the inequality in \S\ref{sec:obvious-arrows} is only required on $\set{r\ge r_{0}}$, outside the support of the well $W$.

Pick $\bar{J}\in \mathit{ACS}(R)$ and let $\bar{\varphi}_{t}$ be generated by $H_{a,b}$ (with generic perturbation term) so that $(\bar{\varphi}_{t},\bar{J}_{t})$ is a valid object in $\mathscr{F}$. The discussion in \S\ref{sec:obvious-arrows} yields a monotone arrow $\mathfrak{M}:(\varphi_{t},J)\to (\bar{\varphi}_{t},\bar{J}_{t})$ whose induced map on homology sends the unit class to the unit class, as explained at the end of \S\ref{sec:pss-moduli-space}. Since the unit class is non-zero in the target (by what we have shown for the model system $H_{a,b}$ generating $\bar{\varphi}_{t}$), it follows immediately that the unit class is also non-zero in $\mathit{HF}(\varphi_{t},J)$; this completes the proof of Lemma \ref{lemma:unit-not-zero}.\hfill$\square$

\subsubsection{On monotonicity}
\label{sec:proof-lemma-central-lemma}

The result needed to show $\mathbf{B}$ is monotonic is:

\begin{lemma}\label{lemma:central-lemma}
  If $(\varphi_{t},J)$ is weakly unital, and there is an arrow of $\mathscr{F}:$ $$\mathfrak{A}:(\varphi_{t},J)\to (\varphi_{t}',J')$$ then $(\varphi_{t}',J')$ is also weakly unital: if $(\varphi_{t},J)$ hits the unit, then $(\varphi_{t}',J')$ also hits the unit.
\end{lemma}

\begin{proof}
  Since $(\varphi_{t},J)$ is supposed to be weakly unital, there is a sequence of composable arrows $\mathfrak{B}_{1},\dots,\mathfrak{B}_{N}$ starting at $(\varphi_{t},J)$ and ending at some strongly unital object $(\varphi_{t}'',J'')$, and the composition $\mathit{CF}(\mathfrak{B}_{N})\circ \cdots \circ \mathit{CF}(\mathfrak{B}_{1})$ hits the unit element. By the TQFT properties \S\ref{sec:floer-tqft} related to concatenation of connections, we may concatenate the arrows and simply assume that $N=1$; let us write $\mathfrak{B}=\mathfrak{B}_{1}$.

  It is clear that we can take one of the model objects $(\bar{\varphi}_{t},\bar{J})$ of \S\ref{sec:proof-lemma-unit-not-zero}, generated by $H_{a,b}$, so that $(\bar{\varphi}_{t},\bar{J})$ receives monotone arrows $\mathfrak{M}',\mathfrak{M}''$ from $(\varphi_{t}',J')$ and $(\varphi_{t}'',J'')$, respectively.

  For reasons which will be clear in a moment, let us also consider another object $(\tilde{\varphi}_{t},\tilde{J})$ and a third monotone arrow $\mathfrak{M}$ from $(\bar{\varphi}_{t},\bar{J})$ to $(\tilde{\varphi}_{t},\tilde{J})$ where $\tilde{\varphi}_{t}$ is generated by $H_{a',b'}$ for $b'>b$.

  In order to prove $(\varphi_{t}',J')$ is strongly unital, it is sufficient to prove:
  \begin{equation*}
    \mathit{CF}(\mathfrak{M})\circ \mathit{CF}(\mathfrak{M}')\circ \mathit{CF}(\mathfrak{A})=\mathit{CF}(\mathfrak{M})\circ \mathit{CF}(\mathfrak{M}'')\circ \mathit{CF}(\mathfrak{B}),
  \end{equation*}
  or, equivalently, concatenating connections with a neck length $\ell$, 
  \begin{equation}\label{eq:sufficient-to-show}
    \mathit{CF}(\mathfrak{M}\#_{\ell}\mathfrak{M}'\#_{\ell}\mathfrak{A})=\mathit{CF}(\mathfrak{M}\#_{\ell}\mathfrak{M}''\#_{\ell}\mathfrak{B}).
  \end{equation}  
  This is sufficient because $\mathit{CF}(\mathfrak{M})\circ \mathit{CF}(\mathfrak{M}'')\circ \mathit{CF}(\mathfrak{B})$ hits the unit, so the arrow $\mathfrak{M}\#_{\ell}\mathfrak{M}'$ proves the object $(\varphi_{t}',J')$ is weakly unital (here we use that $\mathit{CF}(\mathfrak{M})$ and $\mathit{CF}(\mathfrak{M}'')$ send the unit to the unit, since they are monotone arrows between two strongly unital objects).

  Since it is sufficient to show equation \eqref{eq:sufficient-to-show}, the lemma is therefore proved once we establish Claim \ref{claim:stabilization} below.
\end{proof}

\begin{claim}\label{claim:stabilization}
  For any two arrows $\mathfrak{A}_{0},\mathfrak{A}_{1}$ starting at $(\varphi_{t},J)$ ending at $(\bar{\varphi}_{t},\bar{J})$, there exists a monotone arrow $\mathfrak{M}$ from $(\bar{\varphi}_{t},\bar{J})$ to $(\tilde{\varphi}_t,\tilde{J})$ such that the concatenated connections $\mathfrak{M}\#_{\ell}\mathfrak{A}_{0}$ and $\mathfrak{M}\#_{\ell}\mathfrak{A}_{1}$ are homotopic in the sense of \S\ref{sec:homotopic-arrows}. Here $\bar{\varphi}_{t}$ and $\tilde{\varphi}_{t}$ are generated by $H_{a,b}$ and $H_{a',b'}$ as in the proof of Lemma \ref{lemma:central-lemma}.
\end{claim}
\begin{proof}
  This is similar to \cite[Lemma 2.3]{cant-hedicke-kilgore-arXiv-2023} and \cite[Lemma 3.7]{cant-JFPTA-2026}.

  Let the arrow $\mathfrak{A}_{i}$ have connection part equal to $\mathfrak{H}_{i}$. Since the space of Hamiltonian connections, without the curvature condition \ref{item:non-positive}, is contractible, one can find a family of connections $\mathfrak{H}_{\sigma}$ generated by:
  \begin{equation*}
    \mathfrak{a}_{\sigma}=K_{\sigma,s,t}\d s + H_{\sigma,s,t}\d t
  \end{equation*}
  such that $K_{\sigma,s,t},H_{\sigma,s,t}$ are normalized Reeb-admissible Hamiltonian functions, and $\mathfrak{a}_{i}$ generates $\mathfrak{H}_{i}$ for $i=0,1$. We also suppose there is a compact interval $I\subset \R$ such that $K_{\sigma,s,t}=0$ and $\partial_{s}H_{\sigma,s,t}=0$ for $s\not\in I$.

  For appropriate monotone arrow $\mathfrak{M}$, the concatenation of connection of $\mathfrak{M}$ with $\mathfrak{H}_{\sigma}$ is generated by:
  \begin{equation}\label{eq:desired-form}
    \mathfrak{b}_{\sigma}=K_{\sigma,s,t}\d s + (H_{\sigma,s,t}+f(s)G_{t})\d t
  \end{equation}
  where $G_{t}$ is strictly positive and $1$-homogeneous on $\set{r\ge r_{0}}$, $f$ is non-increasing, and $f(s)=0$ for $s\ge \min I$.\footnote{Here $G_{t}$ is $H_{a',b'}-H_{a,b}$ and $f$ is chosen so that the concatenation of $\mathfrak{M}$ and $\mathfrak{H}_{\sigma}$ with appropriate neck length takes the form \eqref{eq:desired-form}.}

  Now, introduce the square $(\sigma,\tau)\in [0,1]^{2}$ of connection potentials:
  \begin{equation*}
    \mathfrak{b}_{\sigma,\tau}=K_{\sigma,s,t}\d s + (H_{\sigma,s,t}+f_{\tau}(s)G_{t})\d t
  \end{equation*}
  where $f_{\tau}$ is any family of non-increasing functions $f_{0}=f$; let us say $\mathfrak{b}_{\sigma,\tau}$ generates the connection $\mathfrak{K}_{\sigma,\tau}$. We claim that $f_{\tau}$ can be chosen so that:
  \begin{enumerate}[label=(\alph*)]
  \item\label{item:reqa} $\mathfrak{K}_{\sigma,1}$ satisfies the curvature condition \ref{item:non-positive}, for all $\sigma\in [0,1]$,
  \item\label{item:reqb} $\mathfrak{K}_{i,\tau}$, $i=0,1$ satisfies the curvature condition \ref{item:non-positive}, for all $\tau\in [0,1]$.
  \end{enumerate}
  The existence of such a family $f_{\tau}$ is not hard to see; one needs only to calculuate the curvature:
  \begin{equation*}
    \mathfrak{R}_{\sigma,\tau}=\mathfrak{R}_{\sigma}+f_{\tau}'(s)G_{t}+f_{\tau}(s)B_{\sigma,s,t},
  \end{equation*}
  where:
  \begin{equation*}
    B_{\sigma,s,t}= \omega(X_{K_{\sigma,s,t}},X_{G_{t}})
  \end{equation*}  
  where $\mathfrak{R}_{\sigma}$ is the curvature of the connection generated by $\mathfrak{a}_{\sigma}$. Since $\mathfrak{R}_{\sigma}/G_{t}$ and $B_{\sigma,s,t}/G_{t}$ are both uniformly bounded from above in the positive end (say by constants $C$ and $D$), one needs only pick $f_{\tau}$ so that:
  \begin{equation*}
    C+f_{1}'(s)+Df_{1}(s)\le 0,
  \end{equation*}
  for $s\in I$, so as to achieve \ref{item:reqa}. To achieve \ref{item:reqb}, one can pick $C=0$ (since $\mathfrak{R}_{i}$ is assumed non-positive at infinity for $i=0,1$), and one can require that:
  \begin{equation*}
    f_{\tau}'(s)+Df_{\tau}(s)\le 0
  \end{equation*}
  for $s\in I$ and for all $\tau\in [0,1]$ (e.g., on the interval $I$, one picks $f_{\tau}\approx \tau e^{-Ds}$ which is consistent with the requirement that $f_{0}$ vanishes on the interval $I$ (indeed, we required that $f_{0}$ vanished on $s\ge \min I$).
  
  In this fashion, after a generic perturbation on a compact set, we have constructed a homotopy (in the sense of Definition \ref{definition:homotopic-arrows}) between $\mathfrak{M}\#_{\ell}\mathfrak{A}_{0}$ and $\mathfrak{M}\#_{\ell}\mathfrak{A}_{1}$; one uses the square of connections $\mathfrak{K}_{\sigma,\tau}$: first one travels from $(0,0)$ to $(0,1)$, then from $(0,1)$ to $(1,1)$, and finally from $(1,1)$ to $(1,0)$.
\end{proof}

\subsubsection{Proof of Lemma \ref{lemma:B-mono} (monotonicity)}
\label{sec:proof-lemma-B-mono}

Suppose $\phi_{t},\phi_{t}'\in \mathit{CI}(M)$ satisfy $\phi_{t}\preceq \phi_{t}'$. By \S\ref{sec:orderability}, there exists a smooth family $\phi_{s,t}\in \conto(M,\xi)$, $(s,t)\in [0,1]^{2}$, such that $\phi_{s,0}=\id$, $\phi_{0,t}=\phi_{t}$, $\phi_{1,t}=\phi_{t}'$, and $s\mapsto \phi_{s,1}$ is a non-negative path. By \cite[\S2.2.7, \S3.2.3]{cant-JFPTA-2026} (see also \cite[\S2.2.4]{cant-JTA-2025}), and the operations in Remark \ref{remark:achievements}, there exists a connection $\mathfrak{K}$ on $\R\times \R/\Z\times SM$ whose generating vector fields are contact Hamiltonian vector fields, whose monodromy over circles $\set{s_{0}}\times \R/\Z$ interpolates between $\phi_{t}$ (at the $+$ end) and $\phi_{t}'$ (at the $-$ end), and which has $\mathfrak{R}\le 0$ everywhere on $SM$. By contractibility of the space of connections with fixed ideal restriction, we can find $(\mathfrak{H},J_{z})$ whose ideal restriction is $\mathfrak{K}$ (as in \S\ref{sec:proof-lemma-conjugated-flat-arrow}), for any choice of objects $(\varphi_{t},J)$ and $(\varphi_{t}',J')$ in $\mathscr{F}$ with ideal restrictions $\phi_{t}$ and $\phi_{t}'$; by Proposition \ref{prop:transversality} we may assume that $(\mathfrak{H},J_{z})$ defines an arrow in $\mathscr{F}$. By Lemma \ref{lemma:central-lemma}, it follows that $\mathbf{B}(\phi_{t})\le \mathbf{B}(\phi_{t}')$, as desired.\hfill$\square$

\subsubsection{Proof of Lemma \ref{lemma:B-continuity} (continuity)}
\label{sec:proof-lemma-B-continuity}

Fix $\phi_{t}\in \mathit{CI}(M)$. Since $M$ is compact and $\phi_{t}$ has no contractible discriminant points, there exists $\epsilon>0$ such that for every $s\in [-\epsilon,\epsilon]$, the contact isotopy $R_{st}\phi_{t}$ lies in $\mathit{CI}(M)$.

If $\epsilon>0$ is chosen, then, for any $\psi_{t}\in \mathit{CI}(M)$ sufficiently $C^{\infty}$-close to $\phi_{t}$, it holds that $R_{-\epsilon t}\phi_{t}\preceq \psi_{t}\preceq R_{\epsilon t}\phi_{t}$. Thus by Lemma \ref{lemma:B-mono} it suffices to prove that $\mathbf{B}(R_{-\epsilon t}\phi_{t})=\mathbf{B}(R_{\epsilon t}\phi_{t})$. This follows once we exhibit an arrow $\mathfrak{D}$ between objects in $\mathscr{F}$ with ideal restrictions $R_{\pm \epsilon t}\phi_{t}$ and prove it induces an isomorphism on $\mathit{HF}$ (cf.\ \cite[\S2.1]{UljarevicZhang2022}, \cite[\S2.2.9, Lemma 2.6; \S3.5.2, Lemma 3.16]{cant-JFPTA-2026}, \cite[\S1.8, \S4.4.3--\S4.4.4]{cant-kilgore-zhang-arXiv-2026}). We refer the reader to these papers for the construction of $\mathfrak{D}$ and the proof that it is an isomorphism, as this computation has been done multiple times in the literature by now.\hfill$\square$

\subsection{Pair-of-pants product}
\label{sec:pair-pants-product}

\subsubsection{Review of the pair of pants product}
\label{sec:review-pair-pants}

The pair of pants product is defined by counting the solutions in $\mathscr{M}_{0}(\mathfrak{P};\gamma_{0},\gamma_{1},\gamma_{\infty})$ where $\mathfrak{P}\in \mathit{FD}(\Sigma,R)$, for the pair of pants $\Sigma=\mathit{CP}^{1}-\set{0,1,\infty}$ where $P=pt$. Let us call such Floer data $\mathfrak{P}$ \emph{product Floer data}.

The resulting operation:
\begin{equation*}
  \mu(\mathfrak{P}):\mathit{CF}(H_{0,t},J_{0,t})\otimes   \mathit{CF}(H_{1,t},J_{1,t})\to \mathit{CF}(H_{\infty,t},J_{\infty,t})
\end{equation*}
is a chain map.

\subsubsection{Homotopic Floer data on the pair of pants}
\label{sec:homotopic-floer-data}

Let us say that a Floer data $\mathfrak{D}\in \mathit{FD}(\Sigma,R)$ is a \emph{homotopy} between product Floer data $\mathfrak{P}_{0},\mathfrak{P}_{1}$ provided $\mathfrak{D}$ has parameter space $P=[0,1]$ and the data obtained by restricting $\mathfrak{D}$ to the boundary points equals $\mathfrak{P}_{0}$ and $\mathfrak{P}_{1}$.

The same Floer TQFT arguments employed in, say, \S\ref{sec:proof-lemma-flat-iso}, prove that the chain homotopy class of $\mu(\mathfrak{P})$ depends only on the homotopy class of $\mathfrak{P}$ (with respect to the above of homotopy).

As in the previous sections, if one can find a path between the ideal restrictions of the connection parts of $\mathfrak{P}_{0},\mathfrak{P}_{1}$ which has non-positive curvature, then $\mathfrak{P}_{0},\mathfrak{P}_{1}$ are homotopic in the above sense.

\subsubsection{Compatibility with continuation maps}
\label{sec:comp-with-cont}

Let $\mathfrak{A}_{0},\mathfrak{A}_{1},\mathfrak{A}_{\infty}$ denote arrows in $\mathscr{F}$ so that:
\begin{itemize}
\item $\mathfrak{A}_{i}$ ends at the input asymptotics of $\mathfrak{P}$, $i=0,1$,
\item $\mathfrak{A}_{\infty}$ begins at the output asymptotic of $\mathfrak{P}$,
\end{itemize}
then, the usual functoriality baked into the Floer TQFT (see \cite[\S3.3.3]{cant-JFPTA-2026}) implies that, for sufficiently large neck length $\ell$,
\begin{equation*}
  \mathit{CF}(\mathfrak{A}_{\infty})\circ \mu(\mathfrak{P})\circ (\mathit{CF}(\mathfrak{A}_{0}),\mathit{CF}(\mathfrak{A}_{1}))=\mu(\mathfrak{A}_{\infty}\#_{\ell}\mathfrak{P}\#_{\ell}\mathfrak{A}_{0}\#_{\ell}\mathfrak{A}_{1}),
\end{equation*}
up to a chain homotopy term, where $\mathfrak{A}_{\infty}\#_{\ell}\mathfrak{P}\#_{\ell}\mathfrak{A}_{0}\#_{\ell}\mathfrak{A}_{1}$ denotes the concatenation of Floer data as in \S\ref{sec:conc-conn}; see in particular Remark \ref{remark:multiple-neck-lengths}.

\subsubsection{A special class of connections on the pair-of-pants}
\label{sec:spec-class-conn}

In this section we introduce a convenient and explicit method of building Hamiltonian connections on the pair of pants $\Sigma=\mathit{CP}^{1}-\set{0,1,\infty}$ (with its standard cylindrical end structure, Definition \ref{definition:standard}) which the authors learned from the ``cylindrical strips'' construction of Kislev--Shelukhin \cite[\S2.5, pp.~3291--3295]{kislev-shelukhin-GT-2021}; see also \cite[\S(8e)--(8j), \S(9i)]{seidel_book}, \cite[\S(8a)]{seidel-CDM-2008}, \cite[\S3.2]{abbondandolo-schwarz-GT-2010}, \cite[Addendum 2.3]{abouzaid-seidel-GT-2010}, \cite[\S3.1, \S12]{Ritter2013}, \cite{LeclercqZapolsky2018}, \cite[\S2.4]{alizadeh-atallah-cant-math-z-2025}, and \cite[\S3.3]{cant-JFPTA-2026} for related constructions of Hamiltonian perturbation data on punctured Riemann surfaces.

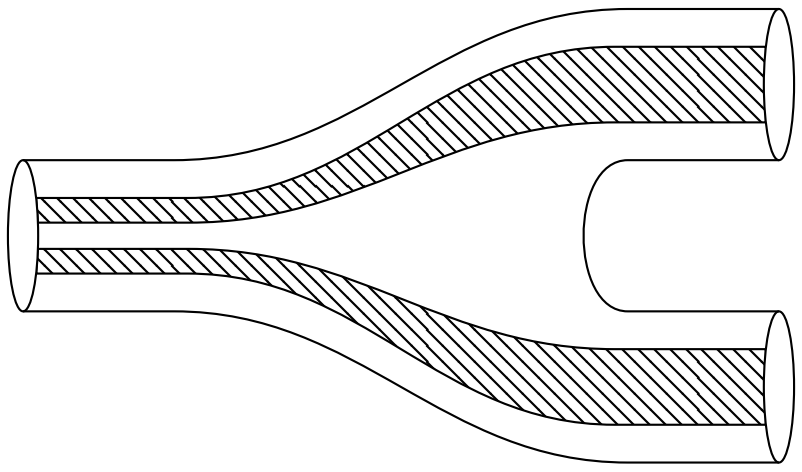
\begin{figure}[h]
  \centering
  \begin{tikzpicture}
    \path (0,0) +(30:0.1 and 0.5) coordinate(X1) +(10:0.1 and 0.5) coordinate(Y1) +(-30:0.1 and 0.5) coordinate(A1) +(-10:0.1 and 0.5) coordinate(B1);
    \path (3,1) +(150:0.1 and 0.5) coordinate(X2) +(210:0.1 and 0.5) coordinate(Y2);    
    \path (3,-1) +(150:0.1 and 0.5) coordinate(X3) +(210:0.1 and 0.5) coordinate(Y3);
    \path (X2)--+(1,0) coordinate(W2);
    \path (Y2)--+(1,0) coordinate(Z2);
    \path (X3)--+(1,0) coordinate(W3);
    \path (Y3)--+(1,0) coordinate(Z3);

    \path (X1)--+(-1,0) coordinate(C2);
    \path (Y1)--+(-1,0) coordinate(D2);
    \path (A1)--+(-1,0) coordinate(C3);
    \path (B1)--+(-1,0) coordinate(D3);

    \draw[fill,pattern=north west lines] (C2)--(X1)to[out=0,in=180](X2)--(W2)--(Z2)--(Y2)to[out=180,in=0](Y1)--(D2)--cycle;
    \draw[fill,pattern=north west lines] (C3)--(A1)to[out=0,in=180](Y3)--(Z3)--(W3)--(X3)to[out=180,in=0](B1)--(D3)--cycle;
    
    \draw[fill=white] (-1,0) circle (0.1 and 0.5);
    \draw[fill=white] (4,1) circle (0.1 and 0.5);
    \draw[fill=white] (4,-1) circle (0.1 and 0.5);
    \draw (4,1.5)--(3,1.5)to[out=180,in=0](0,0.5)--(-1,0.5) (-1,-0.5)--(0,-0.5)to[out=0,in=180](3,-1.5)--(4,-1.5) (4,-0.5)--(3,-0.5)to[out=180,in=180](3,0.5)--(4,0.5);
    
  \end{tikzpicture}
  \caption{The strip method of constructing connections on the pair-of-pants as in \cite[\S2.5, pp.~3291--3295]{kislev-shelukhin-GT-2021}.}
  \label{fig:strip-method}
\end{figure}

Fix two smooth, proper, orientation-preserving, disjoint embeddings of strips:
\begin{equation*}
  \varepsilon_{0},\varepsilon_{1}:\R\times (0,1)\to \Sigma,
\end{equation*}
as depicted in Figure \ref{fig:strip-method}, which match reparametrizations of the ``strips'' in the cylindrical ends; that is to say, it should hold that $\varepsilon_{i}$ maps sufficiently deep ends of its domain (a strip) into the cylindrical ends of $\Sigma$, and on these ends it should be given by formulas:
\begin{equation*}
  \begin{aligned}
    \varepsilon_{i}(s,t)&=(c_{+}s+s_{i,+},c_{+}t+t_{i,+})\text{ as }s\to+\infty\text{ in the }i\text{th input end}\\
    \varepsilon_{i}(s,t)&=(c_{-}s+s_{i,-},c_{-}t+t_{i,-})\text{ as }s\to-\infty\text{ in the single output end}\\
  \end{aligned}
\end{equation*}
for some constants $c_{\pm}\in (0,1)$ and constants $s_{i,\pm},t_{i,\pm}$. It is not so important that $\varepsilon_{i}$ is conformal in the ends (as ours is), but we are free to pick it this way, and we do it for simplicity.

The idea is that this orientation preserving embedding allows one to ``push forward'' certain Hamiltonian connections on the strip $\R\times (0,1)$ to Hamiltonian connections on the surface $\Sigma$.

On the $i$th strip $\R\times (0,1)$, consider Hamiltonian connections generated by:
\begin{equation*}
  \mathfrak{a}_{i}=\beta'(t)H_{i,s,\beta(t)}\d t
\end{equation*}
such that:
\begin{itemize}
\item $H_{i,s,t}$ is a normalized $R$-admissible Hamiltonian function,
\item $\partial_{s}H_{i,s,t}\le 0$ outside of $\set{r\ge r_{0}}$;
\end{itemize}
here $\beta$ is again the standard cut-off function. We can push these connection potentials forward by $\varepsilon_{i}$ to define a connection potential $\varepsilon_{0,*}\mathfrak{a}_{0}+\varepsilon_{1,*}\mathfrak{a}_{1}$ on the pair-of-pants $\Sigma$.

We require that the resulting connection $\mathfrak{H}$ is a valid element of $\mathit{HC}(\Sigma,R)$, as defined in Definition \ref{definition:hc-on-sigma}. This is almost automatic from the formula, but it does impose a few more constraints on $H_{i,s,t}$ (such as eventually equaling an asymptotic form for $\abs{s}$ large enough, etc).

Let us call the space of such connections $\mathfrak{H}$ generated by such connection potentials \emph{$\varepsilon$-monotone connections} on the pair-of-pants (here $\beta$ is left implicit in the terminology).

\begin{lemma}
  Such $\varepsilon$-monotone connections have non-positive curvature in the positive end, i.e., they satisfy \ref{item:non-positive}.
\end{lemma}
\begin{proof}
  This follows immediately from the fact $\mathfrak{a}_{i}$ has non-positive curvature at infinity and the naturality of the curvature 2-form of a Hamiltonian connection under diffeomorphisms of the base space.
\end{proof}

\subsubsection{Asymptotics of the Kislev--Shelukhin connections}
\label{sec:asympt-spec-conn}

The asymptotic isotopies in $\mathit{HI}(R)$ of the $\varepsilon$-monotone connections are constrained by the requirement of being pushed forward by $\varepsilon_{0},\varepsilon_{1}$. However, we have:
\begin{lemma}
  The $i$th input asymptotic of $\mathfrak{H}$ is homotopic with fixed endpoints to the isotopy generated by $H_{i,+\infty,t}$. The single output asymptotic of $\mathfrak{H}$ is homotopic with fixed endpoints to the composition of the isotopies generated by $H_{0,-\infty,t}$ and $H_{1,-\infty,t}$.
\end{lemma}
\begin{proof}
  This is a straightforward deduction; see \cite[\S2.4]{alizadeh-atallah-cant-math-z-2025} for a similar argument.
\end{proof}

\subsubsection{Proof of Lemma \ref{lemma:product-axiom}}
\label{sec:proof-lemma-product-axiom}

Set $(\varphi_{0,t},J_{0})=(\varphi_{t},J)$, $(\varphi_{1,t},J_{1})=(\varphi'_{t},J')$, and $(\varphi_{\infty,t},J_{\infty})=(\varphi''_{t},J'')$, with normalized generators $H_{0,t},H_{1,t},H_{\infty,t}$.

For each $i=0,1$, pick $G_{i,t}$ to be a generic strongly unital system which is sufficiently positive and bounds $H_{i,t}$ from above on the region $\set{r\ge r_{0}}$, for some $r_{0}$. We require that the system $\psi_{i,t}$ generated by $G_{i,t}$ satisfies that $(\psi_{i,t},J_{i})$ is a valid object in $\mathscr{F}$.

Construct a connection on $\Sigma$ by the connection potential:
\begin{equation*}
  \mathfrak{g}=\varepsilon_{0,*}(\beta'(t)G_{0,\beta(t)}\d t)+  \varepsilon_{1,*}(\beta'(t)G_{1,\beta(t)}\d t);
\end{equation*}
we want this to define the connection part of a pair-of-pants data $\mathfrak{P}_{G}$, and we pick the almost complex structure part so the input asymptotics are $(\psi_{i,\beta(c_{+}^{-1}(t-t_{i,+}))},J_{i})$, which are valid objects (after a compactly supported perturbation if needed). Here we impose a small genericity requirement on $G_{i,t}$, namely, that the output asymptotic:
\begin{equation*}
  (\psi_{1,\beta(c_{-}^{-1}(t-t_{1,-}))}\psi_{0,\beta(c_{-}^{-1}(t-t_{0,-}))},J_{\infty})
\end{equation*}
is a valid object in $\mathscr{F}$ as well. Note that it is clear the Hamiltonian generator of this output object is bounded from below, and therefore is strongly unital; thus it makes sense to state:
\begin{claim}\label{claim:unitality}
  It holds that $\mu(\mathfrak{P}_{G})(1\otimes 1)=1$ on homology level.
\end{claim}
\begin{proof}
  Glue PSS Floer data onto the inputs of $\mathfrak{P}_{G}$; then one can simply ``slide'' the cut-off used in the PSS construction along the Kislev--Shelukhin strips from the input ends into the output end; this operation preserves $\mathfrak{R}\le 0$ on $\set{r\ge r_{0}}$ and deforms the glued connection on $\C$ to the standard PSS connection, and the desired result follows from the usual Floer TQFT considerations.
\end{proof}

Let us similarly construct a product Floer data $\mathfrak{P}_{H}$ whose connection part has potential:
\begin{equation*}
  \mathfrak{a}=\varepsilon_{0,*}(\beta'(t)H_{0,\beta(t)}\d t)+  \varepsilon_{1,*}(\beta'(t)H_{1,\beta(t)}\d t),
\end{equation*}
with output asymptotic:
\begin{equation}\label{eq:is-weakly-unital}
  (\varphi_{1,\beta(c_{-}^{-1}(t-t_{1,-}))}\varphi_{0,\beta(c_{-}^{-1}(t-t_{0,-}))},J_{\infty});
\end{equation}
in this case we may need to perturb the $H_{i,t}$ slightly on the compact part, so as to ensure that all inputs and outputs are valid objects of $\mathscr{F}$.
\begin{claim}\label{claim:hits-the-unit}
  There exist monotone arrows $\mathfrak{M}_{0},\mathfrak{M}_{1},\mathfrak{M}_{\infty}$ between the corresponding asymptotics of $\mathfrak{P}_{H}$ and $\mathfrak{P}_{G}$ such that $\mathit{HF}(\mathfrak{M}_{0}),\mathit{HF}(\mathfrak{M}_{1})$ hit the unit and: $$\mu(\mathfrak{P}_{G})\circ (\mathit{HF}(\mathfrak{M}_{0}),\mathit{HF}(\mathfrak{M}_{1}))=\mathit{HF}(\mathfrak{M}_{\infty})\circ \mu(\mathfrak{P}_{H}).$$
\end{claim}
\begin{proof}
  The identity follows by the same ``sliding'' idea used in Claim \ref{claim:unitality}: one picks the monotone arrow from $H_{i,t}$ to $G_{i,t}$ as a linear interpolation $H_{i,s,t}$, and slides the location of the interpolation region along each strip, keeping the curvature non-positive in the positive end throughout the procedure.

  That $\mathit{HF}(\mathfrak{M}_{0})$ and $\mathit{HF}(\mathfrak{M}_{1})$ hit the unit follows provided each $G_{i,t}$ is sufficiently positive on $\set{r\ge r_{0}}$, because the input asymptotics are weakly unital; here we use the same idea as in \S\ref{sec:proof-lemma-central-lemma}, in particular Claim \ref{claim:stabilization}: if some morphism hits the unit, then the morphism associated to a sufficiently monotone arrow also hits the unit.
\end{proof}

The result is now clear: $\mathit{HF}(\mathfrak{M}_{\infty})$ hits the unit, since the left hand side of the equation in Claim \ref{claim:hits-the-unit} hits $\mu(\mathfrak{P}_{G})(1\otimes 1)=1$. Hence the system in \eqref{eq:is-weakly-unital} is weakly unital. But the system in \eqref{eq:is-weakly-unital} differs from $\varphi_{\infty,t}=\varphi_{1,t}\varphi_{0,t}$ by a contractible loop, so by \S\ref{sec:asympt-spec-conn} and Lemmas \ref{lemma:flat-iso}, \ref{lemma:conjugated-flat-arrow}, $(\varphi_{\infty,t},J_{\infty})$ is weakly unital, as desired.\hfill$\square$

\subsection{A priori estimates with convergent parameters}
\label{sec:priori-estimates}

Let $(p_{k},u_{k})\in \mathscr{M}(\mathfrak{D})$ be a sequence of solutions such that $p_{k}$ converges. The table of contents of the section is:
\begin{itemize}
\item \S\ref{sec:floer-energy-bound} a priori bound on the Floer energy of $u_{k}$,
\item \S\ref{sec:hofer-energy-bound} a priori bound on the Hofer energy of $u_{k}$,
\item \S\ref{sec:gradient-bound} a priori bound on $\abs{\d u_{k}}_{g}$,
\item \S\ref{sec:minimum-principle} a priori lower bound on $\min \log r(u_{k})$,
\item \S\ref{sec:maximum-principle} a priori upper bound on $\max \log r(u_{k})$;
\end{itemize}
the energy integrals are explained below, and are computed using the connection $\mathfrak{H}_{k}$ sampled at the point $p_{k}\in P$.

In particular, we get that the images of the maps $u_{k}$ are all contained in a common compact subset of $SM$. Consequently, the standard Floer theory for compact aspherical symplectic manifolds applies essentially verbatim, once we establish these a priori estimates (see Remark \ref{remark:no-more-complicated}).

\subsubsection{The Floer energy bound}
\label{sec:floer-energy-bound}

The Floer energy $\mathit{FE}(u,\mathfrak{H})$ is the integral appearing in \S\ref{sec:overview}. There is a well-known energy identity:
\begin{lemma}\label{lem:Floer energy}
  Let $(p,u)\in \mathscr{M}(\mathfrak{D})$ and suppose the connection at parameter $p$ is $\mathfrak{H}$, generated by a connection one-form $\mathfrak{a}$. It holds that:
  \begin{equation*}
    \mathit{FE}(u,\mathfrak{H})=\int_{\Sigma} u^{*}\omega-\bar{u}^{*}\d \mathfrak{a}+\bar{u}^{*}\mathfrak{R}
  \end{equation*}
  where $\bar{u}(z)=(z,u(z))$, and where $\mathfrak{R}$ is the curvature \S\ref{sec:curv-hamilt-conn}.
\end{lemma}
\begin{proof}
  See \cite[Lemma 8.1.6]{mcduff-salamon-book-2012}.
\end{proof}
\begin{lemma}\label{lemma:floer energy bound}
  Let $(p_{k},u_{k})\in \mathscr{M}(\mathfrak{D})$ and suppose $p_{k}$ converge. Then there is a uniform upper bound on the Floer energy $\mathit{FE}(u_{k},\mathfrak{H}_{k})$, where $\mathfrak{H}_{k}$ is the connection sampled at $p_{k}$.
\end{lemma}
\begin{proof}
  By the non-degeneracy assumption, there are only finitely many asymptotics which can possibly appear, and so the integral of $\d \mathfrak{a}$ is uniformly bounded; similarly, the integral of $\omega=\d \lambda$ is also uniformly bounded. The curvature term is bounded from above because of hypothesis \ref{item:non-positive}.
\end{proof}

\subsubsection{The Hofer energy bound}
\label{sec:hofer-energy-bound}

For each orientation preserving diffeomorphism $f:\R\to I$ where $I\subset \R$ is a open interval, consider:
\begin{itemize}
\item $\lambda_{f}=e^{f(\sigma)}\alpha$ where $\sigma=\log r$ and $\alpha=\lambda/r$;
\item $\omega_{f}=\d \lambda_{f}$.
\end{itemize}
In the case $f=\id$, $\lambda_{\id}$ is the standard Liouville form and $\omega_{\id}$ is the standard symplectic structure on $SM$. We note that $\omega_{f}$ is still a symplectic structure on $SM$, albeit not the standard one.

\begin{definition}
  If $f$ is as above, $u:\Sigma\to SM$ is smooth map, and $\mathfrak{H}$ is a Hamiltonian connection on $\Sigma\times SM$, then the $f$-\emph{Hofer energy of $u$ relative $\mathfrak{H}$ on a subdomain} $D\subset \Sigma$ is:
  \begin{equation*}
    \mathit{HE}_{f}(u,\mathfrak{H},D):=\int_{D}\omega_{f}(\Pi_{\mathfrak{H}}\d \bar{u}(-),\Pi_{\mathfrak{H}}\d \bar{u}(-))
  \end{equation*}
  where $\bar{u}(z)=(z,u(z))$ is the section of $\Sigma\times SM$. Note that in the case $f=\id$, this is the same formula as the usual Floer energy $\mathit{FE}(u)$; see \S\ref{sec:overview}.

  The Hofer energy of $u$ relative $\mathfrak{H}$ on a domain $D$ is defined to be the supremum:
  \begin{equation*}
    \mathit{HE}(u,\mathfrak{H},D):=\sup\set{\mathit{HE}_{f}(u,\mathfrak{H},D):f:\R\to I\text{ as above}},
  \end{equation*}
  where we fix $I=(0,1)$.
\end{definition}

\begin{remark}
  This energy is inspired by the  \cite[\S3.2]{hofer-inventiones-1993}, \cite[\S5.3]{BEHWZ-GT-2003}, \cite[\S 9-10]{WendlSFTLectures2020} (when $\mathfrak{H}$ is the standard flat connection, the energy is equivalent in that bounds on our energy implies bounds on the energies of \cite{WendlSFTLectures2020,BEHWZ-GT-2003,WendlSFTLectures2020}, and vice versa).
\end{remark}

\begin{lemma}\label{lem:hofer energy}
  Given any Floer datum $\mathfrak{D}$ the Hofer energy $\mathit{HE}(u_{k},\mathfrak{H}_{k},D_{k})$ is uniformly bounded along any sequence of solutions $(p_{k},u_{k})\in \mathscr{M}(\mathfrak{D})$ for any sequence of subdomains $D_{k}$ satisfying $D_{k}\subset \set{r(u)\le 1}$; we assume in addition that the parameters $p_{k}$ converge.
\end{lemma}
\begin{proof}
  First of all, due to the fact that $\mathit{ACS}(R)$ consists of almost complex structures which are also $\omega_{f}$-tame, it follows that $\mathit{HE}(u,\mathfrak{H},D)$ behaves monotonically in $D$, for $(p,u)\in \mathscr{M}(\mathfrak{D})$. Thus we may as well assume that $D_{k}=\set{r(u_{k})\le 1}$, and write $\mathit{HE}(u_{k},\mathfrak{H}_{k})=\mathit{HE}(u_{k},\mathfrak{H}_{k},D_{k})$. For notational simplicity, we drop the $k$ subscripts in the rest of the argument. We will deduce a bound on $\mathit{HE}(u,\mathfrak{H})$ that is uniform in this suppressed subscript $k$.
  
  The next step is the following claim:
  \begin{claim}\label{claim:r-remains-ham-gen}
    The smooth function: $$e^{f(\sigma)}:SM\to \R$$ is the Hamiltonian generator for the Reeb vector field $R=X_{r}$ with respect to the symplectic form $\omega_{f}$.
  \end{claim}
  \begin{proof}[Proof of the claim]
    One computes:
    \begin{equation*}
      \omega_{f}(-,R)=f'(\sigma)e^{f(\sigma)}\alpha(R)\d\sigma=\d(e^{f(\sigma)}),
    \end{equation*}
    as desired.
  \end{proof}

  The third step is to rewrite the integrand in $\mathit{HE}_{f}(u,\mathfrak{H})$ in terms of the local description of: $$\mathfrak{H}=\mathit{span}\set{\partial_{s}+X_{K_{s,t}},\partial_{t}+X_{H_{s,t}}}.$$ Since $\mathfrak{H}$ is Reeb-admissible as in \S\ref{sec:reeb-admissible-hamilt}, in the region $r\le 1$ it holds that:
  \begin{itemize}
  \item $X_{K_{s,t}}=k_{s,t}R$, $X_{H_{s,t}}=h_{s,t}R$
  \end{itemize}
  where $k_{s,t},h_{s,t}\in \R$ are constants independent of the position in $\set{r\le 1}$.
  
  This produces the local description of the integrand of $\mathit{HE}_{f}$ over $\Omega$ as:
  \begin{equation*}
    I_{f}:=\omega_{f}(\partial_{s}u-k_{s,t}R(u),\partial_{t}u-h_{s,t}R(u))\d s\wedge \d t;
  \end{equation*}
  rearranging and using Claim \ref{claim:r-remains-ham-gen} yields:
  \begin{equation*}
    I_{f}:=u^{*}\omega_{f}+(k_{s,t}\frac{\partial e^{f(\sigma(u))}}{\partial t}-h_{s,t}\frac{\partial e^{f(\sigma(u))}}{\partial s})\d s\wedge \d t.
  \end{equation*}
  
  The fourth step is to rewrite the formula in a coordinate invariant way; introduce:
  \begin{equation*}
    \mathfrak{a}_{f}:=k_{s,t}e^{f(\sigma)}\d s+h_{s,t}e^{f(\sigma)}\d t,
  \end{equation*}
  and observe the integrand can be rewritten as:
  \begin{equation*}
    I_{f}:=u^{*}\omega_{f}-\bar{u}^{*}\d \mathfrak{a}_{f}+\bar{u}^{*}\mathfrak{R}_{f},
  \end{equation*}
  where:
  \begin{equation*}
    \mathfrak{R}_{f}:=e^{f(\sigma)}(\partial_{s}h_{s,t}-\partial_{t}k_{s,t})\d s\wedge \d t=e^{f(\sigma)}\mathfrak{R}_{0}.
  \end{equation*}
  
  \begin{remark}\label{remark:contact-curvature}
    In fact, $\mathfrak{a}_{f}$ is the connection potential generating $\mathfrak{H}$ with respect to the symplectic structure $\omega_{f}$, and $\mathfrak{R}_{f}$ is its curvature \S\ref{sec:curv-hamilt-conn}.
  \end{remark}

  Thus we have a coordinate invariant expression:
  \begin{equation*}
    \mathit{HE}_{f}(u,\mathfrak{H})=\int_{\Omega}u^{*}\omega_{f}-\bar{u}^{*}\d\mathfrak{a}_{f}+\bar{u}^{*}\mathfrak{R}_{f}.
  \end{equation*}
  The fifth step is to use Stokes' theorem twice:
  \begin{equation*}
    \mathit{HE}_{f}(u,\mathfrak{H})=e^{f(0)}\int_{\Omega}u^{*}\omega_{\id}-\bar{u}^{*}\d\mathfrak{a}_{\id}+\bar{u}^{*}\mathfrak{R}_{\id}+\int_{\Omega}\bar{u}^{*}(\mathfrak{R}_{f}-e^{f(0)}\mathfrak{R}_{\id}).
  \end{equation*}
  Using monotonicity of the Floer energy under inclusions of subdomains, we conclude the inequality:
  \begin{equation}\label{eq:half-way-there}
    \mathit{HE}_{f}(u,\mathfrak{H})\le e^{f(0)}\mathit{FE}(u,\mathfrak{H})+\int_{\Omega}\bar{u}^{*}(\mathfrak{R}_{f}-e^{f(0)}\mathfrak{R}_{\mathit{id}});
  \end{equation}
  Finally, we write:
  \begin{equation*}
    \mathfrak{R}_{f}-e^{f(0)}\mathfrak{R}_{\mathit{id}}=(e^{f(\sigma)}-e^{f(0)+\sigma})\mathfrak{R}_{0}.
  \end{equation*}
  By our assumptions in Definition \ref{definition:hc-on-sigma}, the support of $\mathfrak{R}_{0}$ lies over a compact set $S\subset \Sigma$; more concretely $$\mathfrak{R}_{0}=(\partial_{s}h_{s,t}-\partial_{t}k_{s,t})\d s \wedge \d t=0$$ holds deep enough in the cylindrical ends, and the complement of cylindrical ends is compact. Moreover, we can cover $S$ by finitely many (say $N$) coordinate disks $D(1)$ on which $\partial_{s}h_{s,t}-\partial_{t}k_{s,t}$ is bounded above in absolute value (say by $C$) since it is a function supported on a compact subset of $\Sigma$. In this fashion we have:
  \begin{equation*}
    \mathit{const}(\mathfrak{R}):=\int_{\Sigma}\abs{\mathfrak{R}_{0}}\le CN\mathit{area}(D(1)).
  \end{equation*}
  Then \eqref{eq:half-way-there} yields:
  \begin{equation*}
    \sup\set{\mathit{HE}_{f}(u):f:\R\to (0,1)}\le e^{1}(\mathit{FE}(u)+2\mathit{const}(\mathfrak{R}))
  \end{equation*}
  where we use:
  \begin{equation*}
    \abs{e^{f(\sigma)}-e^{f(0)+\sigma}}\le 2e^{1}\text{ on the region }\sigma\le 0.
  \end{equation*}
  This completes the proof.
\end{proof}

\subsubsection{The gradient bound}
\label{sec:gradient-bound}

\begin{lemma}
  Let $\mathfrak{D}\in \mathit{FD}(\Sigma,\Gamma,R)$, and let $(p_{k},u_{k})\in \mathscr{M}(\mathfrak{D})$, $k=1,2,\dots$ be a sequence of solutions, and suppose $p_{k}$ converges. For any Liouville equivariant Riemannian metric $g$, and any metric on $\Sigma$ (in the conformal class determined by $j_{k}$) which is cylindrical in the ends, it holds:
  \begin{equation*}
    \sup\set{\abs{\d u_{k}(z)}_{g}:k\in \N\text{ and }z\in \Sigma}<\infty.
  \end{equation*}
  In other words, solutions in $\mathscr{M}(\mathfrak{D})$ (lying over a compact part of the parameter space $P$) satisfy an a priori gradient bound.
\end{lemma}
\begin{proof}
  Suppose not, then we may choose $u_{1},u_{2},\dots$ and a sequence of points $z_{1},z_{2},\dots$ such that $\limsup_{k\to\infty}\abs{\d u_{k}(z_{k})}_{g}=\infty$. In this case, we can find a family of $j_{k}$-holomorphic charts $f_{k}:D(\epsilon)\to \Sigma$ such that $f_{k}(0)=z_{k}$ and $\abs{\d f_{k}(0)}=1$. Moreover, we may assume that, in the coordinate patch $f_{k}(s+it)$, it holds that:
  \begin{equation}\label{eq:on-coordinate-patch}
    \partial_{s}u_{k}-V_{k,s,t}(u_{k})+J_{k,s,t}(u_{k})(\partial_{t}u_{k}-X_{k,s,t}(u_{k}))=0,
  \end{equation}
  where $V_{k,s,t},X_{k,s,t}$ are \emph{uniformly bounded} vector fields (with respect to the Riemannian metric $g$). This boundedness is ultimately due to the fact that $j_{k}$ converges; it is also important that on $\{r\geq r_0\}$ and $\{r\leq 1\}$ these vector fields satisfy $\ud Z_s\circ X=X\circ Z_s$.

  By Hofer's lemma (see \cite[Lemma C.2]{cant-chen-kyoto-2023} and the references therein), after slightly adjusting the basepoints $z_{k}$ and passing to a subsequence, we may introduce a rescaling:
  \begin{equation*}
    v_{k}(z)=u_{k}(f_{k}(z/R_{k})),
  \end{equation*}
  defined on $D(\epsilon_{k}R_{k})$ with $\epsilon_{k}R_{k}\to\infty$ and $\epsilon_{k}\le 1$, such that $\abs{\d v_{k}(0)}_{g}=1$ and $\abs{\d v_{k}(z)}_{g}\le 2$ for all $z\in D(\epsilon_{k}R_{k})$. By the above \eqref{eq:on-coordinate-patch}, it holds that $v_{k}$ solves:
  \begin{equation}\label{eq:on-coordinate-patch-rescaled}
    \begin{aligned}
      &\partial_{s}v_{k}-R_{k}^{-1}V_{k,s/R_{k},t/R_{k}}(v_{k})\\
      &\hspace{1cm}+J_{k,s/R_{k},t/R_{k}}(v_{k})(\partial_{t}v_{k}-R_{k}^{-1}X_{k,s/R_{k},t/R_{k}}(v_{k}))=0.
    \end{aligned}
  \end{equation}
  There are three cases to handle; ordered by difficulty, these are:
  \begin{enumerate}
  \item $r(v_{k}(0))$ has a subsequence which diverges to $+\infty$,
  \item $r(v_{k}(0))$ has a subsequence which converges in $(0,\infty)$,
  \item $r(v_{k}(0))$ has a subsequence which converges to $0$;
  \end{enumerate}
  in each case, we must prove a contradiction arises.

  \begin{claim}
    The Floer energy of $v_{k}$, relative the rescaled connection $\mathfrak{H}_{k}'$ obtained by pulling back $\mathfrak{H}_{k}$ under the reparametrization $z\mapsto f_{k}(z/R_{k})$, is at most the Floer energy of $u_{k}$ relative $\mathfrak{H}_{k}$. Moreover $\mathfrak{H}_{k}'$ converges to the flat connection generated by $\mathfrak{a}=0$, as $k\to\infty$.
  \end{claim}
  \begin{proof}[Proof of claim]
    The first assertion follows from the ``naturality'' of Floer's equation for Hamiltonian connections when pulling back by biholomorphisms, and the second follows by inspection of how the connection potential $\mathfrak{a}_{k}$ behaves under pullback.
  \end{proof}
  
  The first case is easily handled by reducing it to the second; shrinking $\epsilon_{k}$ if necessary (without changing $\epsilon_{k}R_{k}\to\infty$) so that $v_{k}(D(\epsilon_{k}R_{k}))$ stays in the region $\set{r\ge r_{0}}$ where $V_{k},X_{k}$ are Liouville invariant, we replace $v_{k}$ by $Z_{-\sigma_{k}}(v_{k})$ (and push forward the connection $\mathfrak{H}_{k}'$ by $Z_{-\sigma_{k}}$), where $\sigma_{k}\to\infty$ is chosen so that $Z_{-\sigma_{k}}(v_{k}(0))$ converges. Since $\mathfrak{H}_{k}'$ is Liouville invariant on $\set{r\ge r_{0}}$, the pushed-forward connection $(Z_{-\sigma_{k}})_{*}\mathfrak{H}_{k}'$ is defined on the exhausting region $\set{r\ge e^{-\sigma_{k}}r_{0}}$ and still converges to the flat connection generated by $\mathfrak{a}=0$ as $k\to\infty$, while the Floer energy of $Z_{-\sigma_{k}}(v_{k})$ relative $(Z_{-\sigma_{k}})_{*}\mathfrak{H}_{k}'$ is reduced by $e^{-\sigma_{k}}$; see \cite{brocic-cant-JFPTA-2024}. Thus we can apply the Arzelà--Ascoli compactness theorem (plus elliptic regularity) to conclude $Z_{-\sigma_{k}}(v_{k})$ converges to a non-constant limiting $J_{\infty}$-holomorphic map $v_{\infty}:\C\to SM$ (where $J_{\infty}$ is the limit of the almost complex structures $J_{k}$ at $p_{k}\in P$).

  Because of the Liouville flow, $v_{\infty}$ has zero Floer energy (aka symplectic area, since the limit connection is the trivial flat one), and thus cannot exist (all non-constant holomorphic curves have non-zero symplectic area).

  In the second case, the conclusion is the same except $v_{\infty}$ may have non-zero (but finite) symplectic area. In this case we can argue that $v_{\infty}$ remains bounded below some level $r\le r_{0}$ by a straightforward application of Gromov's monotonicity theorem \cite{gromov-inventiones-1985}:
  \begin{quote}
    {\itshape in a tame symplectic manifold, such as the positive half of a symplectization $\set{x:r(x)\ge 1}$, a holomorphic curve $u$ consumes some quantum of symplectic area $C\delta^{2}$ when passing through any ball $B(x,\delta)$;}
  \end{quote}
  here the ball is defined using $g$, for concreteness. Then we may apply the following lemma to $W=\set{r\le r_{0}}$ to conclude that $v_{\infty}$ is constant.
  \begin{lemma}[compare {\cite[\S1.3.A]{gromov-inventiones-1985}}]
    Let $(W,\lambda)$ be an exact symplectic manifold, let $J$ be $\d\lambda$ tame and consider the norm $\abs{v}_{J}^{2}=\d\lambda(v,Jv)$. Suppose that $\lambda$ is bounded with respect to this norm in the sense that $\abs{\lambda(\xi)}\le C\abs{\xi}_{J}$. Then every holomorphic curve $v:\C\to (W,\lambda)$ is constant.
  \end{lemma}
  \begin{proof}
    Suppose for contradiction that $v$ is non-constant, so that $A(R_{0})>0$ for some $R_{0}>0$. We compute:
    \begin{equation*}
      A(R)=\int_{D(R)} \abs{\partial_{s} v}_{J}^{2}\d s\d t=\int_{\partial D(R)} v^{*}\lambda\le 2\pi C R\int_{0}^{1}\abs{\partial_{s} v(Re^{2\pi i\tau})}_{J} \d\tau.
    \end{equation*}
    Similarly one computes:
    \begin{equation*}
      A'(R)=2\pi R\int_{0}^{1}\abs{\partial_{s}v(Re^{2\pi i \tau})}_{J}^{2}\d \tau.
    \end{equation*}
    
    Thus $A(R)^{2}\le 2\pi C^{2} A'(R)R$, by Cauchy--Schwarz. Rearranging yields:
    \begin{equation*}
      \frac{1}{2\pi C^{2} R}\le -\frac{\d }{\d R}\frac{1}{A(R)},
    \end{equation*}
    and so, integrating from $R_{0}$ to $R$, one concludes:
    \begin{equation*}
      \frac{1}{2\pi C^{2}}\ln(R/R_{0})\le \frac{1}{A(R_{0})}-\frac{1}{A(R)}<\frac{1}{A(R_{0})},
    \end{equation*}
    which is impossible as $R\to\infty$.
  \end{proof}

  The final step is the most involved, and involves the SFT compactness package of \cite{BEHWZ-GT-2003}; see also \cite[Theorem 9.10]{WendlSFTLectures2020} and the proof of \cite[Proposition 10.18]{WendlSFTLectures2020}. The argument begins in the same manner as the first case: we analyze the sequence $Z_{\sigma_{k}}(v_{k})$ relative the pushed-forward connection $(Z_{\sigma_{k}})_{*}\mathfrak{H}_{k}'$, where $\sigma_{k}\to\infty$ is chosen so that $Z_{\sigma_{k}}(v_{k}(0))$ converges; the only difference is that now $Z_{\sigma_{k}}$ increases the Floer energy. However, pushing forward by $Z_{\sigma_{k}}$ does not affect the Hofer energy \S\ref{sec:hofer-energy-bound}.

  To be precise, we have to ensure that $v_{k}(D(\epsilon_{k} R_{k}))$ takes values in $\set{r<1}$ in order to appeal to the Liouville invariance of $\mathfrak{H}_{k}'$ (so that $(Z_{\sigma_{k}})_{*}\mathfrak{H}_{k}'$ is defined on the exhausting region $\set{r<e^{\sigma_{k}}}$ and still converges to the flat connection generated by $\mathfrak{a}=0$) and the behaviour of the Floer and Hofer energies under the Liouville flow; we also want to ensure $v_{k}(D(\epsilon_{k}R_{k}))\subset \set{r<1}$ in order to appeal to the a priori energy bounds of \S\ref{sec:hofer-energy-bound} (since then $f_{k}(D(\epsilon_{k}))\subset \Omega_{k}$ and we can apply Lemma \ref{lem:hofer energy}). The desired property $v_{k}(D(\epsilon_{k}R_{k}))\subset \set{r<1}$ can be achieved by shrinking $\epsilon_{k}$, without changing the fact that $\epsilon_{k}R_{k}\to\infty$, because the gradient of $v_{k}$ is bounded on the disk and $r(v_{k}(0))\to 0$.

  Then the same argument given in the first parts implies $Z_{\sigma_{k}}(v_{k})$ converges on compact subsets to a non-constant $J_{\infty}$-holomorphic map $v_{\infty}:\C\to SM$ (since $Z_{\sigma_{k}}$ is a $g$-isometry). Here $J_{\infty}$ is of SFT type, and $v_{\infty}$ has finite Hofer energy for the flat connection generated by $\mathfrak{a}=0$ (this is the usual ``Hofer energy'' of a $J$-holomorphic curve in a symplectization). It then follows from the arguments detailed in \cite{WendlSFTLectures2020} that, for a sequence $R_{j}\to\infty$, the projection of the loops $t\mapsto v_{\infty}(R_{j}e^{2\pi i t})$ from $SM$ to $M$ converges to a contractible periodic Reeb orbit; this does not exist by the hypertight condition, and hence $v_{\infty}$ cannot exist. Thus we have deduced the desired contradiction in each case, and the proof is complete.
\end{proof}

\subsubsection{The minimum principle}
\label{sec:minimum-principle}

The minimum principle is arguably the most subtle and least standard aspect of the construction. There are precedents in the work of \cite{AFM15} building on the compactness theory of \cite{BEHWZ-GT-2003}.

The key ingredient in our construction is the conformal gauge transformation associated to the canonical twist \S\ref{sec:canon-twist-assoc} of an object $(\varphi_{t},J)\in \mathit{FD}(R)$ which transforms cylinders solving Floer's equation in the region $\set{r\le 1}$ into $J$-holomorphic cylinders.

As above, let $(p_{k},u_{k})\in \mathscr{M}(\mathfrak{D})$ be a sequence such that $p_{k}$ converges. 

Consider a sub-cylinder $C=[-\ell,\ell]\times \R/\Z$, equipped with a standard embedding into the cylindrical end labelled by $\zeta\in \Gamma$. Let us say that $C$ is \emph{uniform} for a parameter $p\in P$ provided it is conformal for the conformal structure sampled at $p$, and Floer's equation at $p$ is given by:
\begin{equation*}
  \left\{
    \begin{aligned}
      &u:[-\ell,\ell]\times \R/\Z\to SM,\\
      &\partial_{s}u+J_{t}(u)(\partial_{t}u-X_{t}(u))=0,
    \end{aligned}
  \right.
\end{equation*}
where:
\begin{itemize}
\item $J$ and $X_{t}$ are the fixed asymptotics at $\zeta\in \Gamma$,
\item $X_{t}=a(t)R$ in $\set{r\le 1}$,
\item  $a(t)=\bar{a}-\tau'(t)$, with $\bar{a}<0$, 
\item $J_{t}:=R_{\tau(t)}^{*}J$;
\end{itemize}
the last three parts are exactly as in \S\ref{sec:canon-twist-assoc}. By construction, we can cover most of $\Sigma$ by such uniform cylinders for any given parameter $p$: the complement of the union of uniform cylinders is compact.

Let us say that a sub-cylinder $C=[-\ell,\ell]\times \R/\Z$ is \emph{non-increasing} for $u$ provided that, in the coordinates of the sub-cylinder, it holds that:
\begin{equation*}
  \d r(\partial_{s} u)\le 0\text{ holds for }(s,t)=(0,0).
\end{equation*}
\begin{lemma}\label{lemma:cylinder-extraction}
  Suppose that $(p_{k},u_{k})\in \mathscr{M}(\mathfrak{D})$ does not satisfy the minimum principle, i.e. $\inf\set{ r(u_{k}(z)):z\in\Sigma,k\in\N}=-\infty$. After passing to a subsequence, there exists a sequence of uniform sub-cylinders $C_{k}$ (for some asymptotic $\zeta_{k}\in \Gamma$) for the data at $p_{k}$ such that:
  \begin{itemize}
  \item $u_{k}(C_{k})\subset\set{r\le 1}$,
  \item $C_{k}$ is non-increasing for $u_{k}$,
  \item the modulus $2\ell_{k}$ of $C_{k}$ tends to $\infty$.
  \end{itemize}  
\end{lemma}
\begin{proof}
  For use in the proof, let us denote by $S$ the complement of sufficiently deep cylindrical ends for $(\Sigma,\Gamma)$, so that $\mathfrak{H},J,j$ are in their standard forms, and are independent of the parameter $p_{k}$. By construction, such a compact subsurface $S$ exists, since $p_{k}$ varies in a compact subset.

  Then $\partial S$ has connected components $\partial_{\zeta} S$, indexed by the punctures $\zeta$ of the surface.

  First suppose that $\liminf_{k\to\infty} \min \log r(u_{k}|_{S})=-\infty$. Since $S$ is compact, and we have established a gradient bound, it follows that each component $\partial_{\zeta}S$ of $\partial S$ also satisfies $\liminf_{k\to\infty} \min \log r(u_{k}|_{\partial_{\zeta} S})=-\infty$. Then one of the components $\partial_{\zeta}S$ must be the right boundary component of a uniform cylinder $C_{k}'$. We can take $C_{k}'$ to be maximal such subcylinder such that $u_{k}(C_{k}')\subset \set{r\le 1}$.\footnote{Note: for the argument, it is crucial that each Riemann surface used has at least one output puncture.} Now we apply the following claim to $C_{k}'$ to obtain the subcylinder $C_{k}$.

  \begin{claim}
    If $C'$ is a cylinder, $u:C'\to SM$ is smooth, $r(u)^{-1}\d (r(u))$ is uniformly bounded by $B$, and
    \begin{equation*}
      \max \log r(u(\partial_{+}C'))+N<\min \log r(u(\partial_{-}C')),
    \end{equation*}
    (where $\partial_{\pm} C'$ are the boundary circles) then $C'$ contains a non-increasing subcylinder $C$ for $u$ of modulus $2N/3B$.
  \end{claim}
  \begin{proof}[Proof of claim]
    The modulus of $C'$ is necessarily at least $N/B$. The two circles $c_{-},c_{+}$ located at distance $N/3B$ from the boundary circles must still satisfy:
    \begin{equation*}
      \max \log r(u(c_{+}))+N/3<\min \log r(u(c_{-})).
    \end{equation*}
    It then follows, by the mean-value theorem, that there is some circle $c\in [c_{-},c_{+}]$ where $\d r(\partial_{s}u)\le 0$ holds at the basepoint of $c$. We take $C$ to be the cylinder of modulus $2N/3B$ centered at $c$, so that $C\subset C'$, and the desired result follows.
  \end{proof}
  
  Now let us suppose that $\liminf_{k\to\infty} \min \log r(u_{k}|_{S})>-\infty$. Since we assume $u_{k}$ fails the minimum principle, there is some circle cross-section $c_{k}$ in one of the cylindrical ends such that $\liminf_{k\to\infty} \min \log r(u_{k}|_{c_{k}})=-\infty$. If $c_{k}$ lies in an output cylindrical end, then we can again find $C_{k}'$ with $c_{k}$ as the right boundary circle, and argue as in the previous paragraph.

  Otherwise, $c_{k}$ lies in an input cylindrical end, and so there is a uniform cylinder $C_{k}'$ joining some component $\partial_{\zeta}S$ at the left end to $c_{k}$ at the right end (there are only finitely many choices for $\zeta$, so we may assume it is independent of $k$ by passing to a subsequence). Shrinking $C_{k}'$ if necessary, we may assume its image under $u_{k}$ lies entirely in $\set{r\le 1}$ by taking the maximal subcylinder containing $c_{k}$ with this property. Using the claim, one can find within $C_{k}'$ a non-increasing sub-cylinder $C_{k}$ with diverging modulus.
\end{proof}

\begin{lemma}
  The conclusion of Lemma \ref{lemma:cylinder-extraction} leads to a contradiction. Therefore the minimum principle holds.
\end{lemma}
\begin{proof}
  In Lemma \ref{lemma:cylinder-extraction}, we have shown that the failure of the minimum principle implies the existence of cylinders $C_{k}$ satisfying certain properties. In this proof, we explain why this forces the existence of a \emph{non-constant} $J$-holomorphic cylinder $w_{\infty}:\R\times \R/\Z\to SM$ with finite Hofer energy (for the flat connection generated by $\mathfrak{a}=0$). Moreover, as we will explain, $w_{\infty}$ has a contractible cross section. It is well-known, see, e.g., \cite{WendlSFTLectures2020}, that such a $J$-holomorphic curve $w_{\infty}$ implies the existence of a contractible Reeb orbit for $R$, assuming $J\in \mathit{ACS}(R)$. This contractible Reeb orbit cannot exist, by the hypertightness assumption.

  We continue with the construction of $w_{\infty}$. First of all, by passing to a subsequence, we may assume the cylindrical end $\zeta_{k}$ containing $C_{k}$ is independent of $k$ (there are only finitely many ends). Let $a(t)=\bar{a}-\tau'(t)$ and $J$ be the relevant data at this asymptotic.

  Write $u_{k}(s,t)$ for the restriction of $u_{k}$ to the cylinder $C_{k}$ (using the cylindrical coordinates). Then Lemma \ref{lemma:effect-under-twisting} explains that:
  \begin{equation*}
    w_{k}(s,t)=Z_{a_{0}+\bar{a}s}R_{\tau(t)}(u_{k}(s,t))
  \end{equation*}
  is actually a $J$-holomorphic cylinder. Moreover, the derivative of $w_{k}$ is uniformly bounded (because of the gradient bound established for $u_{k}$). Up to choosing $a_{0}$ depending on $k$ and passing to a subsequence, we may assume that $w_{k}(0,0)$ converges. By Stokes' theorem, the Hofer energy of $w_{k}$ remains bounded (because the integral of the primitive of $\omega_{f}$ along the two boundary components is bounded due to the gradient bound). Thus, by Arzelà--Ascoli and elliptic regularity, $w_{k}$ converges to a $J$-holomorphic cylinder $w_{\infty}$ with finite Hofer energy. The cross section of $w_{\infty}$ is contractible as it is a limit of the cross sections of $w_{k}$.

  Finally, we compute:
  \begin{equation*}
    \partial_{s}w_{k}=\d Z_{a_{0}+\bar{a}s}\d R_{\tau(t)}(\partial_{s}u_{k})+\bar{a}Z(w_{k});
  \end{equation*}
  inserting both sides into $\d r$ at $(s,t)=(0,0)$ and using the non-increasing condition yields $\partial_{s}w_{k}\intprod \d r\le \bar{a} r$; taking norms of both sides yields: $$\abs{\partial_{s}w_{k}(0,0)}_{g}\ge \abs{\d r}_{g}^{-1}r\abs{\bar{a}}>0,$$ where $\abs{\d r}_{g}^{-1}r$ is bounded from below by a positive number, by Liouville invariance of $g$. Thus the limit $w_{\infty}$ is non-constant. As explained above, this non-constant, finite energy $J$-holomorphic cylinder with contractible cross-section cannot exist, due to our utilization of a hypertight Reeb flow.
\end{proof}

\subsubsection{The maximum principle}
\label{sec:maximum-principle}

The maximum principle follows from the following relatively soft argument:

\begin{quote}
  The asymptotic Hamiltonian systems $\varphi_{\zeta,t}\in \mathit{HI}$ have no contractible $1$-periodic orbits in the positive end, say in the region $\set{r\ge r_{0}}$; therefore, in the cylindrical ends of $\Sigma$, any subcylinder $u:[0,1]\times \R/\Z\to \set{r\ge r_{0}}$ with contractible cross section must consume a minimum amount of energy. Thus, the energy bound of \S\ref{sec:floer-energy-bound} and the gradient bound of \S\ref{sec:gradient-bound} imply solutions $(p_{k},u_{k})\in \mathscr{M}(\mathfrak{D})$ must remain inside $\set{r\le r_{1}}$ for some $r_{1}\gg r_{0}$.
\end{quote}
see \cite{MerryUljarevic2019,groman-GT-2023,brocic-cant-JFPTA-2024,cant-JTA-2025,cant-JFPTA-2026} for similar arguments. We will not repeat the details of argument here, and instead refer the reader to \cite{brocic-cant-JFPTA-2024}.

\subsection{A priori estimates with divergent parameters}
\label{sec:priori-estimates-breaking}

Suppose $\mathfrak{D}$ is a concatenation $\mathfrak{D}_{2}\#\mathfrak{D}_{1}$ \S\ref{sec:conc-conn}, or, more generally, a finite tree-like multiple concatenation of genus-zero surfaces; see Remark \ref{remark:multiple-neck-lengths}. The parameter space $P$ of $\mathfrak{D}$ is the Cartesian product of the parameter spaces of each piece, as well as some number of intervals of the form $[\ell_{0},\infty)$; we let the former factors of $P$ be called the ``compact parameters'' and the latter factors the ``neck length parameters.'' In the case $\mathfrak{D}=\mathfrak{D}_{2}\#\mathfrak{D}_{1}$ the parameter space is $P=P_{1}\times [\ell_{0},\infty)\times P_{2}$.

Let $(p_{k},u_{k})\in \mathscr{M}(\mathfrak{D})$ be a sequence whose compact parameters converge while the neck lengths diverge to infinity $\ell_{k}\to\infty$.

For each $k$, the surface $(\Sigma,j_{k})$ splits into fixed compact pieces $S_{1},\dots,S_{q}$ (on which $(j_{k},\mathfrak{H}_{k},J_{k})$ converge smoothly), the asymptotic ends, and finitely many interior necks $N_{1,k},\dots,N_{m,k}$ of diverging moduli. On every interior neck the data takes the $s$-independent and $p_{k}$-independent form determined by a fixed Floer datum $(\varphi_{t},J)\in \mathit{FD}(R)$. Since the concatenated surface is a tree of genus-zero surfaces, each neck separates $\Sigma$; thus each cross-section is mapped by $u_{k}$ to a contractible loop (since the input and output asymptotics are contractible). The estimates of \S\ref{sec:priori-estimates} therefore hold uniformly in $\ell_{k}$.

\paragraph*{Energies}

The curvature two-form $\mathfrak{R}_{k}$ (and the ``contact curvature'' $\mathfrak{R}_{k,0}$ of Remark \ref{remark:contact-curvature}) vanish on all ends and necks, staying supported in the compact pieces $S_{1}\sqcup\cdots\sqcup S_{q}$, so Lemma \ref{lemma:floer energy bound} (on the Floer energy) and Lemma \ref{lem:hofer energy} (on the Hofer energy) hold uniformly.

\paragraph*{Gradient}

A conformal metric on $(\Sigma,j_{k})$ that agrees with the standard cylindrical one in the ends and necks gives uniform sequences of holomorphic charts $f_{k}:D(\epsilon)\to\Sigma$ with $C^{\infty}$-bounded pulled-back data, so the proof of \S\ref{sec:gradient-bound} applies verbatim.

\paragraph*{Minimum principle}

Because we only consider tree like compositions of genus zero surfaces (indeed, the most complicated composition we have involves three cylinders concatenated at the ends of a pair-of-pants), every compact piece $S_{i}$ has a single output cylinder (either end or neck). There is also a ``final output'' which is the cylindrical end corresponding to the actual output asymptotic of $\mathfrak{D}$.

If the minimum principle fails, i.e., $\inf\log r(u_{k})\to -\infty$, then we pass to a subsequence so each $\min\log r(u_{k}|_{S_{j}})$ either diverges to $-\infty$ or stays bounded below. If some compact piece diverges to $-\infty$, \emph{choose a diverging piece} $S_{j}$ \emph{closest to the final output} and let its outgoing cylinder be denoted $N$: then $\max\log r(u_{k}|_{\partial_{+}N})\to -\infty$ (by compactness of $S_{j}$ and the gradient bound), while $\min\log r(u_{k})$ is bounded below at the left end of $N$ (because we chose $S_{j}$ to be closest to the root). Otherwise every compact piece stays bounded below, so some circle $c_{k}$ in an end or neck $N$ has $\max\log r(u_{k}|_{c_{k}})\to -\infty$, while moving left in $N$ reaches an output orbit or the boundary of a compact piece. In either case, the claim in Lemma \ref{lemma:cylinder-extraction} extracts a non-increasing uniform subcylinder $C_{k}$ with contractible cross-section and diverging modulus, giving the same exact contradiction we reached in \S\ref{sec:minimum-principle}.

\paragraph*{Maximum principle} Each interior neck $N$ carries a non-degenerate system in $\mathit{HI}(R)$ with contractible cross-section, so, as in \S\ref{sec:maximum-principle}, every unit-length subcylinder in an end or neck mapping into $\set{r\ge r_{0}}$ consumes a uniform quantum of Floer energy $\delta>0$; together with the uniform energy, gradient, and diameter bounds on the compact pieces $S_{1},\dots,S_{q}$, this yields a uniform upper bound on $\max\log r(u_{k})$.

\section*{Acknowledgements}
\label{sec:acknowledgements}

PA would like to thank Sheila Sandon for her constant support, as well as for numerous inspiring exchanges. PA is also grateful to Simon Allais, Souheib Allout, and Igor Uljarević for their helpful discussions and insights. DC would like to thank Vladimir Chernov, Joseph Helfer, Eric Kilgore, Egor Shelukhin, Igor Uljarević, Jun Zhang for useful discussions. Finally, both authors wish to thank the organisers of the ``OC60'' conference \textit{Symplectic Topology, Hamiltonian Dynamics, and Persistence Structures}, held in ETH Zürich in July 2026, for providing an opportunity to discuss this project.

\section*{Disclosure}
\label{sec:disclosure}

The  main results and the strategy of proof for this project were obtained in August 2026, prior to the ``AI revolution'' in our field; for this reason, the authors have strived to keep AI usage to a minimum. That being said, AI tools were used for occasional language and stylistic advice, as well as for clarifying concepts and arguments from the existing mathematical literature. The research project, its mathematical content, and the proofs were conceived and developed entirely by the authors.

\bibliographystyle{amsalpha}
\bibliography{../citations}
\end{document}